\documentclass[11pt]{article}
\usepackage[T1]{fontenc}
\usepackage{lmodern,amsmath,amssymb,amsthm,mathtools}
\usepackage[a4paper,margin=26mm]{geometry}
\usepackage[hidelinks,pdftitle={Extremes of exponential sums with random multiplicative coefficients},pdfauthor={Renjie Zhu and Tianping Zhang}]{hyperref}
\newtheorem{theorem}{Theorem}[section]
\newtheorem{lemma}[theorem]{Lemma}
\newtheorem{proposition}[theorem]{Proposition}
\newtheorem{corollary}[theorem]{Corollary}
\theoremstyle{remark}
\newtheorem*{remark}{Remark}
\newcommand{\E}{\mathbb E}
\newcommand{\PP}{\mathbb P}
\newcommand{\T}{\mathbb T}
\newcommand{\dd}{\mathrm d}
\newcommand{\M}{\mathfrak M}
\newcommand{\m}{\mathfrak m}
\newcommand{\TV}{\operatorname{TV}}
\newcommand{\one}{\mathbf 1}
\newcommand{\id}{\operatorname{Id}}
\newcommand{\eps}{\varepsilon}
\title{\fontsize{15.7}{19}\selectfont Extremes of exponential sums with random multiplicative coefficients}
\author{Renjie Zhu\textsuperscript{a} and Tianping Zhang\textsuperscript{a,b}%
  \thanks{Corresponding author: Tianping Zhang (\texttt{tpzhang@snnu.edu.cn}).
    Renjie Zhu: \texttt{zhurenjie@snnu.edu.cn}.}\\[.6em]
  {\small\textsuperscript{a}School of Mathematics and Statistics, Shaanxi Normal University,}\\[-.1em]
  {\small Xi'an, Shaanxi 710119, P.\ R.\ China}\\[.25em]
  {\small\textsuperscript{b}Research Center for Number Theory and Its Applications, Northwest University,}\\[-.1em]
  {\small Xi'an, Shaanxi 710127, P.\ R.\ China}}
\date{}
\begin{document}
\maketitle
\begin{abstract}
\setlength{\abovedisplayskip}{5pt plus 1pt minus 1pt}
\setlength{\belowdisplayskip}{5pt plus 1pt minus 1pt}
\setlength{\abovedisplayshortskip}{2pt plus 1pt}
\setlength{\belowdisplayshortskip}{4pt plus 1pt}
\rightskip=0pt plus 1.6em
We investigate the effect of multiplicativity on the extreme values of random Fourier sums. Let \(f\) be a Steinhaus random multiplicative function and put \mbox{\(F_N(\theta):=\sum_{n\le N}f(n)e^{2\pi i n\theta}\)}. We prove that almost surely
\[
 \frac1N\max_{0\le\theta\le1}|F_N(\theta)|^2
 =\log N+O(\log\log N),
\]
confirming a conjecture of Benatar, Nishry and Rodgers in its almost sure form. For \(c>0\), let \(A_N(c):=\{\theta\in[0,1]:|F_N(\theta)|>c\sqrt{N\log N}\}\). We further prove that almost surely, for every \(0<c<1\), we have
\[
 |A_N(c)|\sim N^{-c^2},\qquad
 \dim_{\mathrm H}\bigl(\limsup_{N\to\infty} A_N(c)\bigr)=1-c^2.
\]

\rightskip=0pt
Although the leading term of the maximum and the Hausdorff dimension agree with those for independent coefficients uniformly distributed on the unit circle, the two models behave very differently in the upper tail. For every fixed \(c>1\), the set \(A_N(c)\) is almost surely eventually empty, yet \(\E_f|A_N(c)|=N^{-1+o(1)}\), compared with \(N^{-c^2+o(1)}\) in the independent case. We further show that the maximum is almost surely attained on the minor arcs for all sufficiently large \(N\), whereas almost all of the above expectation comes from~the~major~arcs.
\end{abstract}


\section{Introduction}
Let \(f\) be a multiplicative function with \(|f(n)|\le1\). A classical problem in analytic number theory is to estimate the exponential sum
\[
 F_N(\theta):=\sum_{n\le N}f(n)e(n\theta),
\]
where \(e(x):=e^{2\pi ix}\) and \(\theta\in\T:=\mathbb R/\mathbb Z\). In 1977, Montgomery and Vaughan~\cite[Corollary~1]{mvexp} proved that if \((a,q)=1\), \(|\theta-a/q|\le q^{-2}\) and \(2\le R\le q\le N/R\), then
\[
 |F_N(\theta)|\ll\frac{N}{\log N}+\frac{N}{\sqrt R}(\log R)^{3/2}.
\]
The logarithmic factor in the second term was later improved by Bachman~\cite{bachman} and recently removed altogether by Robles~\cite{robles}, while Gou~\cite{gou} determined the optimal leading constant in the \(N/\sqrt q\) term in a slightly narrower range of \(q\). On the other hand, the term \(N/\log N\) cannot in general be improved, even for completely multiplicative functions~\cite[Section~7]{mvexp}. When \(|F_N(\theta)|\) is large, structural information about \(f\) has been obtained on the major arcs by de la Bret\`eche and Granville~\cite{bg} and on the minor arcs by Granville and Lamzouri~\cite{gl}.

In this paper we instead ask how large \(|F_N(\theta)|\) can be for a typical multiplicative function, how often it takes large values as \(\theta\) varies, and how the corresponding angles are distributed. To study these questions, we consider a Steinhaus random multiplicative function \(f\). That is, the values \(f(p)\) at primes \(p\) are independent and uniformly distributed on the unit circle, and \(f\) is extended to all positive integers by complete multiplicativity, with \(f(1)=1\). We write \(\E_f\) and \(\PP_f\) for expectation and probability with respect to \(f\), and \(|E|\) for the normalized Lebesgue measure of a measurable set \(E\subseteq\T\). At \(\theta=0\), the sum \(F_N(0)\) reduces to the ordinary partial sum of \(f\), whose large fluctuations in the Steinhaus and Rademacher models were studied by Harper~\cite{harperlarge} and by Gou and Xu~\cite{gx}.

Since \(\E_f f(m)\overline{f(n)}=\one_{\{m=n\}}\), we have \(\E_f|F_N(\theta)|^2=N\) for every \(\theta\), just as for independent coefficients uniformly distributed on the unit circle. For higher moments, however, complete multiplicativity gives
\[
 \E_f\left(\prod_{i=1}^k f(n_i)\overline{\prod_{i=1}^k f(m_i)}\right)
 =\one_{\{n_1\cdots n_k=m_1\cdots m_k\}},
\]
which can be nonzero even when \((m_1,\ldots,m_k)\) is not a permutation of \((n_1,\ldots,n_k)\). We would like to understand how these additional relations affect the distribution and extreme values of \(F_N(\theta)\).

For comparison, we recall two classical results on random trigonometric polynomials with independent coefficients. Let \(\varepsilon_1,\varepsilon_2,\ldots\) be independent random variables taking the values \(1\) and \(-1\) with equal probability, and put
\[
 Q_N(\theta):=\sum_{n\le N}\varepsilon_n e(n\theta).
\]
In 1954, Salem and Zygmund~\cite{sz} proved that, for almost all choices of the sequence \((\varepsilon_n)_{n\ge1}\) and any rectangle \(R\subseteq\mathbb C\), we have
\[
 \lim_{N\to\infty}\left|\left\{\theta\in[0,1]:
 \frac{Q_N(\theta)}{\sqrt N}\in R\right\}\right|
 =\frac1\pi\iint_R e^{-x^2-y^2}\,\dd x\,\dd y.
\]
They also determined the order of magnitude of \(\max_{\theta\in\T}|Q_N(\theta)|\). Subsequently, Hal\'asz~\cite{halasz} proved that almost surely
\[
 \max_{0\le\theta\le1}|Q_N(\theta)|\sim\sqrt{N\log N}.
\]

For Steinhaus random multiplicative functions, Benatar, Nishry and Rodgers~\cite[Theorem~1.2]{bnr} established the analogue of the Salem--Zygmund central limit theorem. In particular, for almost every \(f\) and any fixed \(u\ge0\), we have
\[
 \lim_{N\to\infty}\left|\left\{\theta\in[0,1]:
 |F_N(\theta)|>u\sqrt N\right\}\right|=e^{-u^2}.
\]
Thus, for fixed \(u\), the limiting measure is the same as in the independent case. To study the maximum on the scale suggested by Hal\'asz's theorem, however, we need to let \(u\) grow as large as \(\sqrt{\log N}\), where the expected measure of the set of large values is only \(1/N\).

One way to study this range is to consider the high moments
\[
 m_N^{(k)}:=\int_0^1\left|\frac{F_N(\theta)}{\sqrt N}\right|^{2k}\,\dd\theta
\]
introduced by Benatar, Nishry and Rodgers~\cite{bnr}. By the orthogonality of the additive characters and the above identity for products of values of \(f\), we have
\[
 \E_f m_N^{(k)}=\frac1{N^k}
 \sum_{\substack{1\le n_1,\ldots,n_k,m_1,\ldots,m_k\le N\\
 n_1+\cdots+n_k=m_1+\cdots+m_k\\ n_1\cdots n_k=m_1\cdots m_k}}1.
\]
The diagonal solutions, namely those for which \((m_1,\ldots,m_k)\) is a permutation of \((n_1,\ldots,n_k)\), contribute \((1+o(1))k!\) provided that \(k=o(\sqrt N)\). This agrees with the \(2k\)-th absolute moment of a standard complex Gaussian random variable. Put \(H_N:=\sqrt{N\log N}\). Since \(F_N^k\) has at most \(kN\) nonzero Fourier coefficients, the \mbox{Cauchy--Schwarz} inequality and Parseval's identity give
\[
 \left(\frac{\max_{\theta\in\T}|F_N(\theta)|}{\sqrt N}\right)^{2k}
 \le kN m_N^{(k)} .
\]
If the asymptotic formula \(\E_f m_N^{(k)}\sim k!\) held up to \(k=\lfloor\log N\rfloor\), then for any fixed \(\varepsilon>0\), Markov's inequality and Stirling's formula would give
\[
 \PP_f\left(\max_{\theta\in\T}|F_N(\theta)|>(1+\varepsilon)H_N\right)
 \le\frac{kN\E_f m_N^{(k)}}{((1+\varepsilon)^2\log N)^k}
 =(1+o(1))\frac{kNk!}{((1+\varepsilon)^2\log N)^k}=o(1).
\]
However, Benatar, Nishry and Rodgers~\cite[Theorem~1.4 and Remarks~1.5 and~1.7]{bnr} showed that the non-diagonal solutions can already dominate \(k!\) when \(k\) is of order \(\sqrt{\log N}\). The moment method therefore breaks down well before \(k\) reaches \(\log N\). It is then natural to ask whether these large expected moments reflect a larger maximum for a typical \(f\), or whether they are caused by a small proportion of choices of \(f\).

For the Steinhaus maximum itself, combining the upper bound of Benatar, Nishry and Rodgers~\cite[Theorem~1.3]{bnr} with the lower bound of Hardy~\cite{hardy} shows that, with probability tending to one as \(N\to\infty\),
\[
 \frac4{29}H_N\le \max_{\theta\in\T}|F_N(\theta)|
 \le \sqrt N\exp\bigl(3\sqrt{\log N\log\log N}\bigr).
\]
Benatar, Nishry and Rodgers conjectured in~\cite[(1.4)]{bnr} that
\[
 \frac{\max_{0\le\theta\le1}|F_N(\theta)|}{\sqrt{N\log N}}
 \xrightarrow{\mathbb P}1,
\]
and further asked whether this convergence holds almost surely.

A simple heuristic suggests both this conjecture and the size of the set of large values. Consider the \(N\) equally spaced points \(j/N\) on \(\T\). By the orthogonality of the \(f(n)\), for \(0\le j,k<N\) we have
\[
 \frac1N\E_f\bigl(F_N(j/N)\overline{F_N(k/N)}\bigr)
 =\frac1N\sum_{n\le N}e\bigl(n(j-k)/N\bigr)=\one_{\{j=k\}} .
\]
If we replace the \(f(n)\) by independent standard complex Gaussian variables, then the \(N\) sums \(F_N(j/N)/\sqrt N\) are themselves independent standard complex Gaussians. For such a variable \(Z\), normalized by \(\E|Z|^2=1\), we have \(\PP(|Z|>u)=e^{-u^2}\). Thus, for any \(c>0\), the expected number of grid points where \(|F_N|\) exceeds \(cH_N\) in the Gaussian model is
\[
 N\PP\left(|Z|>c\sqrt{\log N}\right)=N^{1-c^2}.
\]
In particular, this quantity equals \(1\) when \(c=1\), which suggests that the maximum should be asymptotic to \(H_N\). For fixed \(0<c<1\), we expect about \(N^{1-c^2}\) such grid points. By Bernstein's inequality, \(\|F_N'\|_\infty\le 2\pi N\|F_N\|_\infty\), so it is natural to associate to each of these points an interval of length \(1/N\). Their total length is then of order \(N^{-c^2}\), and for any \(s>0\) the sum of the \(s\)-th powers of their lengths is of order
\[
 N^{1-c^2}\left(\frac1N\right)^s=N^{1-c^2-s}.
\]
Summing over \(N=2^j\) gives a geometric series that converges precisely when \(s>1-c^2\). This suggests that the set of \(\theta\) for which \(|F_N(\theta)|>c\sqrt{N\log N}\) for infinitely many powers of two has Hausdorff dimension \(1-c^2\). It is also natural to ask whether this dimension remains the same when \(N\) runs through all positive integers.

In this paper we confirm the conjecture of Benatar, Nishry and Rodgers in its almost sure form. We also determine the measure of the set of high points uniformly up to levels close to the maximum, and show that for every \(0<c<1\) the set of angles where \(|F_N(\theta)|>cH_N\) infinitely often has Hausdorff dimension \(1-c^2\), whether \(N\) runs through the powers of two or through all positive integers. As a consequence, for almost every \(f\) and every \(0<\varepsilon<1\), the high moments satisfy \(m_N^{(k)}\sim k!\) uniformly for \(1\le k\le(1-\varepsilon)\log N\). Finally, by separating the major and minor arcs, we explain how this typical behavior is compatible with the much larger values of \(\E_f m_N^{(k)}\). Almost surely the maximum is attained on the minor arcs, whereas above the typical maximum (\(c>1\)) the expected measure of the set of high points is dominated by rare choices of \(f\) on the major arcs.

\subsection{The maximum and the set of high points}
Our first main result confirms the conjecture of Benatar, Nishry and Rodgers in its almost sure form.
\begin{theorem}\label{th:main}
Let \(f\) be a Steinhaus random multiplicative function, and let \(F_N(\theta):=\sum_{n\le N}f(n)e(n\theta)\). Then
\begin{equation}\label{max}
 \frac1N\max_{0\le\theta\le1}|F_N(\theta)|^2
 =\log N+O(\log\log N)
\end{equation}
holds almost surely as \(N\to\infty\).
\end{theorem}

\begin{remark}
One can also restrict the sum in Theorem~\ref{th:main} to integers with a large prime factor. Using the cutoff \(P^+(n)>N^{4/5}\), Hardy~\cite{hardy} obtained the lower bound \(\frac{4}{29}H_N\) (with \(\frac{4}{29}\approx 0.138\)) for \(\max_{\theta\in\T}|F_N(\theta)|\). For this truncated sum itself, Theorem~\ref{th:rough} yields the sharp asymptotic
\[
 \max_{\theta\in\T}\left|\sum_{\substack{n\le N\\ P^+(n)>N^{4/5}}}
       f(n)e(n\theta)\right|
 \sim \sqrt{\log(5/4)}\,H_N
\]
in probability as \(N\to\infty\), where \(P^+(n)\) denotes the largest prime factor of \(n\), with \(P^+(1)=1\), and \(\sqrt{\log(5/4)}\approx 0.472\). In particular, a fixed power cutoff cannot recover the constant \(1\) in Theorem~\ref{th:main}; general deterministic cutoffs down to \(N^{o(1)}\) are treated in Section~\ref{sec:hardy}.
\end{remark}

We next ask how much of the circle is occupied by the high points. For \(c>0\) put
\[
 A_N(c):=\{\theta\in\T:|F_N(\theta)|>cH_N\}.
\]
We shall prove an asymptotic formula for the measure of this set which is uniform up to levels close to the maximum. Write \(E_N(t):=\{\theta\in\T:|F_N(\theta)|^2>Nt\}\), so that \(A_N(c)=E_N(c^2\log N)\).

\begin{theorem}\label{th:volume}
Let \(f\) be a Steinhaus random multiplicative function. There exists an absolute constant \(A>0\) such that
\begin{equation}\label{volume}
 \sup_{I\subseteq\T}\ \sup_{0\le t\le\log N-A\log\log N}
 \left| e^t |I\cap E_N(t)|-|I|\right|\ll (\log N)^{-1}
\end{equation}
holds almost surely as \(N\to\infty\), where \(I\) runs over all intervals in \(\T\). Moreover, for each fixed interval \(I\subseteq\T\) of positive length and every \(0<c<1\), we have \(N^{c^2}|I\cap A_N(c)|\to |I|\) in \(L^2(f)\) as \(N\to\infty\).
\end{theorem}

\begin{remark}
Taking \(t=c^2\log N\) in \eqref{volume} shows that the asymptotic formulas
\[
 |A_N(c)|\sim N^{-c^2}
 \qquad\text{and}\qquad
 |I\cap A_N(c)|\sim |I|N^{-c^2}
\]
hold almost surely as \(N\to\infty\), simultaneously for all \(0<c<1\) and every interval \(I\subseteq\T\) of positive length. Furthermore, combining Theorem~\ref{th:main} with \eqref{volume} at \(t=\log N-A\log\log N\) shows that, on the same event of probability one, \eqref{max} holds with \(\max_{0\le\theta\le1}\) replaced by \(\sup_{\theta\in I}\) for every interval \(I\subseteq\T\) of positive length.
\end{remark}

Theorem~\ref{th:volume} describes the measure of \(A_N(c)\) for a single \(N\). We next consider those \(\theta\) for which the inequality \(|F_N(\theta)|>cH_N\) holds for infinitely many \(N\). Write \(E_{\mathrm d}(c):=\limsup_{j\to\infty}A_{2^j}(c)\) for the set obtained along powers of two and \(E_{\mathrm a}(c):=\limsup_{N\to\infty}A_N(c)\) for the corresponding set along all positive integers.

For independent coefficients uniformly distributed on the unit circle, Normand and Vir\'ag~\cite[Theorem~1.1]{nv} showed that the set corresponding to \(E_{\mathrm a}(c)\) has Hausdorff dimension \(1-c^2\) for \(0<c<1\). Their result applies more generally to rotation-invariant coefficients with an exponential moment. In the Steinhaus case we obtain the same dimension even when \(N\) is restricted to powers of two.

\begin{theorem}\label{th:geometry}
Let \(f\) be a Steinhaus random multiplicative function. Then the equalities
\[
 \dim_{\mathrm H} E_{\mathrm d}(c)=\dim_{\mathrm H} E_{\mathrm a}(c)=1-c^2
\]
hold almost surely, simultaneously for all \(0<c<1\).
\end{theorem}

\begin{remark}
On the same event of probability one, our proof in Section~\ref{sec:geometry} shows that \(\dim_{\mathrm H}(I\cap E_{\mathrm d}(c))=\dim_{\mathrm H}(I\cap E_{\mathrm a}(c))=1-c^2\) for every \(0<c<1\) and every interval \(I\subseteq\T\) of positive length. At \(c=1\) both sets have Hausdorff dimension zero, while for \(c>1\) both sets are empty by Theorem~\ref{th:main}.
\end{remark}

\subsection{High moments for a typical multiplicative function}
Although \(\E_f m_N^{(k)}\) can be much larger than \(k!\), it is natural to ask whether \(m_N^{(k)}\) itself is asymptotic to \(k!\) for a typical \(f\). Benatar, Nishry and Rodgers~\cite[Theorem~1.4 and Remark~1.5]{bnr} showed that for large \(k\) the standard deviation of \(m_N^{(k)}\) can be at least a constant times its mean. They raised the possibility that \(m_N^{(k)}\) might nevertheless concentrate about a median in probability, even for \(k\) of order \(\sqrt{\log N}\) or larger. In the Steinhaus case we can determine the typical value throughout the following range.

\begin{corollary}\label{cor:moments}
Let \(f\) be a Steinhaus random multiplicative function. Then
\[
 \sup_{1\le k\le(1-\varepsilon)\log N}
 \left|\frac{m_N^{(k)}}{k!}-1\right|=o(1)
\]
holds almost surely as \(N\to\infty\), simultaneously for all \(0<\varepsilon<1\), where the supremum is over integers \(k\). Moreover, for each fixed \(0<\varepsilon<1\), every median of \(m_N^{(k)}\) is asymptotic to \(k!\) as \(N\to\infty\), uniformly for \(1\le k\le(1-\varepsilon)\log N\).
\end{corollary}

To see how this follows from Theorems~\ref{th:main} and~\ref{th:volume}, write
\begin{equation}\label{moment:int}
 m_N^{(k)}=k\int_0^\infty t^{k-1}|E_N(t)|\,\dd t .
\end{equation}
On replacing \(|E_N(t)|\) by \(e^{-t}\) we obtain \(k!\). For \(k\le(1-\varepsilon)\log N\), almost all of the mass of \(t^{k-1}e^{-t}\) lies in the range of \eqref{volume}. Beyond this range we bound \(|E_N(t)|\) by its value at the upper endpoint of \eqref{volume}, since by \eqref{max} we have only a further interval of length \(O(\log\log N)\) to consider almost surely.

To see how values above the typical maximum affect the expected moments, we average the measure of \(A_N(c)\) over \(f\) for each fixed \(c>0\). Let \(\Theta\) be uniformly distributed on \(\T\) and independent of \(f\). By Fubini's theorem, we have
\begin{equation}\label{eq:mean-volume}
 \E_f|A_N(c)|=\PP_{f,\Theta}\bigl(|F_N(\Theta)|>cH_N\bigr).
\end{equation}
\begin{theorem}\label{th:joint}
Let \(f\) be a Steinhaus random multiplicative function. For every fixed \(c>0\), as \(N\to\infty\), we have
\[
 \E_f|A_N(c)|
 =\begin{cases}
 (1+o(1))N^{-c^2},&0<c<1,\\
 N^{-1+o(1)},&c\ge1.
 \end{cases}
\]
\end{theorem}

For \(0<c<1\) this also follows from the mean square assertion of Theorem~\ref{th:volume}. For \(c>1\), although \(A_N(c)\) is eventually empty almost surely, the exponent of its mean measure is always \(-1\). For example, at \(c=2\) we obtain \(N^{-1+o(1)}\), whereas for independent coefficients uniformly distributed on the unit circle the corresponding mean is \(N^{-4+o(1)}\) by Normand and Vir\'ag~\cite[Lemma~4.1]{nv}. We shall see in Section~\ref{sec:saturation} that the contribution from \(A_N(2)\) alone makes \(\E_f m_N^{(k)}\) larger than \(k!\) by a power of \(N\) when \(k=\lfloor(\log N)/2\rfloor\).

\subsection{Large values on the major and minor arcs}
The results of Sections~1.1 and~1.2 present a sharp contrast. For a typical \(f\), the maximum, the measure of the high points and the high moments \(m_N^{(k)}\) all agree with the Gaussian model, whereas for \(c>1\) the expectation \(\E_f|A_N(c)|\) is much larger than in the independent case. We find that this difference is governed by whether \(\theta\) admits good rational approximations with small denominators. To make this precise, we divide \(\T\) into major and minor arcs.

Write \(L=\log N\), \(\ell=\log L\) and \(\Lambda_N=\sqrt L\,\ell^{3/2}\). For \(1\le Q=N^{o(1)}\) put
\[
 \M(Q):=\bigcup_{q\le Q}\ \bigcup_{a\bmod q}^{*}
 \{\theta\in\T:\|\theta-a/q\|\le Q/N\},\qquad
 \m(Q):=\T\setminus\M(Q),
\]
where the star denotes reduced residues and \(\|\cdot\|\) is the distance to the nearest integer.

\begin{theorem}\label{th:tail}
Let \(f\) be a Steinhaus random multiplicative function. For every fixed \(C>0\) there exists a constant \(D_C>0\) such that, whenever \(Q=Q(N)\ge\exp(D_C\Lambda_N)\) and \(\log Q=o(L)\), we have
\begin{equation}\label{eq:relative}
 \sup_{\theta\in\m(Q)}\ \sup_{0\le u\le C\sqrt L}
 \left| e^{u^2}\PP_f(|F_N(\theta)|>u\sqrt N)-1\right|=o(1)
\end{equation}
as \(N\to\infty\).
\end{theorem}

The choice \(Q_*=\exp(\sqrt L\,\ell^2)\) works for every fixed \(C\), since \(\frac{\log Q_*}{\Lambda_N}=\sqrt\ell\). With this choice of \(Q\) we can compare the location of the maximum for a typical \(f\) with the contributions of the two sets of arcs to \(\E_f|A_N(c)|\).

\pagebreak[3]
\begin{corollary}\label{cor:split}
Let \(f\) be a Steinhaus random multiplicative function, and set \(Q=Q_*\).
\begin{itemize}
\item[\rm (i)] The limits
\[
 \frac{\sup_{\theta\in\M(Q)}|F_N(\theta)|}{H_N}\longrightarrow0
 \qquad\text{and}\qquad
 \frac{\sup_{\theta\in\m(Q)}|F_N(\theta)|}{H_N}\longrightarrow1
\]
hold almost surely as \(N\to\infty\).
\item[\rm (ii)] For every fixed \(c>0\), as \(N\to\infty\), we have
\begin{align}
 \E_f|\m(Q)\cap A_N(c)|&=(1+o(1))N^{-c^2},\label{eq:minor}\\
 \E_f|\M(Q)\cap A_N(c)|&=N^{-1+o(1)}.\label{eq:major}
\end{align}
In particular, for every fixed \(c>1\),
\begin{equation}\label{eq:cond}
 \PP_{f,\Theta}(\Theta\in\m(Q)\mid |F_N(\Theta)|>cH_N)
   =N^{1-c^2+o(1)}.
\end{equation}
\end{itemize}
\end{corollary}

\begin{remark}
Corollary~\ref{cor:split} shows that almost surely the maximum is attained on the minor arcs for all sufficiently large \(N\), whereas for \(c>1\) almost all of the mean measure of \(A_N(c)\) comes from the major arcs. By the remark following Theorem~\ref{th:volume}, the second limit in {\rm (i)} also holds with \(\m(Q)\) replaced by \(I\cap\m(Q)\), simultaneously for every interval \(I\subseteq\T\) of positive length.

Intuitively, this dichotomy reflects the interaction between the additive twist \(e(n\theta)\) and the multiplicativity of \(f\). On the minor arcs, the lack of good rational approximations breaks the multiplicative correlations and restores Gaussian tails, as in Theorem~\ref{th:tail}. Near \(\theta=0\), by contrast, \(F_N(\theta)\) behaves like the ordinary partial sum \(F_N(0)\), whose role in the growth of the expected high moments was already pointed out in~\cite[Remark~1.8]{bnr}. Because of multiplicativity, the probability that \(|F_N(0)|>cH_N\) decays much more slowly than \(N^{-c^2}\). As we show in Section~\ref{sec:saturation}, an arc of length \(\asymp 1/N\) around \(0\) already suffices to produce the exponent \(-1\) in \eqref{eq:major}. At the threshold \(c=1\), the major and minor arc contributions share the same exponent, and our estimates leave their relative sizes undetermined.
\end{remark}

\subsection{Outline of the proof}

\noindent\emph{The reduction to an estimate at two angles.} Even for the lower bound in Theorem~\ref{th:main}, and more generally for the measure estimate in Theorem~\ref{th:volume}, it suffices to show that \(|E_N(t)|\) concentrates around \(e^{-t}\) up to levels
\[
 t=\log N-A\log\log N
\]
with \(A\) sufficiently large. We therefore study the second moment of \(|E_N(t)|\) with respect to \(f\). On expanding the square, we are led to estimate the probability that high values occur simultaneously at two angles.

To see the accuracy needed, we first restrict both angles to the minor arcs and keep only the integers whose largest prime factor exceeds a suitable cutoff \(y\) and occurs to the first power. Denote this sum by \(Z_y\) and put \(B_\theta:=\{|Z_y(\theta)|^2>Nt\}\). At one angle we expect \(\PP_f(B_\theta)\sim e^{-t}=\frac{(\log N)^A}{N}\). For most pairs \((\theta,\phi)\), we need the estimate
\[
 \PP_f(B_\theta\cap B_\phi)\sim e^{-2t}=\frac{(\log N)^{2A}}{N^2}.
\]
Thus even an absolute error of order \(1/N\) in the joint probability would be much too large.

\smallskip
\noindent\emph{Comparison with Brownian motion.} In our work on short moving intervals~\cite{moving}, we introduced an \(aH\)-shift in analogy with the classical \(ab\)-shift. After this shift, the normalized sums over successive disjoint intervals of length \(H\) behaved like increments of Brownian motion, and expanding the variance of the empirical characteristic function brought pairs of intervals into the argument. Here, expanding the variance of \(|E_N(t)|\) brings pairs of angles into the argument in much the same way, which suggested comparing the sums with Brownian motion once again. Whereas in~\cite{moving} it sufficed to prove joint convergence in distribution for finitely many increments, near the maximum we need a relative error estimate for joint probabilities as small as \(N^{-2+o(1)}\).

To achieve this, we follow Hardy~\cite{hardy} and group the terms according to their largest prime factor, writing
\[
 Z_y(\theta)=\sum_{p>y} f(p)A_p(\theta),
 \qquad
 A_p(\theta):=\sum_{\substack{m\le N/p\\P^+(m)<p}} f(m)e(pm\theta).
\]
When we come to choose \(f(p)\), both \(A_p(\theta)\) and \(A_p(\phi)\) are already determined, so the two sums form a vector-valued martingale as \(p\) runs through the primes in increasing order. For each prime we start a complex Brownian motion at the origin and take the point where it first reaches the unit circle for \(f(p)\), using independent Brownian motions for different primes and the same path at both angles for each prime. This embeds the discrete martingale into a continuous one, allowing us to stop the process partway through a single increment.

The exit time is random, and the point of exit enters into the coefficients at subsequent primes. Motivated by the barrier events of Harper, Soundararajan and Xu~\cite{HSX}, we impose a deterministic upper bound on the matrix of quadratic covariations, slightly larger than the target covariance matrix, and stop each path as soon as continuing it would violate this bound in some direction. We then add a conditionally Gaussian vector whose covariance matrix is the difference between this upper bound and the matrix of quadratic covariations at the stopping time. By an exponential martingale argument and rescaling, we obtain two independent standard complex Gaussians. It remains to show that with sufficiently high probability no path is stopped early and the correction is small. In Theorem~\ref{th:coupling} we carry this out for an arbitrary number of sums with predictable coefficients.

\smallskip
\noindent\emph{Random exponential sums over smooth numbers.} Increasing \(y\) shortens the sums \(A_p\), but leaves more \(y\)-smooth integers, whose contribution must be bounded simultaneously for all angles. Writing \(L=\log N\) and \(\ell=\log L\) as above, we prove in Theorem~\ref{th:smooth} that for every fixed \(K>0\),
\[
 \E_f\max_{\theta\in\T}
 \left|\sum_{\substack{n\le N\\P^+(n)\le y}}f(n)e(n\theta)\right|
 \ll_K \sqrt N\exp\left(-c_K\sqrt{\frac L\ell}\right),
\]
uniformly for \(2\le y\le\exp(K\sqrt L\,\ell^{3/2})\). If \(\Psi(N,y)\) denotes the number of terms, then Parseval's identity already gives \(\sqrt{\Psi(N,y)}\) as a lower bound for every \(f\), and at the upper endpoint \(y=\exp(K\sqrt L\,\ell^{3/2})\) this shows that the exponent has the right order of magnitude (see the remark after Theorem~\ref{th:smooth}). By contrast, at \(\theta=0\), Hardy and Xu~\cite[Theorem~1.1]{hx} showed that the expected absolute value is \(o(\sqrt{\Psi(N,y)})\) uniformly for \(2\le y\le N\). For estimates with deterministic multiplicative coefficients and an additive twist, see Granville and Lamzouri~\cite[Theorem~1.2]{gl}.

Consider, for instance, the square-free integers with \(r\) prime factors. Estimating the \(2k\)-th moment directly via the divisor bound introduces a factor \(k^r\) in the square of the \(L^{2k}\) norm. We would instead like to take moments over only a few prime factors of each integer, but a prime chosen for one integer may occur among the remaining factors of another.

To separate them, we color only the sufficiently large primes red or blue at random and keep the integers with exactly \(j\) red prime factors, where \(j\) is small compared with \(r\). Fixing the values of \(f\) on the blue primes, we take moments over the red primes, reducing the factor from \(k^r\) to \(k^j\), while the remaining quadratic sum over the blue primes is controlled on the minor arcs via rational approximation and on the remaining small major arcs directly. Grouping the integers according to how many large prime factors they have ensures that each integer is kept with the same probability, so averaging over the colorings recovers the original sum. We use this coloring argument a second time at a fixed angle on the minor arcs, where we need an exceptional probability smaller than any given power of \(1/N\).

\smallskip
\noindent\emph{The major and minor arcs.} For the Brownian comparison we have to estimate
\[
 \sum_{p>y}|A_p(\theta)|^2
 \quad\text{and}\quad
 \sum_{p>y}A_p(\theta)\overline{A_p(\phi)}.
\]
There is a further difficulty in estimating the second sum. On an exceptional set \(\mathcal B\) of pairs we bound the joint probability by the probability at a single angle; after dividing by \(e^{-2t}\), these pairs contribute at most a constant multiple of
\[
 e^t|\mathcal B|=\frac{N|\mathcal B|}{(\log N)^A}.
\]
A bound of the form \(|\mathcal B|\le N^{-1+o(1)}\), which would suffice at height \(cH_N\) for fixed \(c<1\), is no longer sufficient here.

On expanding the two sums, we write the two indices in \(A_p\) as \(du,dv\) with \((u,v)=1\). Since \(f(u)\overline{f(v)}\) does not depend on \(d\), we can sum over \(p\) and \(d\) first. For the variance the phase is \(pd(u-v)\theta\), and we use the rational approximation to \(\theta\) on the minor arcs. For the covariance the phase is \(pd(u\theta-v\phi)\). Here we use the observation that for any two distinct reduced fractions, the corresponding linear forms \(u\theta-v\phi\) are independent modulo one when \((\theta,\phi)\) is uniform on \(\T^2\). Once \(\max(u,v)\) exceeds a sufficiently large power of \(\log N\), a single term is already small, so we can allow one large coefficient in each dyadic range and discard only those pairs for which two occur. In Section~\ref{sec:approx} we obtain in this way \(|\mathcal B|\ll \frac{(\log N)^{700}}{N}\).

It remains to treat the major arcs. Even a single point on these arcs could affect the maximum; moreover, their total length, though \(N^{-1+o(1)}\), may still exceed \(e^{-t}\). In Section~\ref{sec:major} we show that almost surely \(F_n(\theta)=o(H_n)\) throughout these arcs. The main difficulty is to obtain this estimate simultaneously for all endpoints. On a block \(2^L\le n\le 2^{2L}\) (with a common logarithmic scale \(L\), so that \(\log n\asymp L\)), estimating the second moment of the conditional variance separately on each dyadic interval \([X,2X]\) and summing the bounds costs a factor \(L\). To avoid this loss, we use a common cutoff \(y\) throughout the block and average over a short interval about the largest prime factor as well as over reduced residue classes. A change of variables removes the endpoint from the exponential, allowing us to control the maximum over endpoints by bounding the total variation of the remaining weights. Near rationals with small denominators we use a coarser grid of endpoints to keep the loss in the second moment small, whereas on the rest of the major arcs a fourth moment estimate allows us to use a finer grid.

\smallskip
\noindent\emph{Completion of the proofs.} In Section~\ref{sec:extremes} we combine these estimates to prove Theorems~\ref{th:main} and~\ref{th:volume} (together with the almost sure part of Corollary~\ref{cor:split}), and we also treat sums restricted to integers with a large prime factor in Section~\ref{sec:hardy}. In Section~\ref{sec:geometry} we use the same estimate at two angles to bound the energy of normalized Lebesgue measure on the high points of the minor arcs and thereby establish Theorem~\ref{th:geometry}. Finally, in Section~\ref{sec:saturation} we prove Corollary~\ref{cor:moments}, Theorem~\ref{th:joint} and the remaining assertions of Corollary~\ref{cor:split}, showing that a short arc about zero already accounts for the growth of the expected high moments.

\smallskip
\noindent\emph{Related work.} While finishing this paper, we learned that Koide~\cite{koide} also claims to prove the almost sure form of the conjecture of Benatar, Nishry and Rodgers in the Steinhaus case and to obtain a limiting distribution for the maximum. Our work is independent of his and uses a different method based on Brownian motion.

\section{Martingales and comparison with Brownian motion}\label{sec:reduction}
\subsection{The first two moments of the measure}
Fix an interval \(I\) and a level \(t\). For a given \(f\) we have to estimate the integral
\[
 e^t|I\cap E_N(t)|=e^t\int_I\one_{\{|F_N(\theta)|^2>Nt\}}\,\dd\theta .
\]
We shall first restrict the integral to the minor arcs and replace \(F_N\) by a sum \(Z\) over integers with a large prime factor. To see what is needed, let \(\mathcal D\subseteq\T\), put \(B_\theta:=\{|Z(\theta)|^2>Nt\}\) and write \(Y:=e^t\int_{I\cap\mathcal D}\one_{B_\theta}\,\dd\theta\). By Fubini's theorem, we have \(\E_f Y=e^t\int_{I\cap\mathcal D}\PP_f(B_\theta)\,\dd\theta\). Applying the same argument to \(Y^2\), we obtain
\[
 \E_f Y^2=e^{2t}\iint_{(I\cap\mathcal D)^2}
 \PP_f(B_\theta\cap B_\phi)\,\dd\theta\,\dd\phi .
\]
Suppose that \(\PP_f(B_\theta)=e^{-t}(1+O(\eta))\) throughout \(\mathcal D\), with \(0<\eta<1\), and that \(\PP_f(B_\theta\cap B_\phi)=e^{-2t}(1+O(\eta))\) outside a set \(\mathcal B\subseteq\mathcal D^2\). On \(\mathcal B\) we bound the joint probability by \(\PP_f(B_\theta)\). Write \(J=I\cap\mathcal D\) and \(b=|\mathcal B\cap J^2|\). For \(t\ge0\), the first estimate gives \(\E_fY=|J|+O(\eta|J|)\). Splitting the double integral according to whether \((\theta,\phi)\) belongs to \(\mathcal B\), we obtain
\[
 \E_fY^2=(|J|^2-b)(1+O(\eta))+O(e^{2t}e^{-t}b)
       =|J|^2+O(\eta+e^tb).
\]
It follows that
\[
 \E_f(Y-|I|)^2
 =\E_fY^2-2|I|\E_fY+|I|^2
 =(|I|-|J|)^2+O(\eta+e^tb).
\]
Since \(0\le |I|-|J|\le|\T\setminus\mathcal D|\), we have
\begin{equation}\label{reduction:second}
 \E_f\big|Y-|I|\big|^2\ll
 \eta+e^t|\mathcal B|+|\T\setminus\mathcal D|^2 .
\end{equation}
In particular, if \(t=\log N-A\log\log N\), we need to bound \(|\mathcal B|\) by \(N^{-1}\) times a power of \(\log N\) smaller than \(A\). A bound of the form \(N^{-1+o(1)}\) would suffice at each level \(c^2\log N\) with \(c<1\) fixed.

The contribution of the omitted arcs to \(e^t|I\cap E_N(t)|\) is trivially at most \(e^t|\T\setminus\mathcal D|\). For our choice of major arcs this need not tend to zero near the maximum. We shall show directly that almost surely these arcs eventually contain no points at such levels.

\subsection{Separating the largest prime factor}\label{sec:rough}
Write \(P^+(n)\) for the largest prime factor of \(n\), with \(P^+(1)=1\), and let \(\omega(n)\) count its distinct prime factors. For \(1\le y\le N\) put
\[
 S_N(y;\theta):=\sum_{\substack{n\le N\\P^+(n)\le y}}f(n)e(n\theta).
\]
Write \(T_y(\theta):=F_N(\theta)-S_N(y;\theta)\). For each \(p>y\) we collect the terms with largest prime factor \(p\) occurring just once. Write
\[
 A_p(\theta):=\sum_{\substack{m\le N/p\\ P^+(m)<p}}f(m)e(pm\theta).
\]
Let \(Z_y:=\sum_{p>y}f(p)A_p\) and \(V_y:=\sum_{p>y}|A_p|^2\). Since \(A_p\) depends only on the values of \(f\) at primes smaller than \(p\), the sum of the conditional second moments of the increments of \(Z_y\) is \(V_y\). We have
\[
 F_N=Z_y+R_y+S_N(y),
\]
where \(R_y\) is the sum over \(n\le N\) with \(p=P^+(n)>y\) and \(p^2\mid n\). Write \(Nv_N(y)\) for the number of terms in \(Z_y\), the diagonal contribution to \(V_y\). For two angles the corresponding conditional covariance is
\[
 C_y(\theta,\phi):=\sum_{p>y}A_p(\theta)\overline{A_p(\phi)}.
\]
Indeed, with \(\mathcal F_{p^-}:=\sigma(f(q):q<p,\ q\ {\rm prime})\) and \(D_p(\theta):=f(p)A_p(\theta)\), we have \(\E(D_p(\theta)\mid\mathcal F_{p^-})=0\) and \(\E(D_p(\theta)D_p(\phi)\mid\mathcal F_{p^-})=0\), since \(\E f(p)^j=0\) for every nonzero integer \(j\). On the other hand, since \(|f(p)|=1\), we have
\[
 \E(D_p(\theta)\overline{D_p(\phi)}\mid\mathcal F_{p^-})
 =A_p(\theta)\overline{A_p(\phi)}.
\]
By the orthogonality of the values of \(f\), we also obtain
\[
 \E_f V_y(\theta)=\sum_{p>y}\sum_{\substack{m\le N/p\\P^+(m)<p}}1
 =Nv_N(y).
\]

For fixed \(\theta\), \(|z|=1\) and \(u,B>0\) we have
\begin{equation}\label{rough:exp}
 \PP\{\Re(\bar z Z_y)>u,\ V_y\le B\}\le\exp(-u^2/B).
\end{equation}
To prove this, note that the conditional exponential moment at \(p\) is \(I_0(t|A_p|)\), where
\[
 I_0(u):=\frac{1}{2\pi}\int_0^{2\pi}\exp(u\cos x)\,dx
       \le e^{u^2/4}.
\]
Expanding the exponentials of \(ue^{ix}/2\) and \(ue^{-ix}/2\) and integrating leaves only the equal powers, whence
\[
 I_0(u)=\sum_{j\ge0}\frac{(u^2/4)^j}{(j!)^2}
 \le\sum_{j\ge0}\frac{(u^2/4)^j}{j!}.
\]
For \(t>0\) write \(W_p:=\exp(t\Re(\bar zD_p)-t^2|A_p|^2/4)\). By the above estimate, we have
\[
 \E(W_p\mid\mathcal F_{p^-})=e^{-t^2|A_p|^2/4}I_0(t|A_p|)\le1.
\]
Taking conditional expectations successively, we obtain \(\E\prod_{p>y}W_p\le1\). Hence by Markov's inequality we have
\[
 \PP\{\Re(\bar z Z_y)>u,\ V_y\le B\}
 \le e^{-tu+t^2B/4}\E\prod_{p>y}W_p
 \le e^{-tu+t^2B/4}.
\]
The minimum over \(t>0\) occurs at \(t=2u/B\).

\subsection{A Gaussian coupling for Steinhaus martingales}\label{sec:bm}
The estimate \eqref{rough:exp} gives an upper bound. To apply \eqref{reduction:second}, however, we need asymptotic formulae for the probabilities at one and at two angles. We therefore compare \(Z_y\) at one or two angles with a Gaussian vector. We state the result for arbitrary predictable coefficients. For related stopping and covariance completion arguments see Belloni and Oliveira~\cite[Appendix~A.3]{bo} and Part~1 of the proof of Lemma~SA.8 in the supplementary material to Cattaneo, Masini and Underwood~\cite{cmu}. In our application the probability that the coupling error exceeds a given threshold must be small compared with the probability of two simultaneous high values.

\begin{theorem}\label{th:coupling}
Let \(X_1,\ldots,X_n\) be independent uniform random variables on the unit circle, independent of a sigma-field \(\mathcal F_0\). Let \(a_p\in\mathbb C^d\) be measurable with respect to \(\sigma(\mathcal F_0,X_1,\ldots,X_{p-1})\) and put
\[
 M:=\sum_{p=1}^n a_p X_p,\qquad V:=\sum_{p=1}^n a_pa_p^*.
\]
Suppose \(0<b<1,\ 0<\delta<1/2\) and
\[
 \PP\{\|V-I_d\|_{\rm op}>\delta\ \text{or}\
             \max_p\|a_p\|_2>b\}\le\varepsilon .
\]
For any \(0<r<1\) there is, on an extension, a standard complex Gaussian vector \(G_0\) independent of \(\mathcal F_0\) such that for every \(u>0\)
\[
 \PP(\|M-G_0\|_2>u)\le\varepsilon+
 C\exp(Cd-cr^2/b^2)+C\exp(Cd-cu^2/(\delta+r)).
\]
Here \(c,C>0\) are absolute, and each complex coordinate has second absolute moment one.
\end{theorem}
\begin{proof}
For each \(p\) take an independent standard complex Brownian motion \(\mathcal W_p=(B_{p,1}+iB_{p,2})/\sqrt2\) starting at zero, independent of the initial information. Write
\[
 \xi_p:=\inf\{s:|\mathcal W_p(s)|=1\},\qquad X_p:=\mathcal W_p(\xi_p).
\]
If the variables \(X_p\) are given, we sample the paths independently, each according to its conditional law given that it exits the unit disc at \(X_p\). For the Brownian facts used here see~\cite[Chapter~2]{mp}. If \(A\) is an arc of the unit circle and \(D\subseteq[0,\infty)\) is Borel, rotation invariance and averaging the rotation give
\begin{align*}
 \PP(X_p\in A,\xi_p\in D)
 &=\int_0^1\PP(e(t)X_p\in A,\xi_p\in D)\,\dd t
 =\frac{\operatorname{length}(A)}{2\pi}\PP(\xi_p\in D).
\end{align*}
Consequently the \(\xi_p\) remain independent with their original laws given \(\mathcal H=\sigma(\mathcal F_0,X_1,\ldots,X_n)\). Put \(\rho=\PP(|\mathcal W_p(1)|\le2)<1\). If \(\xi_p>m\), then each of the first \(m\) unit increments has modulus at most \(2\). By independence, we have
\[
 \PP(\xi_p>m)\le
 \prod_{j=1}^m\PP(|\mathcal W_p(j)-\mathcal W_p(j-1)|\le2)=\rho^m.
\]
Stopping the martingale \(|\mathcal W_p(s)|^2-s\) at \(s\wedge\xi_p\) and applying bounded convergence to the squared modulus, we obtain
\[
 \E\xi_p=\lim_{s\to\infty}\E(s\wedge\xi_p)
 =\lim_{s\to\infty}\E|\mathcal W_p(s\wedge\xi_p)|^2=1.
\]

Let \(b_p\) be the real vector of \(a_p\), with real parts first, and let \(J_0(u,v)=(-v,u)\). The covariance per unit time of the real vector of \(a_p\mathcal W_p\) is
\[
 Q_p=\tfrac12\big(b_pb_p^{\mathsf T}+
                 (J_0b_p)(J_0b_p)^{\mathsf T}\big).
\]
Indeed, the displacement in real coordinates is \((b_pB_{p,1}+J_0b_pB_{p,2})/\sqrt2\). Multiplying the blocks, we obtain
\[
 2\sum_pQ_p=\begin{pmatrix}\Re V&-\Im V\\\Im V&\Re V\end{pmatrix}.
\]
Put \(\gamma=\delta+r\). On the event \(\|V-I_d\|_{\rm op}\le\delta\) and \(\max_p\|a_p\|_2\le b\), we have \(\|\sum_p Q_p-\id/2\|\le\delta/2\). For each real unit vector \(v\), let \(w_p:=v^{\mathsf T}Q_pv\). Since \(0\le w_p\le\|a_p\|_2^2/2\le b^2/2\), we obtain
\[
 \sum_p w_p^2\le\max_p w_p\sum_p w_p\le b^2(1+\delta)/4.
\]
Since \(\xi_p\) has an exponential tail, we have \(\E[(\xi_p-1)^2e^{z_0|\xi_p-1|}]<\infty\) for some \(z_0>0\). For \(|z|\le z_0\), we have by Taylor's formula
\[
 \log\E e^{z(\xi_p-1)}
 \le \E(e^{z(\xi_p-1)}-1-z(\xi_p-1))\ll z^2.
\]
Since the weights are \(\mathcal H\)-measurable, for \(\lambda=c_0r/b^2\) with \(c_0\) sufficiently small we obtain
\[
 \PP\left(\left|\sum_p w_p(\xi_p-1)\right|>r/4\mid\mathcal H\right) \le 2\exp\left\{-\lambda r/4+C\lambda^2\sum_p w_p^2\right\} \le 2\exp(-cr^2/b^2).
\]
Take a maximal \(1/4\)-separated subset \(\mathcal N\) of the unit sphere. The disjoint open balls of radius \(1/8\) about its points lie in the ball of radius \(9/8\), so \(|\mathcal N|\le9^{2d}\). For any real symmetric \(D\) and any unit vector \(v\) choose \(w\in\mathcal N\) within \(1/4\) of \(v\). Then
\[
 |v^{\mathsf T}Dv|\le |w^{\mathsf T}Dw|+2\|D\|\|v-w\|_2.
\]
Taking the supremum over \(v\), we obtain
\[
 \|D\|\le2\max_{w\in\mathcal N}|w^{\mathsf T}Dw|.
\]
Apply this to \(D=\sum_p(\xi_p-1)Q_p\). Outside the union of the preceding exceptional events the error is at most \(r/2+\delta/2\le\gamma\). On removing the conditioning we obtain
\begin{equation}\label{clock}
 \PP\left(\left\|\sum_p\xi_pQ_p-\id/2\right\|>\gamma\right)
 \le\varepsilon+2\exp(Cd-cr^2/b^2).
\end{equation}
We now reveal the Brownian paths one at a time, in increasing order of the indices. To account for the dependence of the coefficients on earlier exit points, put \(\mathcal G_0:=\mathcal F_0\) and
\[
 \mathcal G_p:=\sigma(\mathcal F_0,\mathcal W_j:1\le j\le p).
\]
Let \(\Sigma:=(1/2+2\gamma)\id\) and \(H_0:=0\). At step \(p\) put
\[
 r_p:=\sup\{r\ge0:H_{p-1}+rQ_p\preceq\Sigma\},\qquad
 \tau_p:=\xi_p\wedge r_p .
\]
Here \(\preceq\) is the order on symmetric matrices and \(r_p=\infty\) if \(Q_p=0\). Let \(Y_p\) be the real vector of \(a_p\mathcal W_p(\tau_p)\) and put \(H_p:=H_{p-1}+\tau_pQ_p\). In defining the subsequent coefficients, we continue to use the original exit point \(X_p=\mathcal W_p(\xi_p)\), even if \(\tau_p<\xi_p\). Both \(Q_p\) and \(H_{p-1}\) are \(\mathcal G_{p-1}\)-measurable. If \(Q_p\ne0\), we have
\[
 r_p=\inf_{\substack{v\in\mathbb Q^{2d}\\ v^{\mathsf T}Q_pv>0}}
 \frac{v^{\mathsf T}(\Sigma-H_{p-1})v}{v^{\mathsf T}Q_pv}.
\]
Here we used the fact that the quadratic form inequalities on rational vectors extend to all vectors by continuity. Thus \(r_p\) is \(\mathcal G_{p-1}\)-measurable and
\[
 0\preceq H_{p-1}\preceq H_p=H_{p-1}+\tau_pQ_p\preceq\Sigma.
\]
During step \(p\) we use the filtration
\[
 \mathcal G_{p,s}:=\mathcal G_{p-1}\vee\sigma(\mathcal W_p(t):0\le t\le s).
\]
Since \(\{\tau_p\le s\}=\{r_p\le s\}\cup\{\xi_p\le s\}\in\mathcal G_{p,s}\), \(\tau_p\) is a stopping time for this filtration. For each real vector \(z\), by the exponential martingale property of Brownian motion we have
\[
 \E\left(\exp\bigl(i z^{\mathsf T}Y_p+
        \tfrac12\tau_p z^{\mathsf T}Q_p z\bigr)
           \,\middle|\,\mathcal G_{p-1}\right)=1.
\]
To justify optional stopping, we first stop at \(\tau_p\wedge m\). Since \(r_p\) and \(Q_p\) are \(\mathcal G_{p-1}\)-measurable and the modulus of the stopped exponential is bounded by \(\exp(z^{\mathsf T}\Sigma z/2)\), we may let \(m\to\infty\) by bounded convergence. Thus for \(H_p=\sum_{j\le p}\tau_jQ_j\) and
\[
 U_p=\exp\left(i z^{\mathsf T}\sum_{j\le p}Y_j+
                         \tfrac12z^{\mathsf T}H_pz\right),
\]
we have \(\E(U_p\mid\mathcal G_{p-1})=U_{p-1}\), hence \(\E(U_n\mid\mathcal F_0)=1\). Write \(Y=\sum Y_p,\ H=H_n\). Let \(G\) be a standard Gaussian vector in \(\mathbb R^{2d}\), independent of \(\mathcal G_n\). Conditioning first on \(\mathcal G_n\), we obtain
\[
 \E\left(e^{iz^{\mathsf T}(Y+(\Sigma-H)^{1/2}G)}
                \mid\mathcal F_0\right)
 =\E\left(e^{iz^{\mathsf T}Y-z^{\mathsf T}(\Sigma-H)z/2}
                \mid\mathcal F_0\right)
 =e^{-z^{\mathsf T}\Sigma z/2}\E(U_n\mid\mathcal F_0)
 =e^{-z^{\mathsf T}\Sigma z/2}.
\]
Let \(G_0\) denote the complex vector corresponding to \((Y+(\Sigma-H)^{1/2}G)/\sqrt{1+4\gamma}\). Since \(\Sigma/(1+4\gamma)=\id/2\), the conditional characteristic function of its real representation given \(\mathcal F_0\) is \(e^{-\|z\|_2^2/4}\). Hence \(G_0\) is a standard complex Gaussian vector independent of \(\mathcal F_0\). Off the event in \eqref{clock} we have, for every \(p\),
\[
 \sum_{j\le p}\xi_j Q_j\preceq\sum_{j\le n}\xi_jQ_j
 \preceq(1/2+\gamma)\id\preceq\Sigma .
\]
Inductively \(H_{p-1}=\sum_{j<p}\xi_jQ_j\) implies \(r_p\ge\xi_p\). Thus \(Y=M\) in real coordinates, and
\[
 0\preceq\Sigma-H\preceq(1/2+2\gamma)\id-(1/2-\gamma)\id=3\gamma\id.
\]
In particular
\[
 M-G_0=(\sqrt{1+4\gamma}-1)G_0-(\Sigma-H)^{1/2}G .
\]
The second term has norm at most \(\sqrt{3\gamma}\|G\|_2\), and the first has norm at most \(2\gamma\|G_0\|_2\), since \(\sqrt{1+4\gamma}-1\le2\gamma\). For a standard real Gaussian \(D\) in dimension \(2d\), \(\E\exp(\|D\|_2^2/4)=2^d\), and \(\sqrt2\|G_0\|_2\) has the law of \(\|D\|_2\). Thus the additional probability of error is bounded by
\[
 \PP(\sqrt{3\gamma}\|G\|_2>u/2)+\PP(2\gamma\|G_0\|_2>u/2)
 \le 2^d(e^{-u^2/(48\gamma)}+e^{-u^2/(32\gamma^2)})
 \ll e^{Cd-cu^2/\gamma},
\]
since \(\gamma<3/2\). Combining this with \eqref{clock} proves the theorem.
\end{proof}

\begin{corollary}\label{cor:radial}
For fixed \(d\), suppose \(x\to\infty\), \(\delta x^4+bx^5=o(1)\) and \(\varepsilon=o(e^{-dx^2})\). Then uniformly for \(0\le u_i\le x\),
\[
 \PP\{|M_i|>u_i,\ 1\le i\le d\}
 =(1+o(1))\exp\left(-\sum_i u_i^2\right),
\]
where \(M_i\) denotes the \(i\)-th coordinate of \(M\).
\end{corollary}
\begin{proof}
Take \(r=Kbx\) and \(u=Kx\sqrt{\delta+r}\) with \(K\) sufficiently large in terms of \(d\). Then \(r=o(1)\) and
\[
 (ux)^2=K^2\delta x^4+K^3bx^5=o(1),\qquad
 r^2/b^2=u^2/(\delta+r)=K^2x^2.
\]
Thus \(p_0=\PP(\|M-G_0\|_2>u)\le\varepsilon+O_d(e^{-cK^2x^2}) =o(e^{-dx^2})\). By independence of the Gaussian coordinates, we obtain
\[
 e^{-\sum_i(u_i+u)^2}-p_0
 \le\PP(|M_i|>u_i,\ 1\le i\le d)
 \le e^{-\sum_i(u_i-u)_+^2}+p_0 .
\]
Divide by \(e^{-\sum_i u_i^2}\ge e^{-dx^2}\) and use \(\sum_i|(u_i\pm u)_+^2-u_i^2|\le d(2xu+u^2)=o(1)\).
\end{proof}

\subsection{The estimates needed for the comparison}
At two angles take \(a_p=N^{-1/2}(A_p(\theta),A_p(\phi))^{\mathsf T}\). The matrix in Theorem~\ref{th:coupling} is then
\[
 V=\frac1N\begin{pmatrix}
 V_y(\theta)&C_y(\theta,\phi)\\
 \overline{C_y(\theta,\phi)}&V_y(\phi)
 \end{pmatrix}.
\]
For example, for \(0\le t\le\log N\) we may take \(\delta=(\log N)^{-78}\) and \(b=2(\log N)^{-100}\). If the hypotheses fail with probability \(O(N^{-18})\), the theorem with \(r=(\log N)^{-70}\) and \(u=4(\log N)^{-30}\) allows a relative error \(O((\log N)^{-29})\) in both probabilities by shifting the radii by \(u\). Thus we have to estimate \(V_y\) at every point of the minor arcs and \(C_y\) outside a small set of pairs.

Increasing \(y\) shortens the sums \(A_p\) and makes it easier to estimate these quantities. On the other hand, the sum over smooth numbers then contains more terms. We shall take \(\log y\) to be a sufficiently large constant multiple of \(\Lambda_N\). We begin with the estimate for the smooth numbers at this cutoff.

\section{Random exponential sums over smooth numbers}\label{sec:smooth}
Write \(R=\sqrt{L/\ell}\), and let \(\|\cdot\|_\infty\) denote the supremum over \(\T\). Recall from Section~\ref{sec:rough} that \(S_N(Y;\theta)\) is the contribution to \(F_N(\theta)\) from the integers with \(P^+(n)\le Y\). We shall also need the estimate with some restrictions on the prime factors of \(n\).
\begin{theorem}\label{th:smooth}
For every fixed \(K>0\) there is \(c_K>0\) such that, uniformly over deterministic \(2\le Y\le\exp(K\sqrt L\,\ell^{3/2})\),
\[
 \E\|S_N(Y)\|_\infty\ll_K \sqrt N\,e^{-c_K R}.
\]
We may also restrict \(P^+(n)\) to a subinterval of \([1,Y]\), \(\omega(n)\) to an interval, and the number of distinct prime factors of \(n\) in a given set of primes to an interval. All intervals and the set of primes are deterministic. These restrictions may be imposed simultaneously.
\end{theorem}

\begin{remark}
Write \(\Psi(N,Y):=\#\{n\le N:P^+(n)\le Y\}\). For the unrestricted sum we have, by Parseval's identity,
\[
 \|S_N(Y)\|_\infty\ge
 \left(\int_{\T}|S_N(Y;\theta)|^2\,\dd\theta\right)^{1/2}
 =\sqrt{\Psi(N,Y)}.
\]
Take \(Y=\exp(K\Lambda_N)\), so that \(u=\frac{\log N}{\log Y}=\frac{R}{K\ell}\). By Hildebrand's estimate and the asymptotic formula for the Dickman function (see~\cite[Section~2.1]{harpersmooth}),
\[
 \sqrt{\Psi(N,Y)}
 =\sqrt N\exp\left\{-\left(\tfrac12+o(1)\right)u\log u\right\}
 =\sqrt N\exp\left\{-\left(\frac1{4K}+o(1)\right)R\right\}.
\]
Thus at this endpoint we cannot replace \(R\) in the exponent of Theorem~\ref{th:smooth} by a function of larger order.
\end{remark}

\subsection{Moment estimates}
We shall need a moment bound both for sums over integers and for the sums over reduced fractions occurring in the expansion of \(V_y\). The following inequality also follows from Ricard and Xu~\cite[Corollary~4]{rx} by grouping the terms according to the set of primes dividing \(uv\) and applying \mbox{Cauchy-Schwarz} to the exponents of these primes. We include a short elementary proof.

\begin{lemma}\label{lem:fractions}
For an integer \(k\ge2\) put \(w_k(n)=(Ck)^{\omega(n)}\prod_{p^a\parallel n}(a+1)^2\), for an absolute \(C\). For a finite sum on distinct reduced positive rational numbers one has
\begin{equation}\label{rough:tensor}
 \left\|\sum_{(u,v)=1} b_{u,v}f(u)\overline{f(v)}\right\|_{2k}^{\,2}
 \le\sum_{(u,v)=1}|b_{u,v}|^2w_k(u)w_k(v).
\end{equation}
\end{lemma}
\begin{proof}
In this section \(\|\cdot\|_r\) denotes an \(L^r\) norm over \(f\). We first prove the estimate for a single prime. Write \(P(z)=a_0+\sum_{j\ne0}a_jz^j=a_0+g\) and \(B=\sum_{j\ne0}|a_j|\). Suppose that \(a_0\ne0\) and \(B/|a_0|\le1/k\). On expanding \(|P|^{2k}\) and integrating over the unit circle, the linear terms vanish. Writing \(\eta=B/|a_0|\), we obtain
\[
 \frac{\|P\|_{2k}^{2k}}{|a_0|^{2k}}
 \le 1+\sum_{m=2}^{2k}\binom{2k}{m}\eta^m
 \le 1+C k^2\eta^2,
\]
since \(\sum_{m\ge2}(2k\eta)^m/m!\le(2k\eta)^2e^2\). By concavity, we have
\[
 \|P\|_{2k}^2\le |a_0|^2(1+Ck^2\eta^2)^{1/k}
 \le |a_0|^2(1+Ck\eta^2)=|a_0|^2+CkB^2.
\]
If \(B>|a_0|/k\), the same conclusion follows from \((|a_0|+B)^2\le |a_0|^2+(2k+1)B^2\), which also covers \(a_0=B=0\). By the \mbox{Cauchy-Schwarz} inequality, we have
\[
 B^2\le\Big(\sum_{j\ne0}(|j|+1)^{-2}\Big)
             \sum_{j\ne0}(|j|+1)^2|a_j|^2.
\]

Now allow the \(a_j\) to depend on all the other prime values. We first apply the preceding inequality with these values fixed. Taking the \(L^k\) norm in the remaining variables, we obtain
\[
 \left\|\sum_j a_j f(p)^j\right\|_{2k}^2
 \le \|a_0\|_{2k}^2+
       Ck\sum_{j\ne0}(|j|+1)^2\|a_j\|_{2k}^2.
\]
Indeed, writing \(\E_p\) for the average in \(f(p)\) alone, the left side is \(\|(\E_p|P|^{2k})^{1/k}\|_k\), and \(\||a_j|^2\|_k=\|a_j\|_{2k}^2\). Iterating over the primes for a Laurent polynomial of finite support, we obtain
\[
 \left\|\sum_\alpha b_\alpha\prod_p f(p)^{\alpha_p}\right\|_{2k}^2
 \le\sum_\alpha |b_\alpha|^2
       \prod_{\alpha_p\ne0}Ck(1+|\alpha_p|)^2 .
\]
The map \((u,v)\mapsto(\nu_p(u)-\nu_p(v))_p\) on reduced fractions is injective, since \(u=\prod_{\alpha_p>0}p^{\alpha_p}\) and \(v=\prod_{\alpha_p<0}p^{-\alpha_p}\). Thus we have
\[
 \prod_{\alpha_p\ne0}Ck(1+|\alpha_p|)^2=w_k(u)w_k(v).
\]
This proves \eqref{rough:tensor}.
\end{proof}

For \(t=1+\frac{1}{\log(2k)}\), uniformly in \(X\ge1\),
\begin{equation}\label{rough:weight}
 \sum_{n\le X}w_k(n)^t \ll X\exp\big(C_1 k\log\log(3X)\big).
\end{equation}
Indeed, \(t<2\), \(k^{t-1}\le e\), and \(\sum_{a\ge1}(a+1)^{2t}p^{-a}\le p^{-1}\sum_{a\ge1}(a+1)^42^{1-a}\). Hence
\begin{align*}
 \sum_{n\le X} w_k(n)^t
 &\le X\prod_{p\le X}\left(1+(Ck)^t
                \sum_{a\ge1}\frac{(a+1)^{2t}}{p^a}\right)\\
 &\le X\exp\left(C'k\sum_{p\le X}p^{-1}\right)
 \le X\exp(C_1 k\log\log(3X)).
\end{align*}
For \(k=2\), the same argument shows that \(\sum_{n\le X}w_2(n)^2\ll X(\log(3X))^{C_0}\).

We shall use this estimate to pass from an unweighted sum of squares to the weighted sum in \eqref{rough:tensor}. Suppose that \(1\le U\le N\), \(U\le\max(u,v)<2U\), \(H=N/U\), \(|b_{u,v}|\le H\) and \(\sum |b_{u,v}|^2\le N^2e^{-d}\). Put \(a_{u,v}=|b_{u,v}/H|^2\le1\). By H\"older's inequality, we have
\begin{equation}\label{rough:holder}
 \sum |b_{u,v}|^2 w_k(u)w_k(v)
 \ll N^2\exp\bigl(-d/(1+\log(2k))+C_3 k\ell\bigr).
\end{equation}
Indeed, with \(t'=\frac{t}{t-1}=1+\log(2k)\), the left hand side is at most
\[
 H^2\left(\sum a_{u,v}\right)^{1/t'}
       \left(\sum_{n\le2U}w_k(n)^t\right)^{2/t}
 \ll H^2(U^2e^{-d})^{1/t'}U^{2/t}\exp(C_3k\ell).
\]
Here \(a_{u,v}^{t'}\le a_{u,v}\) and \(HU=N\). For a set \(S\subseteq[1,N]\cap\mathbb Z\) with at most \(Ne^{-d}\) elements, we can use the same argument with \(v=1\). In this case the sum of the weights is at most \(|S|^{1/t'}(\sum_{n\le N}w_k(n)^t)^{1/t}\), so by \eqref{rough:tensor}, for any coefficients satisfying \(|a_n|\le1\), we have
\begin{equation}\label{rough:thin}
 \left\|\sum_{n\in S} a_n f(n)\right\|_{2k}^2
 \ll N\exp\bigl(-d/(1+\log(2k))+C_3 k\ell\bigr).
\end{equation}

We record a consequence for sums supported on few integers.
\begin{lemma}\label{lem:thin}
Let \(B\ge2\), \(K\) sufficiently large in terms of \(B\), and \(y=\exp(K\Lambda_N)\). For any deterministic \(S\subseteq[1,N]\cap \mathbb Z\) of size \(O(Ny^{-1/2})\) and deterministic \(|a_n|\le1\),
\[
 \PP_f\left(\left|\sum_{n\in S} a_nf(n)\right|>\sqrt N L^{-20}\right)
 \ll_B N^{-B-3}.
\]
\end{lemma}
\begin{proof}
Put \(P_S:=\sum_{n\in S}a_nf(n)\). Take \(k=\lfloor\sqrt{L/\ell}\rfloor\) and \(d=(K/2)\Lambda_N-O(1)\) in \eqref{rough:thin}. Since \(1+\log(2k)\sim\ell/2\) and \(k\ell\sim\sqrt{L\ell}\), we have
\[
 \|P_S\|_{2k}^2\ll N\exp\bigl(-(cK-C_0)\sqrt{L\ell}\bigr)
\]
for absolute constants \(c,C_0>0\). By Markov's inequality,
\begin{align*}
 \log\PP(|P_S|>\sqrt N L^{-20})
 &\le k\log\left(L^{40}\|P_S\|_{2k}^2/N\right)\\
 &\le k\{40\ell+O(1)-(cK-C_0)\sqrt{L\ell}\}
 \le -(B+3)L
\end{align*}
for \(cK>C_0+B+4\) and \(N\) sufficiently large.
\end{proof}

\subsection{A quadratic estimate for exponential sums}\label{sec:geometric}
We first consider square-free integers \(n\) with \(\omega(n)=r\). For \(r>L^{0.51}\) a moment estimate together with the bound for the number of such integers suffices. When \(r\le L^{0.51}\), applying \eqref{rough:tensor} directly incurs a factor \((4Ck)^r\) in the bound for the square of the norm. Instead we write \(n=gm\), where \(g\) is a product of just \(j\) of the prime factors of \(n\). By coloring the primes at random as in~\cite[Section~2.1]{cms}, we can fix the values of \(f\) on the primes dividing \(m\) and take moments over the primes dividing \(g\). The corresponding factor is now \((4Ck)^j\).

In the above decomposition the coefficient of \(f(g)\) is a sum over \(m\le N/g\) with phase \(e(gm\theta)\). On dividing the range of \(m\) into dyadic intervals \([M,2M)\) and applying the \mbox{Cauchy-Schwarz} inequality, we may extend the sum of squares over \(g\) to all positive integers \(t\le N/M\). We give the estimate for this sum with \(N\) replaced by \(X\), as we shall also need it with \(X=\lfloor N/a\rfloor\) for square-full \(a\).

Let \(1\le M\le X\le N\), with \(M\) a power of two, and set \(P=\lfloor X/M\rfloor\). Fix a deterministic set \(\mathcal S_M\subset [M,2M)\) of square-free integers each having exactly \(d\) prime divisors. A deterministic coefficient \(c_m\), \(|c_m|\le1\), may be assigned to each member of this set. Let \(\Delta\) run over the dyadic subintervals obtained by successively bisecting \([M,2M)\) down to intervals of length one, and put
\[
 Q_{M,X}(\phi)=\sum_{\Delta}\sum_{1\le t\le P}
  \left|\sum_{m\in\mathcal S_M\cap\Delta}c_m f(m)e(tm\phi)\right|^2 .
\]
Each pair of indices belongs to at most \(1+\log_2 M\) such intervals. On expanding the squares, the sum over \(t\) depends on the difference of the two indices, whereas the random factor depends on their ratio. Hence
\[
 W_{M,X}(\phi)=Q_{M,X}(\phi)-\mathbb E_f Q_{M,X}(\phi)
     =\sum_{\substack{(a,b)=1\\a\ne b}}
             C_{a,b}(\phi)\,f(a)\overline{f(b)} .
\]
For every reduced approximation \(\lvert\phi-A/q\rvert\le q^{-2}\) modulo one, with \(q\ge1\), we have
\begin{equation}\label{eq:geometric}
 \sum_{a,b}|C_{a,b}(\phi)|^2
 \ll L^6 X^2
       \left(\frac1M+\frac qX+\frac1P+\frac1q\right)^{1/2}.
\end{equation}
In particular the estimate does not require an ordering between \(M\) and \(P\).

To prove this estimate, put \(D_P(y)=\sum_{t=1}^P e(ty)\). If \(m_1/m_2=a/b\) with \((a,b)=1\), then \(m_1=la,\ m_2=lb\) and \(f(m_1)\overline{f(m_2)}=f(a)\overline{f(b)}\). Write
\[
 \nu(m_1,m_2)=\#\{\Delta:m_1,m_2\in\Delta\}.
\]
Then \(0\le\nu\le 1+\log_2 M\), and
\[
 C_{a,b}(\phi)=
 \sum_{\substack{l:\ la,lb\in\mathcal S_M}}
 \nu(la,lb)c_{la}\overline{c_{lb}}D_P(l(a-b)\phi).
\]
On the dyadic range \(U\le\max(a,b)<2U\), write \(h=a-b\) and \(D=2M/U\). We have \(0<|h|\le2U\) and \(l\le D\). Thus
\[
 |C_{a,b}(\phi)|^2\ll L^2D\sum_{l\le D}|D_P(lh\phi)|^2.
\]
There are \(O(U)\) pairs for a given difference \(h\). After summing over them we can collect the terms with a given \(n=l|h|\le4M\). There are at most \(2\tau(n)\) choices of \((l,h)\), giving
\[
 \sum_{\substack{a,b\\U\le\max(a,b)<2U}}|C_{a,b}(\phi)|^2
 \ll L^2 U D
       \sum_{1\le n\le4M}\tau(n)|D_P(n\phi)|^2.
\]
Here the factor \(2\) in \(2\tau(n)\) allows for both signs of \(h\).

For \(q\ge2\), two indices in a block of length at most \(q/2\) have difference \(h\) satisfying, if \(h\ne0\),
\[
 \|h\phi\|\ge\|hA/q\|-|h|q^{-2}\ge q^{-1}-(2q)^{-1}=1/(2q).
\]
Thus at most \(1+4qz\) frequencies in the block have distance at most \(z\) from zero, for \(0\le z\le1/2\). Since
\[
 |D_P(x)|\le\min(P,1/(2\|x\|)),
\]
ordering the distances increasingly bounds the contribution of one block by
\[
 P^2+O\left(\sum_{j\ge1}\min(P^2,q^2/j^2)\right)
 \ll P^2+P^2(q/P)+\frac{q^2}{1+q/P}\ll P^2+qP.
\]
Summing over the \(O(1+M/q)\) blocks, we obtain
\[
 \sum_{n\le4M}|D_P(n\phi)|^2\ll(1+M/q)(P+q)P.
\]
For \(q=1\) we take each integer as a separate block. To introduce the weight \(\tau(n)\), we first note that \(\tau(p^a)^2=(a+1)^2\le\binom{a+3}3\). By multiplicativity, \(\tau(n)^2\) is bounded by the number of ordered factorizations of \(n\) into four positive integers. Hence we have
\[
 \sum_{n\le4M}\tau(n)^2\le\sum_{abc\le4M}
       \left\lfloor\frac{4M}{abc}\right\rfloor\ll ML^3 .
\]
By the Cauchy-Schwarz inequality and the bound \(|D_P|\le P\), we obtain
\begin{align*}
 \sum_{n\le4M}\tau(n)|D_P(n\phi)|^2
 &\le\left(\sum_{n\le4M}\tau(n)^2\right)^{1/2}
       \left(\sum_{n\le4M}|D_P(n\phi)|^4\right)^{1/2}\\
 &\ll (ML^3)^{1/2}P\bigl((1+M/q)(P+q)P\bigr)^{1/2}\\
 &\ll L^{3/2}MP^2
 \left(\frac1M+\frac q{MP}+\frac1q+\frac1P\right)^{1/2}.
\end{align*}
Since \(UD=2M\), it follows that
\[
 \sum_{\substack{a,b\\U\le\max(a,b)<2U}}|C_{a,b}(\phi)|^2
 \ll L^{7/2}(MP)^2
 \left(\frac1M+\frac q{MP}+\frac1q+\frac1P\right)^{1/2}.
\]
We obtain \eqref{eq:geometric} on summing over the \(O(L)\) choices of \(U\) and using \(X/2\le MP\le X\).

We also need the diagonal contribution. By orthogonality only the pairs with equal indices contribute to the mean. Since \(\lvert\mathcal S_M\rvert\le 2M(\sum_{p\le 2N}1/p)^d/d!\), we have, uniformly in \(\phi\),
\begin{equation}\label{eq:geometric-diag}
 \mathbb E_f Q_{M,X}(\phi)
 \ll L P|\mathcal S_M| \ll L X(C\ell/d)^d .
\end{equation}
The last power is interpreted as one for \(d=0\). For \(d\ge1\), counting products of \(d\) distinct primes gives
\[
 \frac{|\mathcal S_M|}{2M}
 \le\sum_{m\in\mathcal S_M}\frac1m
 \le\frac1{d!}\left(\sum_{p\le 2N}\frac1p\right)^d
 \le(C\ell/d)^d.
\]
By orthogonality, we also have
\[
 \E_f Q_{M,X}(\phi)=P\sum_{m\in\mathcal S_M}|c_m|^2\nu(m,m)
 \le P(1+\log_2 M)|\mathcal S_M|.
\]

To estimate the fluctuations about this mean we shall use, for every integer \(k\ge1\),
\begin{equation}\label{eq:chaos}
 \|W_{M,X}(\phi)\|_{L^{2k}(f)}^2
 \le (Ck)^{2d}\sum_{a,b}|C_{a,b}(\phi)|^2 .
\end{equation}
For \(k\ge2\), since \(a\mid m_1\) and \(b\mid m_2\), it follows from the square-free condition that
\[
 w_k(a)w_k(b)=(4Ck)^{\omega(a)+\omega(b)}\le(4Ck)^{2d}.
\]
On enlarging \(C\), we obtain \eqref{eq:chaos} from \eqref{rough:tensor}. For \(k=1\) use \(\E f(a)\overline{f(b)f(a')}f(b')=\one_{\{ab'=a'b\}}\).

\subsection{Coloring the prime factors}\label{sec:lowcolor}
Fix \(K>0\) and suppose that \(\log Y\le K\sqrt L\,\ell^{3/2}\). We begin with square-free \(n\le N\) for which \(\omega(n)\) belongs to a fixed interval in \([0,L^{0.51}]\). We may also restrict \(P^+(n)\) to an interval in \([1,Y]\) and require that \(n\) be coprime to a given integer. Uniformly in these choices, we shall prove that
\begin{equation}\label{eq:color-low}
 \mathbb E\sup_\theta\left|\sum_n f(n)e(n\theta)\right|
 \ll_K \sqrt N\,e^{-c_K R}.
\end{equation}
By taking a difference it suffices to impose the condition \(P^+(n)\le Y'\) with \(Y'\le Y\). The terms with \(n\le N^{1/4}\) contribute at most \(N^{1/4}\). For the remaining terms fix \(r=\omega(n)\ge1\) and put \(w=\exp(L/(8r))\). We also fix \(v=\#\{p\mid n:p>w\}\). Since \(n>N^{1/4}\) and the product of the primes dividing \(n\) which are at most \(w\) is bounded by \(w^r=N^{1/8}\), we have \(Y^v>N^{1/8}\). Hence
\[
  c_K R/\ell\le L/(8\log Y)\le v\le r\le L^{0.51}.
\]
In particular \(\log r\ge\ell/2-O_K(\log\ell)\) uniformly.

We shall write \(n=gm\), where \(g\) is a product of \(j\) of the \(v\) prime factors of \(n\) exceeding \(w\). Each additional prime factor of \(g\) introduces a factor \(4Ck\) in our bound for the square of the norm. We would therefore like to keep \(j\) small. On the other hand, to apply \eqref{eq:geometric} we need a long sum over \(t\le P\). This is why we choose the prime factors of \(g\) among the larger prime factors of \(n\).

Put \(s=Dr\ell\), where we may take \(D=200\). For each dyadic interval \([M,2M)\) containing a corresponding \(m\), we have \(P=\lfloor N/M\rfloor\ge w^j/2\). In applying \eqref{eq:geometric} and subsequently taking moments, we require \(w^j\ge e^{100s}\). We also need \(j=o(v)\) and \(j\log Y=o(L)\). Since \(\log w=L/(8r)\), the lower bound on \(w^j\) is equivalent to \(j\ge800Dr^2\ell/L\). Taking
\[
 j=\lceil2000D(1+r^2\ell/L)\rceil,
\]
we have
\[
 j\log w\ge\frac{2000Dr^2\ell}{L}\frac{L}{8r}
 =250Dr\ell\ge100s,\qquad
 j\ll_D1+L^{0.02}\ell.
\]
For the two remaining conditions, we use \(v\ge \frac{L}{8\log Y}\) to obtain
\[
 \frac jv+\frac{j\log Y}L\le \frac{9j\log Y}L
 \ll_{D,K}\frac{(1+L^{0.02}\ell)\ell^{3/2}}{\sqrt L}=o(1).
\]
In particular \(v\ge2j\) for large \(N\).

We choose the coloring probability so that each integer under consideration has on average \(j\) red prime factors. Independently of \(f\), color each prime \(p>w\) red with probability \(j/v\), independently for different primes. Color all other primes blue. Denote by \(P_{r,v}\) the sum for the given \(r,v\) and by \(G_{\mathcal C}\) the subsum over integers having exactly \(j\) red prime factors in the coloring \(\mathcal C\). Each integer in \(P_{r,v}\) occurs in \(G_{\mathcal C}\) with probability
\[
 \pi_{r,v}=\binom vj(j/v)^j(1-j/v)^{v-j}\gg(1+j)^{-1/2}.
\]
To see this, let \(Z\) have the binomial distribution with parameters \(v\) and \(j/v\). Then
\[
 \frac{\PP(Z=i+1)}{\PP(Z=i)}
 =\frac{v-i}{i+1}\frac{j}{v-j}
 \begin{cases}\ge1,&i<j,\\ <1,&j\le i<v.\end{cases}
\]
Thus \(\pi_{r,v}\) is the largest mass, and
\[
 (4\sqrt j+1)\pi_{r,v}\ge\PP(|Z-j|\le2\sqrt j)
 \ge1-\frac{j(1-j/v)}{4j}\ge\tfrac34.
\]
For fixed \(f\), averaging each term over the coloring, we obtain
\begin{equation}\label{smooth:color-mean}
 \E_{\mathcal C}G_{\mathcal C}(\theta)=\pi_{r,v}P_{r,v}(\theta).
\end{equation}
Taking the supremum over \(\theta\), using \(\|\E_{\mathcal C}G_{\mathcal C}\|_\infty\le \E_{\mathcal C}\|G_{\mathcal C}\|_\infty\) and averaging over \(f\), we obtain
\[
 \E_f\|P_{r,v}\|_\infty
 \le\pi_{r,v}^{-1}\E_{\mathcal C}\E_f\|G_{\mathcal C}\|_\infty .
\]

Fix the coloring and write \(G=G_{\mathcal C}\). Each integer occurring in \(G\) factors uniquely as \(n=gm\), where \(g\) is the product of its \(j\) red prime factors. Since \(j\log Y=o(L)\), we have \(w^j<g\le Y^j=N^{o(1)}\). Let \(\mathcal S\) consist of square-free integers formed from \(r-j\) blue primes, precisely \(v-j\) of which exceed \(w\). We impose on these primes the upper bound \(Y'\) and the given coprimality condition, and impose the same restrictions separately on the red primes of \(g\). The two sets of primes are disjoint, so \(g\) and \(m\) are automatically coprime. Only the size restriction on \(gm\) links the two choices. With the values of \(f\) on the blue primes fixed, we have
\[
 G(\theta)=\sum_g f(g) A_g(\theta),
\]
where
\[
 A_g(\theta):=\sum_{\substack{m\in\mathcal S\\N^{1/4}/g<m\le N/g}}
             f(m)e(gm\theta).
\]
If we prescribe an interval for the number of prime divisors in a given set, we first specify how many of the \(j\) red primes belong to that set. For each of the at most \(j+1\) choices, the remaining condition is a restriction on \(\mathcal S\) independent of \(g\). We estimate each of these sums separately. More explicitly, for a set of primes \(\mathcal P\) put \(\omega_{\mathcal P}(n)=\sum_{p\in\mathcal P,\ p\mid n}1\). For any interval \(I\) the factor inserted in the sum is
\[
 \one_{\{\omega_{\mathcal P}(gm)\in I\}}
 =\sum_{i=0}^j\one_{\{\omega_{\mathcal P}(g)=i\}}
                \one_{\{\omega_{\mathcal P}(m)\in I-i\}}.
\]
In what follows we work with a single such choice and sum the bounds over \(i\) at the end.

To estimate \(\sum_g|A_g(\theta)|^2\), put \(\mathcal S_M=\mathcal S\cap[M,2M)\), where \(M\) runs over powers of two, and let \(P=\lfloor N/M\rfloor\). If \(m\in\mathcal S_M\) contributes to \(A_g\), then
\[
 2M>m>N^{1/4}/Y^j,\qquad N/M\ge g>w^j.
\]
In particular \(M\ge N^{1/5}\) and \(P\ge w^j/2\) for large \(N\).

For given \(g,M\), the integers in \([M,2M)\cap(N^{1/4}/g,N/g]\) are a disjoint union of at most \(O(L)\) dyadic subintervals, since at each stage of the bisection at most two intervals contain an endpoint. Write \(\mathcal D(g,M)\) for the selected intervals. There are \(O(L^2)\) pieces for a given \(g\), so
\[
 |A_g(\theta)|^2
 \ll L^2\sum_M\sum_{\Delta\in\mathcal D(g,M)}
   \left|\sum_{m\in\mathcal S_M\cap\Delta}f(m)e(gm\theta)\right|^2.
\]
For each nonempty piece we have \(g\le P\). Since \(\mathcal S_M\) does not depend on \(g\), we can sum over all \(\Delta\) and all \(1\le t\le P\). Thus we have
\[
 \sum_g|A_g(\theta)|^2 \ll L^2\sum_M Q_M(\theta).
\]
Here we have put
\[
 Q_M(\theta):=Q_{M,N}(\theta)
 =\sum_\Delta\sum_{t\le P}
 \left|\sum_{m\in\mathcal S_M\cap\Delta} f(m)e(tm\theta)\right|^2 .
\]
To estimate the mean of \(Q_M(\theta)\) over the blue primes, put \(d=r-j\) and \(V_0=\sum_{p\le N}1/p\). Expanding \(V_0^d\) counts every product of \(d\) distinct primes \(d!\) times with weight equal to its reciprocal. Since \(V_0\ll\ell\), \(d=(1-o(1))r\) and \(r\gg_K R/\ell\), we have \(\frac{d}{eV_0}\gg_K\frac{\sqrt L}{\ell^{5/2}}\). Hence
\[
 \frac{d}{r\ell}\log\frac{d}{eV_0}
 \ge (1-j/r)\left(\frac12-\frac{5\log\ell}{2\ell}-O_K(1/\ell)\right)
 \ge 0.45
\]
for all sufficiently large \(N\). It follows that
\[
 |\mathcal S_M|\le 2M\,\frac{(\sum_{p\le N}1/p)^{r-j}}{(r-j)!}
       \le 2M e^{-0.45r\ell}.
\]
Here we used \(d!\ge(d/e)^d\). By orthogonality, a given \(m\) contributes to the mean only through its diagonal term, for \(P\) frequencies and \(O(L)\) intervals. Hence
\[
 \E_{\rm blue} Q_M(\theta)\ll LP|\mathcal S_M|
       \ll LN e^{-0.45r\ell}.
\]

Suppose now that \(|\theta-a/q|\le q^{-2}\) with \((a,q)=1\) and \(e^s\le q\le Ne^{-s}\). As \(M\ge N^{1/5}\) and \(P\ge w^j/2\ge e^{100s}/2\), we have in \eqref{eq:geometric}
\[
  (M^{-1}+q^{-1}+P^{-1}+q/N)^{1/2}\ll e^{-s/2}.
\]
In each reduced ratio contributing to \(Q_M-\E Q_M\), the numerator and denominator are square-free with at most \(r\) prime factors each. We shall also use this estimate in Section~\ref{sec:fixed-smooth}, where we need an arbitrary power saving in the exceptional probability. Fix \(A\ge1\). Taking \(k=\lceil12(A+5)L/s\rceil\) in \eqref{eq:chaos}, we obtain
\[
 \|Q_M(\theta)-\mathbb E Q_M(\theta)\|_{2k}^{\,2}
     \ll N^2 L^{O(1)}(C_1 k)^{2r} e^{-s/2}
     \le N^2 e^{-2s/5}.
\]
Since \(s=200r\ell=o(L)\) and \(k\ll_A L\), the loss in the exponent satisfies
\[
 \frac{2r\log(C_1k)+O(\ell)}s
 \le\frac{2r(\ell+O_A(1))+O(\ell)}{200r\ell}
 =\frac1{100}+o(1)<\frac1{10}.
\]
Here \(r\gg_K R/\ell\to\infty\). Since \(ks\ge12(A+5)L\), by Markov's inequality we obtain
\[
 \PP_{\rm blue}\left(
 |Q_M(\theta)-\E Q_M(\theta)|>Ne^{-r\ell/4}\right)
 \le \exp\bigl(k(-2s/5+r\ell/2)\bigr)
 \le e^{-ks/3}\le N^{-4(A+5)}.
\]
Outside the union of these events,
\[
 \sum_g|A_g(\theta)|^2 \ll L^2\sum_M\left(LNe^{-0.45r\ell}+Ne^{-r\ell/4}\right) \ll NL^3 e^{-r\ell/4}\le Ne^{-r\ell/5},
\]
since \(3\ell-r\ell/20\to-\infty\). Summing the exceptional probabilities over \(O(L)\) choices of \(M\), we obtain
\[
 \mathbb P_{\rm blue}\!\left(\sum_g|A_g(\theta)|^2>N e^{-r\ell/5}\right)
 \ll_{A,K} N^{-A}.
\]

We next fix the blue prime values. Different \(g\)'s may have common red prime factors. To estimate the conditional moment in this case, let \(a_n\) be any complex coefficients of finite support. For each positive integer \(k'\), we have by orthogonality
\[
 \E\left|\sum_n a_n f(n)\right|^{2k'}
 =\sum_b\left|\sum_{n_1\cdots n_{k'}=b}a_{n_1}\cdots a_{n_{k'}}\right|^2.
\]
The number of terms in each inner sum is at most \(\tau_{k'}(b)\). Moreover \(\tau_{k'}(uv)\le\tau_{k'}(u)\tau_{k'}(v)\), since an ordered factorization of \(uv\) can be obtained by multiplying ordered factorizations of \(u\) and \(v\) coordinatewise. To see surjectivity, for each prime distribute the exponent belonging to \(u\) among the coordinates without exceeding the given exponents, leaving the rest to \(v\). By the \mbox{Cauchy-Schwarz} inequality, we have
\[
 \E\left|\sum_n a_n f(n)\right|^{2k'} \le\sum_{n_1,\ldots,n_{k'}} \tau_{k'}(n_1\cdots n_{k'})|a_{n_1}\cdots a_{n_{k'}}|^2 \le\left(\sum_n |a_n|^2\tau_{k'}(n)\right)^{k'}.
\]
Taking the \(k'\)-th root, we obtain
\begin{equation}\label{smooth:divisor}
 \left\|\sum_n a_n f(n)\right\|_{2k'}^2
 \le \sum_n |a_n|^2\tau_{k'}(n).
\end{equation}
For fixed blue prime values we may apply \eqref{smooth:divisor} to \(G(\theta)\) with coefficients \(A_g(\theta)\), taking the moment over the red primes only. Since \(g\) is square-free with \(j\) prime factors, \(\tau_{k'}(g)=(k')^j\). Thus for \(k'=\lceil L\rceil\),
\[
  \|G(\theta)\|_{2k';\,{\rm red}}^{\,2}\le (k')^j\sum_g|A_g(\theta)|^2 .
\]
Since \(j=o(v)\) and \(v\le r\), we have \(j\log k'=o(r\ell)\). Consequently, if \(\sum_g|A_g(\theta)|^2\le Ne^{-r\ell/5}\), the right hand side is at most \(Ne^{-r\ell/6}\). Putting \(u=\sqrt N e^{-r\ell/100}\), we obtain on this event
\[
 \PP_{\rm red}\{|G(\theta)|>u/2\}
 \le \left(4e^{-(1/6-1/50)r\ell}\right)^{k'}\ll_{A,K} N^{-A}.
\]
Here \(k'\ge L\) and \(r\ell\gg_K R\to\infty\). If \(\mathcal E\) is the event \(\sum_g|A_g(\theta)|^2\le Ne^{-r\ell/5}\), then
\[
 \PP_f(|G|>u/2)
 \le\PP_{\rm blue}(\mathcal E^c)+
 \E_{\rm blue}\big[\one_{\mathcal E}\PP_{\rm red}(|G|>u/2)\big].
\]
Both terms are \(O_{A,K}(N^{-A})\). Thus for each fixed coloring and each fixed \(\theta\) on these minor arcs we have
\begin{equation}\label{smooth:fixed-color}
 \PP_f\{|G_{\mathcal C}(\theta)|>u/2\}\ll_{A,K} N^{-A}.
\end{equation}

We now take \(A=20\) in \eqref{smooth:fixed-color}. Take one point of the minor arcs in each cell of length \(N^{-3}\) meeting them, and denote this set of points by \(\mathcal T\). For a point \(\theta_0\) in the same cell as \(\theta\),
\[
 |G(\theta)-G(\theta_0)|\le 2\pi N^{-3}\sum_{n\le N}n
 \ll N^{-1}=o(u).
\]
Consequently
\[
 \PP_f\left(\sup_{\rm minor\ arcs}|G|>u\right)
 \le\sum_{\theta_0\in\mathcal T}\PP_f(|G(\theta_0)|>u/2)
 \ll N^3N^{-20}\ll N^{-16}.
\]

By Dirichlet's theorem with maximum denominator \(\lfloor Ne^{-s}\rfloor\), the remaining angles lie on arcs \(\theta=a/q+x/N\) with \((a,q)=1,\ q\le2e^s,\ |x|\le2e^s\). These arcs can be covered by \(O(e^{3s})\) unit \(x\)-intervals, including the choices of \(a,q\). Indeed, a Dirichlet approximant with \(q<e^s\) satisfies
\[
 N\|\theta-a/q\|\le\frac{N}{q\lfloor Ne^{-s}\rfloor}
 \le 2e^s/q.
\]
Summing over the reduced fractions, we obtain
\[
 \sum_{q\le 2e^s}\varphi(q)(1+4e^s)\ll e^{3s}.
\]
Every integer occurring in \(G\) has precisely \(r\) prime factors, so their number is at most \(\frac{NV_0^r}{r!}\le Ne^{-0.45r\ell}\) for every coloring. By \eqref{smooth:divisor}, for each fixed positive integer \(J\) we have
\[
 \|G(a/q+x/N)\|_{2J}
       +\|\partial_x G(a/q+x/N)\|_{2J}
       \ll (N J^r e^{-0.45r\ell})^{1/2}.
\]
Differentiation with respect to \(x\) introduces only the factor \(2\pi i n/N\). Put \(G_x:=G(a/q+x/N)\). On each unit interval \(D_1=[a_1,a_1+1]\), the fundamental theorem of calculus and Minkowski's inequality give
\[
 \left\|\sup_{x\in D_1}|G_x|\right\|_{2J}
 \le\|G_{a_1}\|_{2J}+
        \int_{D_1}\|\partial_x G_x\|_{2J}\dd x
 \ll \sqrt{NJ^r}\,e^{-0.225r\ell}.
\]
Let \(\mathcal A_1\) denote the event that the maximum on these arcs exceeds \(u\). Applying Markov's inequality on each interval and summing, we obtain
\[
 \PP(\mathcal A_1)
 \ll e^{3s}\left(CJ^r e^{-0.43r\ell}\right)^J
 =\exp\bigl((3D-0.43J)r\ell+O_J(r+1)\bigr).
\]
For \(J>20D+20\) this is \(O(e^{-2r\ell})\). Since \(r\ell=o(L)\) this also bounds the exceptional probability after including the minor arcs.

To pass to the expectation we must still bound the contribution of the exceptional event. With \(k_0=\lceil L/r\rceil\), for any fixed subset of the square-free integers with \(r\) prime factors we have
\[
 (\mathbb E\|G\|_\infty^2)^{1/2}
 \le O(1)N^{1/(2k_0)}\sqrt N
       \left(\frac{e k_0\sum_{p\le N}1/p}{r}\right)^{r/2}
 \le \sqrt N\,\exp(O_K(r\log\ell)).
\]
By Bernstein's inequality, on an arc of length \(\gg 1/N\) around a point of maximum modulus the polynomial has modulus at least half its maximum. Hence
\[
 (\E\|G\|_\infty^2)^{1/2}
 \le(\E\|G\|_\infty^{2k_0})^{1/(2k_0)}
 \ll N^{1/(2k_0)}
 \left(\int_\T \E|G(\theta)|^{2k_0}\dd\theta\right)^{1/(2k_0)}.
\]
By \eqref{smooth:divisor} the logarithm of the resulting bound, after division by \(\sqrt N\), is at most
\[
 O(1)+\frac{L}{2k_0}+\frac r2\log\frac{e k_0 V_0}{r}
 \le O(1)+\frac r2+\frac r2\log(C_K\ell^4)
 =O_K(r\log\ell),
\]
since \(k_0\le2L/r\) and \(L/r^2\ll_K\ell^3\). Writing \(\mathcal A=\{\|G\|_\infty>u\}\), we deduce
\[
 \E\|G\|_\infty
 \le u+\PP(\mathcal A)^{1/2}(\E\|G\|_\infty^2)^{1/2}
 \le u+O(\sqrt N\exp\bigl(-r\ell+O_K(r\log\ell)\bigr))=(1+o(1))u .
\]

By \eqref{smooth:color-mean}, summing also over the \(j+1\) possible counts in the given prime set, we obtain
\[
 \sum_{r,v}\E_f\|P_{r,v}\|_\infty
 \ll \sqrt N\sum_{r,v}(1+j)^{3/2}e^{-r\ell/100}
 \ll_K\sqrt N\exp\bigl(O(\ell)-c_K R\bigr)
 \ll_K\sqrt N e^{-c'_K R}.
\]
Here there are \(O(L^{1.02})\) pairs, \(j\le r\le L^{0.51}\) and \(r\ell\gg_K R\). Restoring the \(O(N^{1/4})\) initial terms proves \eqref{eq:color-low}. If \(Y'\le w\) there are no other terms.

\subsection{Many prime factors and prime powers}
It remains to consider square-free integers with many prime factors. Put \(r_*=\lceil L^{0.51}\rceil\), and let \(E\) be an arbitrary deterministic subset of the square-free \(n\le N\) with \(\omega(n)\ge r_*\). For \(k=\lceil\sqrt L\rceil\), the number \(\tau_k(n)\) of ordered \(k\)-factorizations equals \(k^{\omega(n)}\) on this support. Thus, using \(V=\sum_{p\le N}1/p\ll\ell\),
\[
 \frac1N\sum_{n\in E}\tau_k(n)\le
 \sum_{i\ge r_*}\frac{(kV)^i}{i!}
 \le 2(e kV/r_*)^{r_*}\le 2\exp(-0.008r_*\ell)
\]
for all sufficiently large \(N\), because \(\frac{kV}{r_*}\ll\ell L^{-0.01}\). In detail, the ratio of consecutive terms from \(r_*\) onwards is at most \(\frac{kV}{r_*+1}<1/2\), and
\[
 \log(e kV/r_*)\le-0.01\ell+\log\ell+O(1)\le-0.008\ell .
\]
For any coefficients supported on \(E\) with \(|a_n|\le1\), we have by \eqref{smooth:divisor}, uniformly in \(\theta\),
\[
 \left\|\sum_{n\in E}a_nf(n)e(n\theta)\right\|_{2k}^2
 \le\sum_{n\in E}\tau_k(n)\le 2N\exp(-0.008r_*\ell).
\]
For a trigonometric polynomial \(P_0\) of degree at most \(N\), Bernstein's inequality shows that \(|P_0|\) is at least half its maximum on an interval of length \(\gg 1/N\). Hence \(\|P_0\|_\infty^{2k}\ll N\,2^{2k}\int_{\T}|P_0|^{2k}\). Applying this to the sum \(P_0(\theta):=\sum_{n\in E}a_nf(n)e(n\theta)\) and interchanging expectation and integration, we obtain
\[
 \E\|P_0\|_\infty
 \le(\E\|P_0\|_\infty^{2k})^{1/(2k)}
 \ll\sqrt N\exp\bigl(L/(2k)-0.004r_*\ell\bigr)
 \ll\sqrt N e^{-0.003r_*\ell},
\]
as \(\frac{L}{kr_*\ell}\ll \frac{L^{-0.01}}{\ell}\). With \eqref{eq:color-low} this proves Theorem~\ref{th:smooth} on square-free integers, uniformly also under coprimality to a fixed integer.

We can now remove the square-free restriction. Write each \(n\) uniquely as \(a m\), with \(a\) square-full, \(m\) square-free and \((a,m)=1\), allowing \(a=1\). Writing \(a=u^2v^3\) with \(v\) square-free, we have, for \(x,A\ge1\),
\begin{equation}\label{smooth:squarefull}
 \#\{a\le x:a\ \text{square-full}\}
 \le\sqrt x\sum_{v\le x^{1/3}}v^{-3/2}\ll\sqrt x.
\end{equation}
By applying \eqref{smooth:squarefull} on each dyadic interval, we obtain
\begin{equation}\label{smooth:squarefull-tail}
 \sum_{\substack{a>A\\a\ \text{square-full}}}\frac1a
 \ll\sum_{i\ge0}\frac{\sqrt{2^{i+1}A}}{2^i A}\ll A^{-1/2}.
\end{equation}
Let \(\mathcal A\) be the set of terms with \(a>N^{1/10}\) and \(P_1\) their contribution. Then
\[
 |\mathcal A|\le\sum_{\substack{a>N^{1/10}\\a\ \text{square-full}}}
   \lfloor N/a\rfloor\ll N^{19/20}.
\]
For \(r(t)=\#\{(n_1,\ldots,n_{80})\in\mathcal A^{80}: n_1\cdots n_{80}=t\}\), we obtain by orthogonality
\[
 \E|P_1(\theta)|^{160}\le\sum_t r(t)^2
 \le|\mathcal A|^{80}\max_{t\le N^{80}}\tau_{80}(t).
\]
The fixed order divisor bound follows here from \(\tau_{80}(p^a)=\binom{a+79}{79}\le80^a\). For \(\nu>0\) this is at most \(p^{a\nu}\) when \(p\ge80^{1/\nu}\), and for each remaining prime \(\sup_{a\ge0}\binom{a+79}{79}p^{-a\nu}<\infty\). Thus \(\tau_{80}(t)\ll_\nu t^\nu\) and
\[
 \E |P_1(\theta)|^{160}\ll N^{80\cdot19/20}
      \max_{t\le N^{80}}\tau_{80}(t)\le N^{76+o(1)} .
\]
By Bernstein's inequality as above, we have
\[
 \E\|P_1\|_\infty
 \ll\left(N\int_\T\E|P_1(\theta)|^{160}\,\dd\theta\right)^{1/160}
 \le N^{77/160+o(1)}
 =o(\sqrt N e^{-c_K R}),
\]
since \(77/160<1/2\) and \(R=o(L)\).

For the other \(a\), set \(X=\lfloor N/a\rfloor\ge N^{9/10}-1\). If the three restrictions are given by intervals \(I_1,I_2,I_3\), then, apart from \((m,a)=1\), we require \(\max(P^+(a),P^+(m))\in I_1\). The other two conditions become \(\omega(m)\in I_2-\omega(a)\) and \(\omega_{\mathcal P}(m)\in I_3-\omega_{\mathcal P}(a)\). The first condition either gives the empty set, leaves \(I_1\) unchanged, or removes the lower endpoint restriction. Since \(\log X\ge(9/10-o(1))L\), we have \(\Lambda_N\le2\Lambda_X\) and \(R_X\ge R/2\), where \(R_X:=\sqrt{\frac{\log X}{\log\log X}}\). Denote the corresponding square-free sum by \(P_a^*(\theta)\). The map \(\theta\mapsto a\theta\) is onto \(\T\), so
\[
 \E\sup_{\theta\in\T}|f(a)P_a^*(a\theta)|
 =\E\|P_a^*\|_\infty
 \ll_K\sqrt X e^{-c_{2K}R_X}
 \le\sqrt{N/a}\,e^{-c_{2K}R/2}.
\]
It remains to sum these bounds over the possible square-full parts. The triangle inequality suffices, since
\[
 \sum_{\substack{a\le N\\a\ \text{square-full}}}a^{-1/2}
 \le\sum_{v\le N^{1/3}}v^{-3/2}
       \sum_{u\le\sqrt{N/v^3}}\frac1u\ll 1+L.
\]
The logarithm of this loss is \(o(R)\). This proves Theorem~\ref{th:smooth}. If the auxiliary prime set depends on the value of \(\omega(n)\), we first sum separately for each such value. The factor \(O(L)\) is again absorbed in the exponential.

\subsection{Uniformity in the smoothness parameter}\label{sec:cutoff}
We shall need the following consequence of Theorem~\ref{th:smooth}.
\begin{corollary}\label{cor:cutoff}
For each fixed \(K>0\) put \(Y_N=\exp(K\Lambda_N)\) and \(R_N=\sqrt{\frac{\log N}{\log\log N}}\). There is a \(c'_K>0\) such that almost surely, for all sufficiently large \(N\),
\[
 \sup_{1\le y\le Y_N}\|S_N(y)\|_\infty
 \le \sqrt N\exp(-c'_K R_N).
\]
\end{corollary}
\begin{proof}
Let \(N_j=2^j\) and let \(\mathcal F_y\) be generated by the prime values up to \(y\). For \(1\le y\le Y_{N_j}\),
\[
 \E\bigl(S_{N_j}(Y_{N_j};\theta)\mid\mathcal F_y\bigr)
 =S_{N_j}(y;\theta).
\]
Indeed, if \(n\) has a prime factor exceeding \(y\), the corresponding positive power of \(f(p)\) at such a prime \(p\) has mean zero. Since the supremum norm is convex, the norms of these conditional expectations form a nonnegative submartingale as \(y\) runs through the successive primes. Put \(R_x:=\sqrt{\frac{\log x}{\log\log x}}\). Doob's weak maximal inequality and Theorem~\ref{th:smooth} yield
\[
 \PP\left\{\sup_{1\le y\le Y_{N_j}}\|S_{N_j}(y)\|_\infty>
       \sqrt{N_j}e^{-c_KR_{N_j}/2}\right\}
 \ll_K e^{-c_K R_{N_j}/2}.
\]
Since \(R_{N_j}\asymp\sqrt{\frac{j}{\log j}}\), the probabilities are summable.

For \(N_j/2<N\le N_j\) we have \(Y_N\le Y_{N_j}\). Convolution with \(D_N(\theta)=\sum_{n=1}^N e(n\theta)\) keeps exactly the Fourier coefficients of indices at most \(N\), so
\[
 \sup_{y\le Y_N}\|S_N(y)\|_\infty
 \le\|D_N\|_1\sup_{y\le Y_{N_j}}\|S_{N_j}(y)\|_\infty .
\]
By the geometric sum estimate, \(\|D_N\|_1\ll\log(2N)\). Since \(R_{N_j}\sim R_N\) uniformly in this range and \(\log\log N=o(R_N)\), the assertion follows by \mbox{Borel-Cantelli} on decreasing the constant in the exponent.
\end{proof}

\section{Gaussian approximation on the minor arcs}\label{sec:approx}
\subsection{Smooth numbers at a fixed angle}\label{sec:fixed-smooth}
In the proof of Theorem~\ref{th:tail}, the Gaussian probability at the largest level under consideration is \(N^{-C^2}\). Thus at each fixed \(\theta\in\m(Q)\) we need to bound the smooth sum outside a set of probability \(o(N^{-C^2})\). For this purpose we return to the coloring argument of Section~\ref{sec:lowcolor}, now keeping \(\theta\) fixed.

Fix \(B\ge2\), take \(K=K(B)\) sufficiently large as in Lemma~\ref{lem:thin} and put \(y=\exp(K\Lambda_N)\).
\begin{lemma}\label{lem:smooth}
With \(K=K(B)\) as above there is \(D=D(B)>K\) such that for \(Q\ge\exp(D\Lambda_N)\) and \(\theta\in\m(Q)\), uniformly for deterministic \(2\le Y\le y\),
\[
 \PP_f\{|S_N(Y;\theta)|>\sqrt N L^{-4}\}\ll_B N^{-B}.
\]
\end{lemma}

\begin{proof}
Write \(n=am\), where \(a\) is square-full, \(m\) is square-free and \((a,m)=1\). By \eqref{smooth:squarefull-tail}, \(a>y\) accounts for \(O(Ny^{-1/2})\) terms. Lemma~\ref{lem:thin} bounds this part by \(\sqrt N L^{-20}\) except on a set of probability \(O_B(N^{-B})\).

For each square-full \(a\le y\) with \(P^+(a)\le Y\), put \(X=\lfloor N/a\rfloor\), \(\phi=a\theta\), \(L_X=\log X,\ \ell_X=\log L_X\). Then \(L_X\sim L\) uniformly. The remaining sums, apart from factors \(f(a)\) of modulus one, are
\[
 P_a(\phi)=\sum_{\substack{m\le X,\ P^+(m)\le Y\\
                      m\ \text{square-free},\ (m,a)=1}}f(m)e(m\phi).
\]
Put \(B_1=B+5\). It suffices to prove, for every such \(a\),
\begin{equation}\label{eq:pa}
 \PP_f\{|P_a(\phi)|>\sqrt X\,L_X^{-7}\}\ll_{B,K} X^{-B_1}.
\end{equation}
Writing \(a=u^2v^3\) with \(v\) square-free, we have \(\sum_{a\le y,\ a\ \text{square-full}}a^{-1/2}\ll 1+\log y\). Since \(y=N^{o(1)}\), the sum of the thresholds is
\[
 \sum_{\substack{a\le y\\a\ \text{square-full}}}\sqrt X\,L_X^{-7}
 \ll \sqrt N L^{-7}(1+\log y)=o(\sqrt N L^{-4}).
\]
The sum of the exceptional probabilities is \(O_{B,K}(y(N/(2y))^{-B_1})=O_B(N^{-B})\).

Let \(r=\omega(m)\) and take
\[
 r_*=\lceil H\sqrt{L_X\ell_X}\rceil,\qquad
 k_0=\lceil\sqrt{L_X/\ell_X}\rceil ,
\]
where \(H\) is a sufficiently large constant depending on \(B_1\). For the subsum \(P_*\) with \(r\ge r_*\), we have by \eqref{smooth:divisor}
\[
 \|P_*\|_{2k_0}^2 \le X\sum_{r\ge r_*}\frac{(k_0\sum_{p\le X}1/p)^r}{r!} \le 2X(C_2/H)^{r_*}.
\]
Indeed, \(\tau_{k_0}(m)=k_0^r\) on square-free integers and \(e k_0\sum_{p\le X}p^{-1}/r_*\le C_2/H\). Taking \(H\) sufficiently large to sum a geometric series and using \(k_0r_*\ge H L_X\), we find
\begin{align*}
 \PP(|P_*|>\sqrt X L_X^{-7}/3)
 &\le\left(18L_X^{14}(C_2/H)^{r_*}\right)^{k_0}\\
 &\le\exp\bigl(-H\log(H/C_2)L_X+O(k_0\ell_X)\bigr)
 \ll X^{-B_1-1}
\end{align*}
provided \(H\log(H/C_2)>B_1+2\).

The terms with \(m\le X^{1/4}\) contribute at most \(X^{1/4}\). For each remaining \(1\le r<r_*\), put \(s_r:=200r\ell_X\) and \(w:=\exp(L_X/(8r))\). Let \(v\) denote the number of distinct prime divisors of \(m\) exceeding \(w\). The part of \(m\) supported on primes \(\le w\) is at most \(X^{1/8}\). Thus \(v\ge \frac{L_X}{8\log y}\gg_K\frac{\sqrt{L_X}}{\ell_X^{3/2}}\). In particular \(r\ell_X\gg_K\sqrt{L_X/\ell_X}\).

We need an approximation to \(a\theta\) at scale \(X\), whereas the minor arc condition is imposed on \(\theta\) at scale \(N\). Since \(r<r_*\), we have \(s_r\le 201H\Lambda_N\) for large \(N\). Choose \(D>K+201H+2\). Dirichlet approximation to \(\phi=a\theta\) with maximum denominator \(\lfloor Xe^{-s_r}\rfloor\) gives a reduced \(b/q\) with \(\|\phi-b/q\|\le q^{-2}\). If \(q<e^{s_r}\), then for some integer \(h\),
\[
 \left\|\theta-\frac{b+hq}{aq}\right\|
 \le \frac{2e^{s_r}}{aqX}\le\frac{4e^{s_r}}{qN},
 \qquad aq\le y e^{s_r}\le Q .
\]
Here \(aX\ge N-a\ge N/2\), and \(4e^{s_r}\le Q\) by our choice of \(D\). Reducing the fraction would therefore put \(\theta\) in \(\M(Q)\). Consequently
\begin{equation}\label{eq:q}
 e^{s_r}\le q\le Xe^{-s_r}
\end{equation}
for each of the remaining values of \(r\).

We now apply the coloring argument of Section~\ref{sec:lowcolor} at scale \(X\). For fixed \(r,v\) denote the corresponding sum by \(P_{r,v}(\phi)\) and take
\[
 j=\left\lceil 400000(1+r^2\ell_X/L_X)\right\rceil .
\]
With this choice of \(j\), we have \(j\log w\ge50000r\ell_X\ge100s_r\). Moreover, since \(j\ll_H1+\ell_X^2\), it follows from the lower bound for \(v\) that
\[
 \frac jv+\frac{j\log y}{L_X}
 \ll_{K,H}\frac{(1+\ell_X^2)\ell_X^{3/2}}{\sqrt{L_X}}=o(1).
\]
Also \(r_*\le L_X^{0.51}\) and \(\log Y\le 2K\sqrt{L_X}\,\ell_X^{3/2}\) for large \(N\). The restriction \((m,a)=1\) is allowed in Section~\ref{sec:lowcolor}. Thus all the conditions of \eqref{smooth:fixed-color} hold by \eqref{eq:q}. With the same coloring \(\mathcal C\), write \(G_{\mathcal C}\) for the subsum and \(\pi_{r,v}\gg (1+j)^{-1/2}\) for the probability of retaining a given term. Put \(t:=\sqrt X e^{-r\ell_X/100}\). Since the approximation in \eqref{eq:q} is independent of the coloring, we may take \(A=B_1+5\) in \eqref{smooth:fixed-color} to obtain, uniformly in \(\mathcal C\),
\[
 \PP_f\{|G_{\mathcal C}(\phi)|>t\}\ll_{B,K} X^{-B_1-5}.
\]

We now fix \(f\) and put \(p_f:=\PP_{\mathcal C}(|G_{\mathcal C}(\phi)|>t\mid f)\). By \eqref{smooth:color-mean} and \(|G_{\mathcal C}(\phi)|\le X\), we have
\[
 \pi_{r,v}|P_{r,v}(\phi)|
   \le \E_{\mathcal C}\bigl(|G_{\mathcal C}(\phi)|\mid f\bigr)
     \le t+Xp_f.
\]
It follows that
\[
 \mathbf 1_{\{|P_{r,v}(\phi)|>2t/\pi_{r,v}\}}\le (X/t)p_f .
\]
Taking expectations over \(f\), interchanging the two expectations and applying the estimate for \(G_{\mathcal C}(\phi)\), we obtain
\begin{equation}\label{joint:uncolor}
 \PP_f\{|P_{r,v}(\phi)|>2t/\pi_{r,v}\}
 \le \frac Xt\,\E_{\mathcal C}\PP_f\{|G_{\mathcal C}(\phi)|>t\}
 \ll_{B,K} X^{-B_1-4}.
\end{equation}
Here \(X/t=X^{1/2+o(1)}\) uniformly, since \(r\ell_X=o(L_X)\). There are \(O(r_*^2)=O_H(L_X\ell_X)\) pairs. Summing the thresholds, we have
\[
 \sum_{r,v}2t/\pi_{r,v}
 \ll_{K,H}\sqrt X L_X\ell_X(1+\ell_X)
                 \exp\bigl(-c_K\sqrt{L_X/\ell_X}\bigr)
 =o(\sqrt X L_X^{-7}).
\]
On summing the corresponding probabilities, we obtain
\[
 \sum_{r,v}\PP_f(|P_{r,v}(\phi)|>2t/\pi_{r,v})
 \ll_{B,K}L_X\ell_X X^{-B_1-4}\ll X^{-B_1}.
\]
Adding \(X^{1/4}\) and the bound for \(P_*\) proves \eqref{eq:pa} and hence the lemma.
\end{proof}

If the angle is chosen uniformly at random, we may discard the major arcs at a cost of \(N^{-1+o(1)}\). On the minor arcs Lemma~\ref{lem:smooth} gives a smaller error.
\begin{corollary}\label{joint:smooth}
For each fixed \(K>0\) and \(0<\beta<1\), uniformly for deterministic \(2\le Y\le \exp(K\sqrt L\,\ell^{3/2})\),
\[
 \PP_{f,\Theta}\{|S_N(Y;\Theta)|>\sqrt N\}\ll_{\beta,K}N^{-\beta}.
\]
\end{corollary}
\begin{proof}
Apply Lemma~\ref{lem:smooth} with \(B=2\), increasing the constant in the definition of \(y\) to be at least \(K\). On integrating over \(\m(Q_*)\) we get \(O_K(N^{-2})\), and the complementary arcs have measure \(O(Q_*^3/N)=N^{-1+o(1)}\).
\end{proof}

\subsection{The conditional variance}\label{rough:minor}
To pass from a sequence of endpoints to all integers we shall need to estimate the conditional variance for sums over short intervals as well. We therefore restrict the summation in \(Z_y\) to \(N_1<n\le N_2\), where \(0\le N_1<N_2\le N\). In the expansion of the conditional variance write the two cofactors as \(du,dv\), with \((u,v)=1\). Since \(f(du)\overline{f(dv)}=f(u)\overline{f(v)}\), the coefficient of \(f(u)\overline{f(v)}\) for \(u\ne v\) is
\begin{equation}\label{shortker}
 B_{u,v}:=\sum_{\substack{N_1/\min(u,v)<pd\le N_2/M\\
             p>\max(y,P^+(u),P^+(v),P^+(d))}}
          e(pdh\theta),
\end{equation}
where \(M:=\max(u,v)\) and \(h:=u-v\). Each integer \(pd\) occurs at most once, since \(p\) is its largest prime factor. We shall need cancellation only on average over \(u,v\).

Let \(s=D\Lambda_N\), \(J=e^s\) and \(y\ge e^{100s}\), with \(D\) a sufficiently large constant. Denote by \(\mathcal D_J\) the set of angles admitting a reduced approximation \(a/q\) with \(J\le q\le N/J\) and \(\|\theta-a/q\|\le q^{-2}\).
\begin{lemma}\label{rough:kernel}
Uniformly for \(\theta\in\mathcal D_J\) and \(0\le N_1<N_2\le N\), each dyadic range \(U\le M<2U\) satisfies \(\sum |B_{u,v}|^2\ll N^2e^{-c s}\) with an absolute \(c>0\).
\end{lemma}
\begin{proof}
Fix a reduced approximation \(a/q\) as in the definition of \(\mathcal D_J\), and write \(H=N/U\). We may suppose \(H>y\), since otherwise every coefficient in the sum vanishes. We use the elementary observation that for \(0<|j|\le q/2\),
\[
 \|j\theta\|\ge\|ja/q\|-|j|/q^2\ge1/(2q),
\]
where \(\|\cdot\|\) denotes distance to the nearest integer.

\smallskip
\noindent\emph{Case 1.} \(U\ge e^{s/100}\). We shall prove that
\[
 \sum|B_{u,v}|^2\ll L^4 UH(1+U/q)(H+q).
\]
Write \(b=pd\) and let \(w(b)\) be the characteristic function of those \(b>1\) for which \(P^+(b)^2\nmid b\). For fixed \(u,v\), the two restrictions on \(b\) are
\[
 N_1/\min(u,v)< b\le N_2/M,\qquad P^+(b)>\max(y,P^+(u),P^+(v)).
\]
Order the integers \(b\le H\) first by size and, in a second list, by decreasing \(P^+(b)\). The first restriction selects an interval in the first list and the second an initial segment in the second list. On extending the lists to the next power of two by adding zeros, we can express each of the two sets of ranks as a disjoint union of \(O(L)\) dyadic intervals of ranks.

Let \(\mathcal R\) be the family of all intersections of a dyadic interval in the first list with one in the second. The family is independent of \(u,v\), whereas only \(O(L^2)\) of its members are needed for any given pair \(u,v\). Put
\[
 S_R(h):=\sum_{b\in R}w(b)e(bh\theta),\qquad R\in\mathcal R.
\]
We apply \mbox{Cauchy-Schwarz} to the \(O(L^2)\) selected rectangles and then extend the sum of squares to the whole family. Since there are \(O(U)\) pairs with a given difference \(h\), we obtain
\[
 \sum_{u,v}|B_{u,v}|^2
 \ll L^2 U\sum_{R\in\mathcal R}\sum_{0<|h|\le2U}|S_R(h)|^2.
\]
On each block of length at most \(q/2\) the points \(h\theta\) are \(1/(2q)\)-separated. Applying the additive large sieve~\cite{mv} on each of the \(O(1+U/q)\) blocks, we obtain
\[
 \sum_{0<|h|\le2U}|S_R(h)|^2
 \ll (1+U/q)(H+q)\sum_{b\in R}|w(b)|^2 .
\]
With \(m_0:=1+\lceil\log_2 H\rceil\), we have
\[
 \sum_{R\in\mathcal R}\sum_{b\in R}|w(b)|^2
 \le\sum_{b\le H}|w(b)|^2
 \sum_{i,j=1}^{m_0}\one_{\{b\ {\rm occurs\ at\ levels}\ i,j\}}
 \le m_0^2 H,
\]
since each ordering contributes just one interval at each level. Combining the Cauchy-Schwarz inequality with the large sieve, we obtain a total contribution of \(O(L^2 U(1+U/q)(H+q)m_0^2H)\). On dividing by \(N^2\), we have
\[
 \frac{L^2 U(1+U/q)(H+q)m_0^2H}{N^2} \ll L^4(1/U+q/N+1/H+1/q)\ll L^4e^{-s/100},
\]
since \(J\le q\le N/J\) and \(H>y\).

\smallskip
\noindent\emph{Case 2.} \(U<e^{s/100}\). In this case we estimate \(B_{u,v}\) for each \(u,v\) separately. Put \(X=N/M\) and \(X_2=N_2/M\). Since \(M<2e^{s/100}\), the terms with \(pd\le Ne^{-s/50}\) contribute at most \(Ne^{-s/50}\ll Xe^{-s/100}\). It remains to consider \(X_1<pd\le X_2\), where \(X_1=\max(\frac{N_1}{\min(u,v)},Ne^{-s/50})\). We may assume \(X_1<X_2\). Since \(p>y\), the condition \(p>\max(P^+(u),P^+(v))\) is automatic. For \(d\ge e^{s/8}\) divide \(d\) and \(p\) into dyadic intervals of lengths comparable to \(A,B\), respectively. For any box meeting these conditions, we have \(A\gg e^{s/8}\) and \(B\gg y\). Moreover, \(Ne^{-s/50}/4\le AB\le X\). In order to separate the variables in \(X_1<dp\le X_2\) and \(P^+(d)<p\), we write, for example, the upper bound on \(dp\) as \(p\le\lfloor X_2/d\rfloor\). For \(R_0=2N+1\) and integers \(0\le a,b\le N\) we have
\[
 \one_{\{a\ge b\}}=\sum_{|j|\le N}\gamma_j e(ja/R_0)e(-jb/R_0),
\]
where \(\gamma_j:=R_0^{-1}\sum_{h'=0}^N e(-jh'/R_0)\). Among the possible differences \(a-b\in[-N,N]\), precisely the nonnegative differences have residue in \([0,N]\). By the geometric sum estimate we have \(|\gamma_0|\le1\) and \(|\gamma_j|\le(2|j|)^{-1}\) for \(j\ne0\). Hence \(\sum_{|j|\le N}|\gamma_j|\ll L\). We apply this identity first to \((\lfloor X_2/d\rfloor,p)\), then to \((p-1,\lfloor X_1/d\rfloor)\) and \((p-1,P^+(d))\). We restrict both variables to \([1,N]\) and put \(p>y\) into the weight on \(p\). The sum of the absolute values of the products of the three Fourier coefficients is \(O(L^3)\). It remains to bound
\[
 \mathcal S=\sum_{d\asymp A}\alpha_d
       \sum_{p\asymp B}\beta_p e(dph\theta),
       \qquad |\alpha_d|,|\beta_p|\le1 .
\]
The condition that \(p\) be prime can be included in \(\beta_p\). We first apply the Cauchy-Schwarz inequality in \(d\), introducing a factor \(O(A)\) in the estimate for \(|\mathcal S|^2\). We then divide the range of \(d\) into blocks of length at most \(q/(2|h|)\). Within each block the points \(dh\theta\) are \(1/(2q)\)-separated. We now apply the large sieve in \(p\) to obtain
\[
 |\mathcal S|^2
 \ll A(1+A|h|/q)(B+q)\sum_{p\asymp B}|\beta_p|^2
 \ll AB(1+A|h|/q)(B+q).
\]
Dividing by \(A^2B^2\), we obtain
\[
 \frac{|\mathcal S|^2}{A^2B^2}
 \ll \frac1A+\frac{|h|}q+\frac q{AB}+\frac{|h|}B .
\]
More precisely, we have
\[
 \frac1A+\frac{|h|}q+\frac q{AB}+\frac{|h|}B \ll e^{-s/8}+e^{-99s/100}+e^{-49s/50}+e^{-(100-1/100)s}
 \ll e^{-s/8}.
\]
Thus the contribution for \(d\ge e^{s/8}\) is \(O(L^3L^2Xe^{-s/16})=O(Xe^{-s/20})\), as \(\ell=o(s)\).

For \(d<e^{s/8}\) approximate \(dh\theta\) by a reduced fraction with denominator \(b\le B_0=\lfloor Ne^{-s/2}\rfloor\) and error at most \(1/(bB_0)\le b^{-2}\). If \(b<e^{s/4}\), then \(0<|bdh|\le2e^{(1/4+1/8+1/100)s}<q/2\). Consequently, we have
\[
 \frac{e^s}{2N}\le\frac1{2q}\le\|bdh\theta\|
 \le\frac1{B_0}\le\frac{2e^{s/2}}N ,
\]
which is impossible for large \(s\). Hence \(b\ge e^{s/4}\). For \(Ne^{-s/50}/d\le z\le N\) we have \(z\ge Ne^{-(1/50+1/8)s}\). Since the approximation has error at most \(b^{-2}\), by Vaughan's estimate~\cite[Chapter~3]{vaughan} we have
\[
 \sum_{n\le z}\Lambda(n)e(ndh\theta)
 \ll (z/\sqrt b+z^{4/5}+\sqrt{zb})(\log(2z))^4.
\]
The first and last terms divided by \(z\) are bounded by \(e^{-s/8}\) and \(O(e^{-(1/2-1/50-1/8)s/2})\), respectively. Also \(z^{-1/5}=\exp(-(1/5+o(1))L)\). Thus we have a saving throughout the range of partial summation, including the lower endpoint. Writing \(A(z)=\sum_{p\le z}(\log p)e(pdh\theta)\), we have
\[
 \left|A(z)-\sum_{n\le z}\Lambda(n)e(ndh\theta)\right|
 \le\sum_{2\le j\le\log_2 z}z^{1/j}\log z
 \ll\sqrt z\log^2(2z).
\]
Hence \(A(z)\ll ze^{-c's}\). Put \(z_1:=\max(y,X_1/d)\) and \(z_2:=X_2/d\). If \(z_1\ge z_2\), the sum over \(p\) is empty. Otherwise
\[
 Ne^{-(1/50+1/8)s}\le X_1/d\le z_1<z_2\le N/d.
\]
Thus the estimate for \(A(z)\) holds throughout \([z_1,z_2]\). Since \(z_1>d\) for large \(N\), the condition \(p>P^+(d)\) is automatic. By partial summation, we obtain
\begin{align*}
 \sum_{z_1<p\le z_2}e(pdh\theta)
 &=\frac{A(z_2)}{\log z_2}-\frac{A(z_1)}{\log z_1}
     +\int_{z_1}^{z_2}\frac{A(t)}{t\log^2t}\,\dd t
 \ll (X/d)e^{-c's}.
\end{align*}
Adding the omitted terms and summing over \(d\), we conclude that
\[
 |B_{u,v}|\ll X(e^{-s/100}+e^{-s/20}+Le^{-c's}),\qquad
 \sum_{u,v}|B_{u,v}|^2\ll U^2(N/U)^2e^{-c''s}.
\]
\end{proof}

\subsection{Gaussian tails at a fixed angle}\label{sec:joint}
We first apply Lemma~\ref{rough:kernel} to the full interval \([1,N]\). Fix \(B\ge2\) and take \(y=\exp(K\Lambda_N)\) with \(K=K(B)\) sufficiently large.
\begin{lemma}\label{lem:rough}
For \(K\) sufficiently large and \(Q\ge e^{K\Lambda_N}\), at each \(\theta\in\m(Q)\) we have
\begin{equation}\label{eq:rough}
 \PP_f\left(
 |V_y/N-1|>L^{-14}\ \text{or}\
 \max_{p>y}|A_p|>\sqrt N L^{-20}\ \text{or}\
 |R_y|>\sqrt N L^{-20}\right)\ll_B N^{-B}.
\end{equation}
\end{lemma}
\begin{proof}
Each \(A_p\) contains at most \(N/y\) terms and the support of \(R_y\) has size at most \(N\sum_{j>y}j^{-2}\ll N/y\). Thus Lemma~\ref{lem:thin} applies to these sums and we may sum the probabilities over \(p\).

Put \(k=\lfloor\sqrt{L/\ell}\rfloor\). To estimate the conditional variance, we take \(s=(K/100)\Lambda_N\) and \(J=e^s\). By Dirichlet's approximation theorem with maximum denominator \(\lfloor N/J\rfloor\), there is a reduced fraction \(a/q\) such that \(\|\theta-a/q\|\le \frac{1}{q\lfloor N/J\rfloor}\le q^{-2}\). If \(q<J\), then \(\|\theta-a/q\|\le \frac{2J}{qN}\), contrary to \(\theta\in\m(Q)\). We can therefore use Lemma~\ref{rough:kernel}. We first apply \eqref{rough:tensor} to the full off-diagonal sum \(V_y-Nv_N(y)\), where \(Nv_N(y)\) counts the terms in \(Z_y\). We then use \eqref{rough:holder} with \(d\gg s\) in each dyadic range. Adding the resulting bounds for the weighted sums of squares over the \(O(L)\) ranges and using \(\frac{s}{1+\log(2k)}\asymp K\sqrt{L\ell}\), we obtain
\[
 \|V_y-Nv_N(y)\|_{2k}^2
 \ll N^2 L\exp\bigl(-(c_1K-C_1)\sqrt{L\ell}\bigr).
\]
By Markov's inequality we have
\[
 \PP(|V_y-Nv_N(y)|>NL^{-14}/2)
 \le\left(C L^{29}e^{-(c_1K-C_1)\sqrt{L\ell}}\right)^k
 \le \exp\bigl(-(c_1K-C_1+o(1))L\bigr)\ll_B N^{-B}
\]
on taking \(c_1K>C_1+B+1\).

Finally, with \(\sigma=1-\frac{1}{\log y}\), for large \(N\),
\[
 1-v_N(y)\ll y^{-1}+N^{\sigma-1}
       \prod_{p\le y}(1-p^{-\sigma})^{-1}
 \ll y^{-1}+\exp\bigl(-L/\log y+O(\ell)\bigr)=o(L^{-14}).
\]
Indeed, \(1\le(N/n)^\sigma\) for \(n\le N\) and
\[
 \sum_{\substack{n\le N\\P^+(n)\le y}}1
 \le N^\sigma\prod_{p\le y}(1-p^{-\sigma})^{-1}.
\]
Since \(\sigma\ge3/4\) for large \(N\), we also have
\[
 \sum_{p\le y}\sum_{a\ge1}\frac{p^{-a\sigma}}a
 \le e\sum_{p\le y}\frac1p+O\left(\sum_{m\ge2}m^{-3/2}\right)
 \ll\ell .
\]
Since \(\frac{L}{\ell\log y}=\frac{\sqrt L}{K\ell^{5/2}}\to\infty\), we have \(|V_y-N|\le|V_y-Nv_N(y)|+o(NL^{-14})\). This proves \eqref{eq:rough}.
\end{proof}

\begin{lemma}\label{lem:couple}
For \(B\ge2\), take \(K,D\) as in Lemmas~\ref{lem:rough} and~\ref{lem:smooth}. For every fixed \(\theta\in\m(Q)\), \(Q\ge e^{D\Lambda_N}\), there is a coupling of \(f\) and a standard complex Gaussian \(\mathcal B_1\) such that
\[
 \PP\left\{\left|F_N(\theta)/\sqrt N-\mathcal B_1\right|>2L^{-3}\right\}
 \ll_B N^{-B}.
\]
\end{lemma}
\begin{proof}
We apply Theorem~\ref{th:coupling} with \(d=1\), coefficients \(\frac{A_p}{\sqrt N}\), and initial information at primes up to \(y\). By Lemma~\ref{lem:rough}, we may take \(b=L^{-20}\), \(\delta=L^{-14}\) and \(\varepsilon\ll_B N^{-B}\). With \(r=L^{-12}\) and \(u=L^{-3}\), we have \(r^2/b^2=L^{16}\) and \(\frac{u^2}{\delta+r}=\frac{L^6}{1+L^{-2}}\). Thus, by Lemmas~\ref{lem:rough} and~\ref{lem:smooth}, outside a set of probability \(O_B(N^{-B}+e^{-cL^6})\) we have
\[
 |F_N(\theta)/\sqrt N-\mathcal B_1|
 \le |Z_y(\theta)/\sqrt N-\mathcal B_1|
       +\frac{|R_y(\theta)|+|S_N(y;\theta)|}{\sqrt N}
 \le L^{-3}+L^{-20}+L^{-4}\le2L^{-3}.
\]
\end{proof}
\begin{proof}[Proof of Theorem~\ref{th:tail}]
Take \(B>C^2+3\), and then choose \(D_C=D(B)\). The random variable \(\mathcal B_1\) has density \(\pi^{-1}e^{-|z|^2}\) on the complex plane. Thus, for \(a\ge0\),
\[
 \PP(|\mathcal B_1|>a)=\int_a^\infty 2re^{-r^2}\,\dd r=e^{-a^2}.
\]
Put \(\delta:=2L^{-3}\). By Lemma~\ref{lem:couple}, we obtain
\[
 e^{-(u+\delta)^2}-O_B(N^{-B})
 \le \PP_f\{|F_N(\theta)|>u\sqrt N\}
 \le e^{-(u-\delta)_+^2}+O_B(N^{-B}).
\]
For \(0\le u\le C\sqrt L\),
\[
 |(u\pm\delta)_+^2-u^2|\le 2C\sqrt L\,\delta+\delta^2\ll_C L^{-5/2},
 \qquad e^{u^2}N^{-B}\le N^{C^2-B}.
\]
Dividing by \(e^{-u^2}\) proves \eqref{eq:relative}.
\end{proof}

\subsection{Common cutoffs and short sums}\label{sec:setup}
We now turn to the almost sure estimates. To compare sums at different endpoints we shall use the same cutoff for the largest prime factor throughout a block of integers. Until the end of Section~\ref{sec:extremes}, unless otherwise specified, \(n\) denotes the endpoint and \(L\) a common logarithmic scale. Let \(L=2^j\), \(\ell=\log L\) and \(\lambda=\sqrt L\,\ell^{3/2}\). We put \(J:=\exp(D\lambda)\) and \(T:=2J\). We shall use the cutoffs \(y:=T^{1000}\) and \(Q_0:=L^B\). The parameter \(T\) determines the major arcs, while \(Q_0\) separates the two regions in Section~\ref{sec:major}. Here \(D\) is a sufficiently large absolute constant, and \(B\) is fixed sufficiently large below. We keep these parameters fixed for \(2^L\le n\le 2^{2L}\). Subdivide this range into the \(L\) intervals \([X,2X]\) with \(X\) a power of two. In each such interval put
\[
 \M_X:=\bigcup_{q\le T}\bigcup_{a\bmod q}^{*}
 \{\theta:\|\theta-a/q\|\le T/X\},\qquad \m_X:=\T\setminus\M_X .
\]
In particular \(|\M_X|\ll \frac{T^3}{X}=X^{-1+o(1)}\). Throughout, \(\log X\asymp L\), and \(\log y\) is bounded above by an absolute constant times \(\sqrt{\log n}(\log\log n)^{3/2}\) for \(X\le n\le2X\).

For integers \(0\le a<b\le 2X\) write
\[
 A_{p;a,b}(\theta):=\sum_{\substack{a<pk\le b\\ P^+(k)<p}} f(k)e(pk\theta),
\]
where \(P^+(1)=1\). Put \(Z_{a,b}:=\sum_{p>y}f(p)A_{p;a,b}\) and \(V_{a,b}:=\sum_{p>y}|A_{p;a,b}|^2\), with both sums restricted to \(p\le b\). We write \(Z_b,V_b,A_{p;b}\) when \(a=0\), and denote the diagonal part of \(V_{a,b}\) by \(d_{a,b}\le b-a\). We have \(F_n=Z_n+R_n+S_n\), where \(S_n\) is the sum over \(P^+(k)\le y\) and \(R_n\) is the sum over \(P^+(k)>y\) with the largest prime factor repeated.

We shall apply \eqref{rough:tensor}, \eqref{rough:holder} and \eqref{rough:thin} with \(N=2X\) and \(k=\lfloor\sqrt{L/\ell}\rfloor\). For any fixed \(a_0\) used below, we need bounds of \(XL^{-a_0}\) for the off-diagonal sum and \(\sqrt X L^{-a_0}\) for the linear sum. If \(d\ge cD\lambda\), the probability that either sum exceeds its bound in absolute value is \(O(X^{-20})\), even after summing over the \(O(L)\) dyadic ranges. Indeed, by Markov's inequality the logarithm of each probability is at most \(-(c'D-C')L+o(L)\). We take \(D\) sufficiently large throughout.

\begin{lemma}\label{rough}
At each fixed \(\theta\in\m_X\), uniformly in deterministic \(a,b\),
\[
 \PP(|V_{a,b}-d_{a,b}|>XL^{-85})\ll X^{-20}.
\]
For \(X\le m\le 2X\) we have \(d_{0,m}=m+o(XL^{-85})\), and at every fixed angle
\[
 \PP\big(\max_{p>y}|A_{p;m}|>\sqrt m L^{-100}\big)\ll X^{-18}.
\]
Moreover, almost surely, for all sufficiently large \(j\) and every dyadic interval \([X,2X]\) in the block under consideration, we have
\begin{equation}\label{errors}
 \max_{X\le n\le 2X}\big(\|S_n\|_\infty+\|R_n\|_\infty\big)
 \le \sqrt X L^{-40}.
\end{equation}
\end{lemma}

\begin{proof}
By Dirichlet approximation with maximum denominator \(\lfloor 2X/J\rfloor\), a point of \(\m_X\) admits a reduced approximation of accuracy \(q^{-2}\) with \(J\le q\le 2X/J\), since \(q<J\) would put the point in \(\M_X\). The off-diagonal coefficients are precisely those in \eqref{shortker} with \(N=2X\), \(N_1=a\) and \(N_2=b\). Since \(\lambda\asymp \Lambda_{2X}\), Lemma~\ref{rough:kernel} with \(s=\log J\) yields a saving \(d\gg D\lambda\) in each dyadic range. With \(k=\lfloor\sqrt{L/\ell}\rfloor\), we obtain from \eqref{rough:tensor} and \eqref{rough:holder}
\[
 \|V_{a,b}-d_{a,b}\|_{2k}^2
 \ll X^2 L\exp\bigl(-cD\lambda/(1+\log(2k))+Ck\ell\bigr).
\]
Applying Markov's inequality, we obtain
\[
 \PP(|V_{a,b}-d_{a,b}|>XL^{-85})
 \le \left(C L^{171}e^{-(c'D-C')\sqrt{L\ell}}\right)^k
 \ll X^{-20},
\]
since \(k\sqrt{L\ell}\sim L\), \(k\ell=o(L)\) and \(\log X\le2L\log2\).

The repeated terms number \(O(X/y)\). With \(\sigma=1-1/\log y\), the smooth count is at most
\[
 (2X)^\sigma\prod_{p\le y}(1-p^{-\sigma})^{-1}
 \ll X\exp\bigl(-\log(2X)/\log y+O(\ell)\bigr).
\]
Thus for every fixed \(A>0\),
\[
 0\le m-d_{0,m}\ll X\{y^{-1}+\exp(-cL/\lambda+O(\ell))\}=o(XL^{-A}).
\]
Both \(R_n\) and \(A_{p;m}\) have support of size \(O(X/y)\). By \eqref{rough:thin} with \(d=\log y-O(1)\), the probability of exceeding \(\sqrt X L^{-100}\) in absolute value is again \(O(X^{-20})\). Here the threshold \(\sqrt X L^{-100}\) introduces a factor \(L^{200}\) in place of \(L^{171}\) in the moment bound. Summing over \(p\le2X\), we obtain an exceptional probability of \(O(X^{-19})\). For a grid \(\mathcal T_X\) of \(\lceil16\pi X\rceil\) equally spaced angles, we have by Bernstein's inequality
\[
 \|R_n\|_\infty\le\max_{\mathcal T_X}|R_n|+
 \frac{2\pi n}{16\pi X}\|R_n\|_\infty
 \le\max_{\mathcal T_X}|R_n|+\tfrac14\|R_n\|_\infty .
\]
The sum of the exceptional probabilities over all endpoints and grid points is \(\ll\sum_j 2^j(2^{2^j})^{-18}<\infty\). Since \(\log y\ll\Lambda_n\), we have by Corollary~\ref{cor:cutoff}
\[
 \max_{X\le n\le2X}\|S_n\|_\infty
 \ll\sqrt X\exp(-c\sqrt{L/\ell})=o(\sqrt X L^{-40})
\]
almost surely. Combining the estimates proves \eqref{errors}.
\end{proof}

Applying \eqref{rough:exp} to the interval \((a,b]\) in the four signed coordinate directions, we use
\[
 |w|>z\ \Longrightarrow\
 \max_{\zeta\in\{1,-1,i,-i\}}\Re(\bar\zeta w)
 =\max(|\Re w|,|\Im w|)>z/\sqrt2 .
\]
Thus for \(z,v>0\),
\begin{equation}\label{exp}
 \PP\big(|Z_{a,b}(\theta)|>z,\ V_{a,b}(\theta)\le v\big)
 \le 4\exp(-z^2/(2v)).
\end{equation}

\subsection{The covariance at two angles}\label{sec:pair}
For a fixed \(X\le m\le 2X\) write
\[
 C_m(\theta,\phi)=\sum_{p>y}A_{p;m}(\theta)\overline{A_{p;m}(\phi)}
 =\sum_{u/v} f(u)\overline{f(v)}D_{u,v}(u\theta-v\phi),
\]
where \(u/v\) is reduced, \(M=\max(u,v)\le m/y\), and
\[
 D_{u,v}(z):=
 \sum_{\substack{pd\le m/M\\ p>\max(y,P^+(d),P^+(u),P^+(v))}}e(pd z).
\]
Here the term \(u=v=1\) is included. Since \(pd\) determines \(p\), all coefficients are zero or one. By Parseval's identity we have \(\int_\T |D_{u,v}|^2\le m/M\). Hence
\[
 \int_\T |D_{u,v}|^4\le\|D_{u,v}\|_\infty^2\int_\T |D_{u,v}|^2\le(m/M)^3 .
\]
For two distinct reduced ratios the corresponding forms are independent and uniform. Indeed, for integers \(a,b\),
\[
 \int_{\T^2}e\big(a(u\theta-v\phi)+b(u'\theta-v'\phi)\big) \,\dd\theta\,\dd\phi =\one_{\{au+bu'=0\}}\one_{\{av+bv'=0\}} =\one_{\{a=b=0\}},
\]
since \(uv'-u'v\ne0\). These are exactly the Fourier coefficients of Haar measure on \(\T^2\).

\begin{lemma}\label{pair}
There is a deterministic set \(\mathcal B_m\subset\T^2\) of measure \(O(L^{700}/X)\) such that for each pair outside this set
\[
 \PP_f\{|C_m(\theta,\phi)|>mL^{-80}\}\ll X^{-18}.
\]
\end{lemma}
\begin{proof}
For fixed \(c<1\), an exceptional set of measure \(X^{-1+o(1)}\) would suffice at level \(c^2\log m\). Within \(O(\ell)\) of \(\log m\), we need to replace the factor \(X^{o(1)}\) by a fixed power of \(L\). To do so, we distinguish between pairs of angles for which one coefficient is large and those for which two or more coefficients are large.

There are \(O(U^2)\) reduced ratios with \(U\le M<2U\). Thus the coefficients of modulus at most \(\frac{m}{U^2L^{90}}\) contribute \(O(mL^{-90})\) in this range. We call a coefficient large if \(|D_{u,v}(u\theta-v\phi)|>\frac{m}{U^2L^{90}}\). By Chebyshev's inequality, the sum of the measures of the corresponding sets is at most
\[
 \sum_{U\le M<2U}\frac{U^4 L^{180}}{m^2}\int_\T |D_{u,v}|^2
 \ll U^2\frac{U^4 L^{180}}{m^2}\frac mU
 \ll U^5 L^{180}/X.
\]
For \(U\le L^{100}\), we exclude all pairs \((\theta,\phi)\) for which at least one coefficient is large. Summing the preceding bound over dyadic \(U\le L^{100}\), we see that the measure of the exceptional set is \(O(L^{680}/X)\).

For \(U>L^{100}\), the contribution of a single coefficient is at most \(m/U<mL^{-100}\). Thus for \(L^{100}<U\le e^{3D\lambda}\) it suffices to exclude pairs for which at least two coefficients are large in the same dyadic range. Let \(\mathcal B_1\) denote the union of these exceptional sets. By pairwise independence, we have
\[
 |\mathcal B_1|
 \ll\sum_U (U^5L^{180}/X)^2=X^{-2+o(1)} .
\]
Indeed, if \(E_i\) denotes the event that the \(i\)-th coefficient in a given dyadic range is large, then \(\big|\bigcup_{i<j}(E_i\cap E_j)\big|\le\sum_{i<j}|E_i||E_j|\). On the remaining pairs the total contribution of these dyadic ranges is at most
\[
 \sum_{\substack{U>L^{100}\\U\ {\rm dyadic}}}\frac mU+
 \sum_{\substack{U\le e^{3D\lambda}\\U\ {\rm dyadic}}}
 O\left(U^2\frac{m}{U^2 L^{90}}\right)
 \ll mL^{-100}+mL^{-89}.
\]

It remains to consider the dyadic ranges \(U>e^{3D\lambda}\). To apply \eqref{rough:tensor} to this part of \(C_m(\theta,\phi)\), we first estimate the sum of the squares of its coefficients. Put \(K:=\sum |D_{u,v}(u\theta-v\phi)|^2\), where the sum runs over the reduced ratios in these ranges. There are \(O(M)\) such ratios of height \(M\). Thus the preceding integral estimates yield \(\int K\ll\sum_{M\le m/y} M(m/M)\ll m^2/y\). By pairwise independence the mixed terms in the variance vanish, so that
\[
 \int\left|K-\int K\right|^2
 \ll m^3\sum_{M>e^{3D\lambda}}M^{-2}\ll m^3 e^{-3D\lambda}.
\]
Since \(y\ge e^{1000D\lambda}\), we obtain by Chebyshev's inequality
\[
 |\{K>m^2e^{-D\lambda}\}|
 \ll\frac{m^3e^{-3D\lambda}}{m^4e^{-2D\lambda}}
 \ll X^{-1}e^{-D\lambda}.
\]
Let \(C^{\rm tail}\) denote the contribution from these last ranges. Outside the exceptional sets just constructed, we have \(\sum|D_{u,v}|^2\le m^2e^{-D\lambda}\) in each such range. With \(k=\lfloor\sqrt{L/\ell}\rfloor\), \eqref{rough:tensor} and \eqref{rough:holder} imply
\[
 \PP_f(|C^{\rm tail}|>mL^{-80}/2)
 \le\left(C L^{161}\exp\bigl(-(cD-C')\sqrt{L\ell}\bigr)\right)^k
 \ll X^{-18}.
\]
The remaining terms contribute \(o(mL^{-80})\), and the total measure discarded is \(O(L^{680}/X+X^{-2+o(1)}+X^{-1}e^{-D\lambda})\).
\end{proof}

\begin{lemma}\label{gaussian}
Fix \(m\) as above. At any \(\theta\in\m_X\), or any pair \((\theta,\phi)\in\m_X^2\setminus\mathcal B_m\), the vector of values \(\frac{Z_m}{\sqrt m}\) can be coupled with one or two independent standard complex Gaussians with Euclidean error at most \(4L^{-30}\) except on an event of probability \(O(X^{-15})\). The Gaussian vector is independent of the prime values up to \(y\).
\end{lemma}

\begin{proof}
Apply Theorem~\ref{th:coupling} with \(d=1,2\) and \(a_p=m^{-1/2}(A_{p;m}(\theta_i))_{i\le d}\), using the values at primes up to \(y\) as initial information. By Lemmas~\ref{rough} and~\ref{pair} we may take \(\delta=L^{-78}\), \(b=2L^{-100}\) and \(\varepsilon\ll X^{-18}\). With \(r=L^{-70}\) and \(u=4L^{-30}\) we have, on the good event,
\[
 \|V-I_d\|_{\rm op}
 \le\max_i |V_m(\theta_i)/m-1|+\one_{\{d=2\}}|C_m(\theta_1,\theta_d)|/m
 \le 2L^{-85}+L^{-80}.
\]
Moreover, \(\max_p\|a_p\|_2\le\sqrt d\,L^{-100}\). With the above choices of the parameters, we have \(r^2/b^2=L^{60}/4\) and \(\frac{u^2}{\delta+r}\ge8L^{10}\). Thus the failure probability is \(O(X^{-18}+e^{-cL^{10}})=O(X^{-15})\).
\end{proof}

For \(0\le t_i\le 2\log(2X)\), the preceding lemma implies
\begin{equation}\label{joint}
 \PP_f\left(\bigcap_{i=1}^d
   \{|Z_m(\theta_i)|^2>mt_i\}\right)
 =\exp\left(-\sum_{i=1}^d t_i\right)(1+O(L^{-29})).
\end{equation}
Put \(h=4L^{-30}\), \(t_i^\pm=(\sqrt{t_i}\pm h)_+^2\). By the same comparison as in Corollary~\ref{cor:radial},
\[
 e^{-\sum_i t_i^+}-O(X^{-15})
 \le\PP_f\Big(\bigcap_i\{|Z_m(\theta_i)|^2>mt_i\}\Big)
 \le e^{-\sum_i t_i^-}+O(X^{-15}).
\]
Here \(\sum_i|t_i^\pm-t_i|\ll h\sqrt L+h^2\ll L^{-29}\) and \(X^{-15}e^{\sum_i t_i}\le X^{-15}(2X)^4\ll X^{-11}\). The coupling is constructed separately for each pair. Only the probability estimate is integrated in the angles.

\subsection{Estimates for the full sum at two angles}\label{sec:full-pair}
For the mean square assertion of Theorem~\ref{th:volume} and for the lower bound in Theorem~\ref{th:geometry} we shall need an estimate for \(F_n\) itself at two angles. For fixed \(n\in[X,2X]\) remove the slightly larger major arcs
\[
 \mathcal M'_n:=\bigcup_{q\le Q_*}\bigcup_{a\bmod q}^*
  \{\theta:\|\theta-a/q\|\le Q_*/n\},
\]
where \(Q_*:=\exp(\sqrt{\log n}(\log\log n)^2)\). They contain \(\M_X\) for large \(n\) and have measure \(n^{-1+o(1)}\). We may apply Lemma~\ref{lem:smooth} with its cutoff chosen above the common \(y\), since \(Q_*\) eventually dominates every fixed \(\exp(C\lambda)\). At each fixed remaining angle \(\frac{S_n}{\sqrt n}=O(L^{-4})\) except with probability \(O(X^{-12})\). The same holds for \(R_n\) by \eqref{rough:thin}, as in the proof of Lemma~\ref{rough}. Shifting the radii in \eqref{joint} by \(O(L^{-4})\) changes the Gaussian probability by a factor \(1+O(L^{-7/2})\). The exceptional probability \(O(X^{-12})\) is negligible compared with \((2X)^{-4}\). More explicitly, with \(d=1,2\) and the same range of levels,
\[
 \PP_f\Big(\bigcap_{i=1}^d\{|F_n(\theta_i)|^2>nt_i\}\Big)
 =e^{-\sum_i t_i}\left(1+O(L^{-29}+\sqrt L L^{-4}+X^{-8})\right)
\]
outside \(\mathcal M'_n\) in each coordinate and, for \(d=2\), outside \(\mathcal B_n\). For the upper shift at the endpoint \(t_i=2\log(2X)\) we apply Lemma~\ref{gaussian} directly, with the two errors in the radii added together. This proves the required relative error \(O(L^{-5/2})\).

\section{A maximal estimate on the major arcs}\label{sec:major}
We keep the notation of Section~\ref{sec:setup}. The small measure of \(\M_X\) alone tells us little about the maximum, since even one point on these arcs could affect it. We shall prove the following estimate simultaneously for all the endpoints in a block.

\begin{proposition}\label{prop:major}
Almost surely, as \(j\to\infty\) with \(L=2^j\),
\begin{equation}\label{major}
 \max_{2^L\le X<2^{2L}}\ \max_{X\le n\le 2X}
 \sup_{\theta\in\M_X}|F_n(\theta)|/\sqrt{n\log n}
 \longrightarrow0,
\end{equation}
where \(X\) runs over powers of two.
\end{proposition}
The arcs in Corollary~\ref{cor:split} are wider. We shall deal with the additional points in Section~\ref{sec:end} using the estimates on the minor arcs.

There are \(L\) dyadic intervals \([X,2X]\) in the block. If we estimate the second moment separately on each interval and add the bounds, we lose a factor \(L\). We shall instead average over a short interval about the largest prime factor. This allows us to estimate the variation of the resulting coefficients as the endpoint runs through the whole block.

\subsection{Averaging over the largest prime factor}
Fix \(X\le m\le 2X\), \(\theta=a/q+x/m\), \((a,q)=1\), \(q\le T\), \(|x|\le 2T\). Set \(H=T^{100}\) and put
\[
 G_b(r):=\sum_{\substack{k\le m/r\\P^+(k)<r}}
       f(k)e(bk/q+xrk/m).
\]
We define the corresponding average by
\[
 U_{m,q}(x):=\frac1{\varphi(q)}\sum_{b\bmod q}^{*}
              \int_y^m |G_b(r)|^2\frac{\dd r}{\log r}.
\]
By orthogonality, we have, uniformly in \(b,x\),
\[
 \E|G_b(r)|^2=\sum_{\substack{k\le m/r\\P^+(k)<r}}1\le m/r.
\]
Integrating with respect to \(r\) and averaging over \(b\), we obtain
\[
 \E U_{m,q}(x)\le m\int_y^m\frac{\dd r}{r\log r}
 =m\log\frac{\log m}{\log y}\ll m\ell .
\]
We now compare \(V_m(\theta)\) with \(U_{m,q}(x)\). For the chosen representation \(\theta=a/q+x/m\), we shall construct a nonnegative error term \(\mathcal E_m(\theta)\) with \(\E\mathcal E_m(\theta)\ll mT^{-98}\) such that
\begin{equation}\label{continuous}
 V_m(\theta)\ll U_{m,q}(x)+\mathcal E_m(\theta).
\end{equation}
For \(y<p\le m\) put \(b_p=ap\bmod q\) and average over \(p\le r\le p(1+1/H)\) with density \(H/p\). We take \(\mathcal E_m\) to be the sum of these averages of \(|A_{p;m}(\theta)-G_{b_p}(r)|^2\). The inequality \(|A|^2\le2|A-G|^2+2|G|^2\) gives
\[
 V_m(\theta)\le2\mathcal E_m(\theta)
 +2\sum_{b\bmod q}^*\int_y^{m(1+1/H)}|G_b(r)|^2
 \sum_{\substack{r/(1+1/H)\le p\le r\\y<p\le m\\ap\equiv b\bmod q}}
 \frac Hp\,\dd r .
\]
Here \(p>y>q\), so \(b_p\) is reduced. The interval for \(p\) has length \(r/(H+1)\), and each weight is at most \(2H/r\). Since \(a\) is invertible modulo \(q\), the weight at \(r\) is at most
\[
 \sum_{\substack{r/(1+1/H)\le p\le r\\ap\equiv b\bmod q}}\frac Hp
 \ll\frac Hr\frac{r/(H+1)}{\varphi(q)\log(r/((H+1)q))}
 \ll\frac1{\varphi(q)\log r}
\]
by \mbox{Brun-Titchmarsh}, since \(r\ge y=T^{1000}\) and \(\log(r/(2Hq))\gg\log r\). For \(r>m\) the sum \(G_b(r)\) vanishes. Substituting this bound into the integral proves the comparison in \eqref{continuous}.

To bound the error, apply orthogonality in \(k\) for each fixed \(p,r\). For \(r\in[p,p(1+1/H)]\) write \(\mathcal A=\{k\le m/p:P^+(k)<p\}\) and \(\mathcal G=\{k\le m/r:P^+(k)<r\}\). Then
\begin{align*}
 \E|A_{p;m}(\theta)-G_{b_p}(r)|^2
 &=|\mathcal A\mathbin{\triangle}\mathcal G|
 +\sum_{k\in\mathcal A\cap\mathcal G}|e(xk(r-p)/m)-1|^2\\
 &\le|\mathcal A\mathbin{\triangle}\mathcal G|
     +16\pi^2(T/H)^2|\mathcal A|.
\end{align*}
We have \(\sum_p|\mathcal A|\le m\), by uniqueness of the largest prime factor. If \(k\in\mathcal A\setminus\mathcal G\), then \(m/(1+1/H)<pk\le m\), with \(p\) the largest prime factor of \(pk\). There are at most \(m/H+1\) such pairs. If \(k\in\mathcal G\setminus\mathcal A\), then \(k\) has a prime factor in \([p,r)\). Thus for fixed \(p,r\) the number of such \(k\) is at most
\[
 \frac mp\sum_{\substack{p\le l<p(1+1/H)\\ l\ {\rm prime}}}\frac1l
 \ll\frac mp\left(\frac1H+\frac1p\right).
\]
Since the averaging measure in \(r\) has mass one for each \(p\), we have
\begin{align*}
 \E\mathcal E_m(\theta)
 &\ll m(T/H)^2+m/H+1+
       \frac mH\sum_{p\le m}p^{-1}+m\sum_{p>y}p^{-2}\\
 &\ll m\left(T^{-198}+(1+\ell)T^{-100}+m^{-1}+T^{-1000}\right)
 \ll mT^{-98}.
\end{align*}
We shall use this bound on the finite grids of Section~\ref{sec:grid}.

\subsection{A maximal estimate for the conditional variance}
\noindent\emph{Variation of a coefficient.} Put \(W_{m,q}=(U_{m,q}-\E U_{m,q})/m\). To estimate the variation in \(m\), we first rescale the variable of integration so that \(m\) disappears from the exponential. For each fixed value of the new variable the remaining weight, as a function of \(m\), jumps at most once and then decreases.

For \(u/v\ne1\) reduced write \(M=\max(u,v)\), \(h=u-v\), \(g=(|h|,q)\), and \(r_d=\max(y,P^+(d),P^+(u),P^+(v))\). The coefficient of \(f(u)\overline{f(v)}\) in \(W_{m,q}(x)\) is
\begin{equation}\label{coef}
 C_{u,v}(m,x)=\frac1{M\varphi(q)}\sum_{d\le 2^{2L}}\frac{c_q(dh)}d
       \int_0^1\frac{\one_{\{tm>dMr_d\}}}{\log(tm/(dM))}
           e(xht/M)\,\dd t .
\end{equation}
The quotient is defined to be zero unless the indicator is one. To see this, write the two indices in the expansion of \(|G_b(r)|^2\) as \(du,dv\). The diagonal has been removed in \(W_{m,q}\), and the range of integration is \(r_d<r\le m/(dM)\). Summing over the reduced residue classes, we obtain
\[
 \sum_{b\bmod q}^{*}e(bd(u-v)/q)=c_q(dh).
\]
For each \(d\), the change of variable \(t=dMr/m\) gives
\[
 \frac1m\int_{r_d}^{m/(dM)}e(xrdh/m)\frac{\dd r}{\log r}
 =\frac1{dM}\int_0^1
 \frac{\one_{\{tm>dMr_d\}}e(xht/M)}{\log(tm/(dM))}\,\dd t,
\]
where the first integral is taken to be zero for \(dMr_d\ge m\).

Write \(\TV_m\) for total variation on \([2^L,2^{2L}]\), allowing an initial value zero. For \(i=0,1\), put \(a_{u,v}= \frac{(1+\ell)g\tau(q/g)}{M\varphi(q)}\). We have
\begin{align}
 \sup_m|\partial_x^i C_{u,v}(m,x)|
   &\ll a_{u,v}(|h|/M)^i\min(1,M/|xh|),\label{size}\\
 \TV_m(\partial_x^i C_{u,v}(m,x))
   &\ll a_{u,v}(|h|/M)^i .\label{tv}
\end{align}
At \(x=0\) the minimum is one. Put \(B_d(t,m)=\frac{\one_{\{tm>dMr_d\}}}{\log(tm/(dM))}\), with the same convention as in \eqref{coef}. Holding either variable fixed, the function of the other variable jumps at most once and then decreases. Thus \(\|B_d\|_\infty\le1/\log r_d\) and \(\TV_m B_d,\ \TV_t B_d\le2/\log r_d\). It follows that \(\TV_t(t^iB_d)\le3/\log r_d\) for \(i=0,1\). For \(i=0,1\) write \(I_i(m):=\int_0^1 t^i B_d(t,m)e(xht/M)\,\dd t\). For any increasing list \(m_j\), with the initial value zero included,
\[
 \sum_j|I_i(m_j)-I_i(m_{j-1})|
 \le\int_0^1t^i\TV_m B_d(t,m)\,\dd t\le2/\log r_d.
\]
For \(xh\ne0\), integration by parts also gives
\[
 |I_i(m)|\le\frac M{2\pi|xh|}
 \big(2\|t^iB_d\|_\infty+\TV_t(t^iB_d)\big)
 \ll\frac M{|xh|\log r_d}.
\]
Combine this with \(|I_i|\le1/\log r_d\) and the factor \((2\pi i h/M)^i\) from differentiation. It remains to check
\[
 \sum_{d\le2^{2L}}\frac{|c_q(dh)|}{d\log r_d}
 \ll g\tau(q/g)(1+\ell).
\]
For \(b_0=(q,dh)\) the formula \(c_q(dh)=\mu(q/b_0)\frac{\varphi(q)}{\varphi(q/b_0)}\) gives \(|c_q(dh)|\le b_0=g(d,q/g)\). Using the identity
\[
 (d,q/g)=\sum_{a\mid(d,q/g)}\varphi(a)
\]
and writing \(d=ab\), we obtain
\[
 \sum_{d\le2^{2L}}\frac{|c_q(dh)|}{d\log r_d}
 \le g\sum_{a\mid q/g}\frac{\varphi(a)}{a}
     \sum_{b\le2^{2L}}\frac1{b\log\max(y,P^+(b))}.
\]
Since \(\sum_{a\mid q/g}\varphi(a)/a\le\tau(q/g)\), it suffices to show
\[
 \sum_{b\le2^{2L}}\frac1{b\log\max(y,P^+(b))}\ll 1+\ell .
\]
Indeed, \(\sum_{P^+(b)\le z}1/b=\prod_{p\le z}(1-1/p)^{-1}\ll\log z\). Thus the terms with \(P^+(b)\le y\) contribute \(O(1)\), and for \(z=y^{2^r}\), \(r\ge0\), we have
\[
 \sum_{z<P^+(b)\le z^2}\frac1{b\log P^+(b)}
 \le\frac1{\log z}\prod_{p\le z^2}(1-1/p)^{-1}\ll1.
\]
There are \(O(1+\log(2L/\log y))=O(1+\ell)\) relevant values of \(r\). The use of a common cutoff \(y\) in \eqref{coef} makes \(r_d\) independent of \(m\). Thus, for each fixed \(t\), the condition \(tm>dMr_d\) introduces at most one jump as \(m\) increases.

\noindent\emph{The maximum over the endpoints.} For \(P={Q_0},T\) and each \(X\), let \(h_P:=\lfloor X/P^{10}\rfloor\) and put
\[
 \mathcal R_P(X):=\{X+kh_P: k\in\mathbb Z_{\ge0},\ X+kh_P\le2X\}.
\]
Let \(\mathcal R_P\) be the union of these sets over \(X\), so that \(R_P:=|\mathcal R_P|\ll LP^{10}\). The reason for using two grids is that our second moment estimate in the inner region involves the factor \((\log(2R_P))^2\), as we shall see in \eqref{rm}. With \(P={Q_0}\) we have \(\log(2R_{Q_0})\ll_B1+\ell\), whereas the finer grid with \(P=T\) would give a factor too large for this estimate.

We shall prove that almost surely, for all sufficiently large \(j\),
\begin{equation}\label{inner}
 \max_{m\in\mathcal R_{Q_0}}\max_{q\le {Q_0}}\sup_{|x|\le2{Q_0}}
           |W_{m,q}(x)|\le L^{3/4}.
\end{equation}
For the outer region we shall prove, on the same event and for all sufficiently large \(j\), that
\begin{equation}\label{outer}
 \max_{m\in\mathcal R_T}\
   \sup_{\substack{q\le T,\ |x|\le2T\\ \max(q,|x|)>{Q_0}}}
           |W_{m,q}(x)|\le 1.
\end{equation}
Order the elements of \(\mathcal R_P\) increasingly. For a sequence indexed by these endpoints, take successive differences starting from zero and pad the list of differences with zeros to the next power of two. Write \(\Delta_D\) for the sum of the differences in a dyadic block \(D\). At each fixed level, by \eqref{size} and \eqref{tv} we have
\begin{equation}\label{variation}
 \sum_D |\Delta_D\partial_x^i C_{u,v}|^2
 \le 2\sup_m|\partial_x^i C_{u,v}|\,
              \TV_m(\partial_x^i C_{u,v})
 \ll a_{u,v}^2\min(1,M/|xh|).
\end{equation}
To see how the decay in \(x\) enters, put \(A_m:=\partial_x^i C_{u,v}(m,x)\). By the disjointness of the blocks at this level, we have
\[
 \sum_D|\Delta_D A|^2\le\max_D|\Delta_D A|\sum_D|\Delta_D A|
 \le 2\sup_m|A_m|\,\TV_m A.
\]
The factor \(\min(1,M/|xh|)\) comes from the supremum in \eqref{size}.

For \(p=2,4\) set \(\rho_2=1,\ \rho_4=w_2\) and \(c_2=0,\ c_4=C_0\), where \(C_0\) is the exponent in the bound for \(\sum_{u\le z} w_2(u)^2\) following \eqref{rough:weight}. By orthogonality for \(p=2\) and \eqref{rough:tensor} for \(p=4\),
\[
 \left\|\max_D|\Delta_D\partial_x^i W_{\cdot,q}(x)|\right\|_p^2
 \le\sum_D\|\Delta_D\partial_x^i W_{\cdot,q}(x)\|_p^2
 \ll\sum_{u/v\ne1} \rho_p(u)\rho_p(v)a_{u,v}^2\min(1,M/|xh|),
\]
where we sum only over \(M\le 2^{2L}\). Indeed, for \(p\ge2\),
\[
 \|\max_D|X_D|\|_p^2
 \le\left\|\sum_D|X_D|^2\right\|_{p/2}
 \le\sum_D\|X_D\|_p^2.
\]
For \(M\asymp U\) and fixed \(h\), each \(u\) determines \(v\) and conversely, so
\[
 \sum_{\substack{M\asymp U\\u-v=h}}\rho_p(u)\rho_p(v)
 \le \frac12\sum_{\substack{M\asymp U\\u-v=h}}
       (\rho_p(u)^2+\rho_p(v)^2)
 \le\sum_{n\le2U}\rho_p(n)^2\ll UL^{c_p}.
\]
For each \(q\), put \(A(q):=\sum_{d\mid q}\tau(d)^2/d\) and \(b(q):=\frac{qA(q)}{\varphi(q)^2}\). To describe the dependence on \(x\), we write \(w(x):=\frac{\log(2+|x|)}{1+|x|}\). For \(g\mid q\), summing first over multiples \(h=\pm gk\), we obtain
\[
 \sum_{k\le 2U/g}\min\left(1,\frac{2U}{gk|x|}\right)
 \ll \frac{U}{g}\,w(x).
\]
For \(|x|\le1\) the trivial estimate suffices. Otherwise write \(A_0:=2U/g\) and split the sum at \(A_0/|x|\). For \(A_0\ge1\) we have
\[
 \sum_{k\le A_0}\min\left(1,\frac {A_0}{k|x|}\right) \le \frac {A_0}{|x|}+\frac {A_0}{|x|}\sum_{A_0/|x|<k\le A_0}k^{-1}
 \ll\frac{A_0(1+\log|x|)}{|x|}.
\]
On summing over \(g\mid q\), we see that the contribution from \(M\asymp U\) is bounded by a constant multiple of
\begin{align*}
 &\frac{(1+\ell)^2}{U^2\varphi(q)^2}
    UL^{c_p}\sum_{g\mid q}g^2\tau(q/g)^2\frac Ug w(x)\\
 &\qquad=(1+\ell)^2 L^{c_p}w(x)
           \frac{q}{\varphi(q)^2}\sum_{d\mid q}\frac{\tau(d)^2}{d}
 =(1+\ell)^2 L^{c_p}b(q)w(x).
\end{align*}
There are \(O(L)\) dyadic ranges for \(M\). Denote the blocks on level \(j'\) by \(\mathcal D_{j'}\). Since each partial sum involves at most one block per level, for \(W_m^{(i)}=\partial_x^iW_{m,q}(x)\) we have
\[
 \|\max_m|W_m^{(i)}|\|_p
 \le\sum_{j'}\|\max_{D\in\mathcal D_{j'}}|\Delta_D W^{(i)}|\|_p
 \ll\log(2R_P)\big((1+\ell)^2 L^{1+c_p}b(q)w(x)\big)^{1/2}.
\]
Squaring both sides, we obtain
\begin{equation}\label{rm}
 \left\|\max_{m\in\mathcal R_P}|\partial_x^i W_{m,q}(x)|\right\|_p^2
 \ll (\log(2R_P))^2(1+\ell)^2 L^{1+c_p} b(q)w(x).
\end{equation}

For any unit interval \(D_1\), the fundamental theorem of calculus and H\"older's inequality give
\[
 \max_m\sup_{x\in D_1}|W_{m,q}(x)|^p
 \ll_p\int_{D_1}\sum_{i=0}^1\max_m|\partial_x^i W_{m,q}(x)|^p\,\dd x.
\]
For fixed \(x\in D_1\), integrate \(|W_{m,q}(x)|\le |W_{m,q}(t)|+\int_{D_1}|\partial_x W_{m,q}|\) over \(t\in D_1\), then raise to the \(p\)-th power. Using \(\frac{q}{\varphi(q)}\ll\log\log(3q)\) we have
\[
 \sum_{q\le Q_0}b(q)
 \ll(\log\log(3Q_0))^2 \sum_{d\le Q_0}\frac{\tau(d)^2}{d^2}
 \sum_{r\le Q_0/d}\frac1r
 \ll(\log\log(3Q_0))^2\log(2Q_0),
\]
since \(\sum_d\tau(d)^2/d^2\le\zeta(2)^4\). Also \(A(q)\le\tau(q)^3\), so \(b(q)\ll q^{-1+1/8}\). Taking \(P={Q_0}\) and \(p=2\) in \eqref{rm}, we have \(\log(2R_{Q_0})\ll_B1+\ell\). Hence, on integrating over \(|x|\le2{Q_0}+1\) and summing over \(q\le {Q_0}\), we obtain
\[
 \sum_{q\le {Q_0}}\E\max_{m\in\mathcal R_{Q_0}}\sup_{|x|\le 2{Q_0}}
           |W_{m,q}(x)|^2\ll_B L^{1+o(1)} .
\]
Here we used \(\int_{|x|\le 2{Q_0}+1} w(x)\,\dd x\ll\log^2(2{Q_0})\) and the fact that
\[
 (1+\ell)^4\log^3(2{Q_0})(\log\log(3{Q_0}))^2=L^{o(1)}
\]
for each fixed \(B\). At height \(L^{3/4}\) the failure probability is \(O_B(L^{-1/2+o(1)})\), summable for \(L=2^j\).

For \(P=T,\ p=4\), use \(\log(2R_T)\ll L\). Let \(S_{\rm out}\) denote the sum over \(q\) of the fourth moments of the maxima on the outer region. Squaring the right-hand side of \eqref{rm} and summing over \(q\), we obtain
\begin{align*}
 S_{\rm out}&\ll L^{C_2}
 \left(\sum_{q>{Q_0}}b(q)^2\int_{\mathbb R}w(x)^2\,\dd x+
       \sum_{q\le {Q_0}}b(q)^2\int_{|x|>{Q_0}-1}w(x)^2\,\dd x\right)\\
 & \ll L^{C_2}\left({Q_0}^{-3/4}+{Q_0}^{-1}\log^2(2{Q_0})\right)
\end{align*}
for an absolute \(C_2\). In fact
\[
 \sum_{q>{Q_0}}b(q)^2\ll\sum_{q>{Q_0}}q^{-7/4}\ll {Q_0}^{-3/4}.
\]
Splitting the integral into dyadic intervals, we also have
\[
 \int_{{Q_0}-1}^\infty w(x)^2\,\dd x
 \ll\frac1{Q_0}\sum_{j'\ge0}2^{-j'}\log^2(2^{j'+2}{Q_0})
 \ll\frac{\log^2(2{Q_0})}{Q_0} .
\]
Take \(B>\max(10,4(C_2+3))\) and let \(\mathcal A_j\) be the event that at least one of \eqref{inner} and \eqref{outer} fails. By Markov's inequality and the preceding moment estimates, we have
\[
 \sum_{j\ge j_0}\PP(\mathcal A_j)
 \ll_B\sum_{j\ge j_0}\big(2^{-j/2+o(j)}+2^{-2j}\big)<\infty.
\]
Both assertions now follow from the Borel-Cantelli lemma.

\subsection{From the major arc grids to all integers}\label{sec:grid}
Write \(\theta=a/q+z/X\), \((a,q)=1,\ q\le T,\ |z|\le T\). We take \(P={Q_0}\) when \(\max(q,|z|)\le {Q_0}\) and \(P=T\) when \({Q_0}<\max(q,|z|)\le T\). In order to apply \eqref{continuous} at \(m\in\mathcal R_P(X)\), we write \(\theta=a/q+x/m\), where \(x=mz/X\). Since \(|z|\le|x|\le2|z|\), we may use \eqref{inner} in the first case and \eqref{outer} in the second.

For fixed \(P\), we first count the unit intervals in the variable \(z\), taking account of the choices of \(X,m\) and \(a/q\). We have
\[
 \sum_X|\mathcal R_P(X)|\sum_{q\le P}\varphi(q)(2P+2)
 \ll LP^{10}P^2P=LP^{13}.
\]
Divide each unit interval into \(\lceil P^{11}\rceil\) cells and choose one deterministic point in the required region in every cell meeting it. The resulting grid \(\mathcal T_P\) has cardinality \(O(LP^{24})\). By Markov's inequality and the estimate for the error term in \eqref{continuous}, we have
\[
 \PP\left(\max_{\mathcal T_P}\frac{\mathcal E_m}m>1\right)
 \le\sum_{\mathcal T_P}\frac{\E\mathcal E_m}m
 \ll LP^{24}T^{-98}\le LT^{-74}.
\]
Since the last bound is summable in \(j\), the Borel-Cantelli lemma shows that almost surely \(\mathcal E_m\le m\) on both grids for all sufficiently large \(j\). Combining the estimate for \(\E U_{m,q}(x)\) with \eqref{inner} and \eqref{outer}, we obtain
\[
 V_m(a/q+z/X)\ll
 \begin{cases}
 mL^{3/4},&P={Q_0},\\
 m(1+\ell),&P=T .
 \end{cases}
\]
For fixed \(\eps>0\), write \(\mathcal P_{\eps}\) for the sum over both grids of the probabilities that \(|Z_m|>\eps\sqrt{mL}\) and the corresponding variance bound holds at the test point. Applying \eqref{exp} at each grid point, we obtain
\[
 \mathcal P_{\eps} \ll L{Q_0}^{24}\exp(-c_\eps L^{1/4})
       +LT^{24}\exp(-c_\eps L/(1+\ell)).
\]
This is summable since \(\log T=O(\sqrt L\,\ell^{3/2})\). Write \(D(z):=F_m(a/q+z/X)\). By orthogonality, for \(i=1,2\) we have
\[
 \E|D^{(i)}(z)|^2=\sum_{k\le m}(2\pi k/X)^{2i}\ll X.
\]
On each unit interval \(D_1\) it follows that
\[
 \E\sup_{z\in D_1}|D'(z)|^2
 \ll\int_{D_1}\E(|D'(z)|^2+|D''(z)|^2)\,\dd z\ll X.
\]
By Markov's inequality and the bound for the number of cells, we obtain
\[
 \sum_{X,m,a/q,D_1}\PP\left(\sup_{D_1}|D'|>\sqrt X P^{10}\right)
 \ll LP^{13}P^{-20}=LP^{-7}.
\]
If \(z_0\) is the selected point of the cell, the error is thus
\[
 |D(z)-D(z_0)|\le P^{-11}\sup_{D_1}|D'|\le\sqrt X/P
\]
almost surely for all sufficiently large \(j\). By \eqref{errors} the desired estimate for \(F_m\) now holds throughout the corresponding arcs at each grid endpoint \(m\).

For the interpolation in \(n\), let \(D_0\) be any interval of \(d\) positive integers and let \(|b_k|\le1\). We have
\begin{equation}\label{four}
 \E\left|\sum_{k\in D_0} b_k f(k)\right|^4\ll d^2\log(2d).
\end{equation}
To prove this, put \(r(u,v)=\#\{l:lu,lv\in D_0\}\) for \((u,v)=1\). Expanding the squared modulus and using orthogonality on reduced fractions yields
\begin{align*}
 \E\left|\sum_{k\in D_0}b_kf(k)\right|^4
 &=\sum_{(u,v)=1}\left|\sum_{lu,lv\in D_0}
               b_{lu}\overline{b_{lv}}\right|^2
 \le\sum_{(u,v)=1}r(u,v)^2 .
\end{align*}
For \(M=\max(u,v)\), the condition \(lM\in D_0\) restricts \(l\) to an interval of length \((d-1)/M\). Thus \(r\le1+d/M\), and \(r\le1\) if \(M>d\). It follows that
\[
 \sum_{(u,v)=1}r(u,v)^2
 \le\sum_{M\le d}2M(1+d/M)^2+\sum_{(u,v)=1}r(u,v)
 \ll d^2\sum_{M\le d}M^{-1}+d^2 .
\]

Fix \(m\in\mathcal R_P(X)\). For fixed \(z\) apply \eqref{four} to dyadic subintervals of the next \(h_P\) indices, padding with zeros to a power of two. Write \(B_D\) for the sum over a block \(D\), and \(\mathcal D_r\) for the \(2^r\) blocks at level \(r\). For \(i=0,1\) the coefficients of \(\partial_z^i B_D\) are \(O(1)\). Hence
\[
 \|\max_{D\in\mathcal D_r}|\partial_z^i B_D|\|_4^4
 \le\sum_{D\in\mathcal D_r}\E|\partial_z^i B_D|^4
 \ll 2^r(h_P2^{-r})^2L.
\]
Taking fourth roots and applying the triangle inequality over the levels, we obtain
\[
 \left\|\max_{m\le n\le\min(m+h_P,2X)}
   |\partial_z^i(F_n-F_m)(a/q+z/X)|\right\|_4
 \ll\sqrt{h_P}L^{1/4}\sum_{r\ge0}2^{-r/4}.
\]
As in the proof of \eqref{rm}, we used at most one block per level for each partial sum. Integrating the fourth powers for \(i=0,1\) over a unit interval \(D_1\), we obtain
\[
 \E\sup_{z\in D_1}\max_{m\le n\le\min(m+h_P,2X)}
  |(F_n-F_m)(a/q+z/X)|^4\ll h_P^2 L.
\]
At height \(\sqrt X\) the sum of the probabilities is \(O(LP^{13}L P^{-20})=O(L^2P^{-7})\), which is summable for both choices of \(P\). The truncated last interval causes no change. Thus for each fixed \(\eps>0\), eventually
\[
 \frac{|F_n(a/q+z/X)|}{\sqrt{n\log n}}
 \ll \frac{\eps\sqrt{mL}+\sqrt X(L^{-40}+P^{-1}+1)}
           {\sqrt{n\log n}}
 \ll\eps+L^{-1/2}.
\]
Taking the intersection of these events for \(\eps=1/k\) over all positive integers \(k\), we obtain Proposition~\ref{prop:major}.

\section{High points and the maximum}\label{sec:extremes}
\subsection{The second moment on the minor arcs}\label{sec:minor}
We keep the notation of Section~\ref{sec:setup}. For an interval \(I\) put
\[
 Y_m(I,t)=e^t\int_{I\cap\m_X}\one_{\{|Z_m(\theta)|^2>mt\}}\,\dd\theta .
\]
Applying \eqref{reduction:second} with \(\mathcal D=\m_X\), \(\mathcal B=\mathcal B_m\cap\m_X^2\) and using \eqref{joint}, we obtain
\begin{equation}\label{second}
 \E\big|Y_m(I,t)-|I|\big|^2
 \ll L^{-29}+ e^t L^{700}/X+|\M_X|^2,
\end{equation}
uniformly for \(0\le t\le 2\log(2X)\).
The exceptional pairs contribute only one factor of \(e^t\), since on this set we use the bound for a single angle. This allows us to take \(t\) within \(O(\ell)\) of \(\log X\).

We first establish the estimate on a finite grid. Put \(h=\lfloor X/L^8\rfloor\) and take \(m=X+kh\le2X\) with \(k\ge0\). For each such \(m\), we restrict \(t\) to \(L^{-1}\mathbb Z\cap[0,\log X-800\ell]\) and take \(I=[0,i/L]\), \(0\le i\le L\). Since \(e^t L^{700}/X\le L^{-100}\) and \(|\M_X|^2\le X^{-2+o(1)}\), the right side of \eqref{second} is \(O(L^{-29})\). The respective numbers of choices of \(X,m,t,i\) are \(O(L),O(L^8),O(L^2),O(L)\). By Chebyshev's inequality and the union bound, we obtain
\[
 \PP\left(\max_{X,m,t,i}|Y_m([0,i/L],t)-i/L|>L^{-1}\right)
 \ll L^{12}L^2L^{-29}=L^{-15}.
\]
This is summable for \(L=2^j\). By \mbox{Borel-Cantelli}, for all large \(j\), taking \(i=\lfloor La\rfloor\) for \(0\le a<1\), we have
\[
 a-2/L\le Y_m([0,i/L],t)\le Y_m([0,a],t)
 \le Y_m([0,(i+1)/L],t)\le a+2/L .
\]
By subtracting the estimates at the two endpoints, we obtain \(Y_m(I,t)=|I|+O(L^{-1})\). If \(I\) crosses zero, we first split it there and apply the estimate to each part. For \(t\) between two consecutive levels \(t_-\) and \(t_+\), the unnormalized measure is decreasing in the level, so
\[
 e^{t-t_+}Y_m(I,t_+)\le Y_m(I,t)\le e^{t-t_-}Y_m(I,t_-).
\]
Both multipliers are \(1+O(L^{-1})\). Thus the same estimate holds between the extreme grid levels.

\subsection{Passage to all integers on the minor arcs}\label{sec:interpolate}
To pass from the grid of endpoints to all integers, we compare each sum with the sum at the preceding grid point. The difference is a short sum, so the diagonal term in its conditional variance is small. Put \(m(n):=X+h\lfloor(n-X)/h\rfloor\). At any fixed point of \(\m_X\) the diagonal satisfies \(d_{m(n),n}\le n-m(n)\le XL^{-8}\). By Lemma~\ref{rough} and \eqref{exp}, we have
\[
 \PP(|Z_n-Z_{m(n)}|>\sqrt X L^{-2})
 \le\PP(V_{m(n),n}>2XL^{-8})
       +4\exp\left(-\frac{XL^{-4}}{4XL^{-8}}\right)
 \ll X^{-20}+e^{-L^4/4}.
\]
For \(m(n)=n\) this is immediate. Choose one point in \(\m_X\) in each cell of length \(X^{-2}\) meeting it. The union bound over the grid and all endpoints is summable, since
\[
 \sum_j\sum_X X^3(X^{-20}+e^{-L^4/4})
 \ll\sum_j L(2^{-17L}+2^{6L}e^{-L^4/4})<\infty.
\]
The error in moving within a cell is at most \(2\pi X^{-2}\sum_{k\le2X}k=O(1)=o(\sqrt X L^{-2})\). Combining this estimate with \(F_n-Z_n=S_n+R_n\) and \eqref{errors}, we obtain, almost surely for all sufficiently large \(j\),
\begin{equation}\label{time}
 \max_{X\le n\le 2X}\ \sup_{\theta\in\m_X}
 |F_n(\theta)-Z_{m(n)}(\theta)|\ll\sqrt X L^{-2}.
\end{equation}

To compare the sets of high points at \(n\) and \(m=m(n)\), we use \eqref{time} to replace the threshold \(\sqrt{nt}\) for \(|F_n|\) by \(\sqrt{nt}\pm C\sqrt m L^{-2}\) for \(|Z_m|\). For \(0\le t\le\log n-900\log\log n\), the corresponding thresholds for \(|Z_m|^2/m\) satisfy
\[
 t_\pm:=\left(\sqrt{nt/m}\ \pm C L^{-2}\right)_+^2
       = t+O(L^{-3/2}+L^{-7}).
\]
Since \(0\le n/m-1\le L^{-8}\), the change of the squared radius is at most \(tL^{-8}+2CL^{-2}\sqrt{nt/m}+C^2L^{-4}\). In particular, both thresholds lie in the required range, since
\[
 t_+\le\log X+\log 2-900\ell+O(1)<\log X-800\ell-L^{-1}.
\]
When the lower radius is positive, it follows from the triangle inequality that
\[
 e^{t-t_+}Y_m(I,t_+)
 \le e^t|I\cap\m_X\cap E_n(t)|
 \le e^{t-t_-}Y_m(I,t_-).
\]
If the lower radius before truncation is nonpositive then \(t\ll L^{-4}\), and the trivial upper bound is \(e^t|I|=|I|+O(L^{-4})\). The lower bound still applies. Consequently
\begin{equation}\label{minvol}
 e^t |I\cap\m_X\cap E_n(t)|=|I|+O(L^{-1})
\end{equation}
uniformly in \(I\) and \(0\le t\le\log n-900\log\log n\).

For the upper bound on the maximum we divide \(\T\) into \(O(XL^3)\) cells of length at most \(1/(XL^3)\) and choose one point of \(\m_X\) in each cell meeting \(\m_X\). At each such point \(\theta\), Lemma~\ref{rough} and \eqref{exp} applied to all partial sums \(Z_b\), \(b\le2X\), imply \(\max_b|Z_b(\theta)|\le\sqrt X L\) eventually almost surely, simultaneously over these grids. Indeed, \(d_{0,b}\le2X\), and for each \(X\) the probability that the bound fails at some grid point is \(O(X^2L^3(X^{-20}+e^{-cL^2}))\). Let \(\theta\) be the selected point and \(\phi\) any point in the same cell. Put \(b_k:=e(k(\phi-\theta))-1\). By partial summation, we have
\[
 Z_m(\phi)-Z_m(\theta)
 =b_mZ_m(\theta)-\sum_{k<m}Z_k(\theta)(b_{k+1}-b_k).
\]
Since \(|b_m|\le2\pi m|\phi-\theta|\) and \(|b_{k+1}-b_k|\le2\pi|\phi-\theta|\), it follows from the bound at the selected point that
\begin{align*}
 |Z_m(\phi)-Z_m(\theta)|
 &\le\left(|b_m|+\sum_{k<m}|b_{k+1}-b_k|\right)
           \max_{b\le m}|Z_b(\theta)|\\
 &\ll X|\phi-\theta|\sqrt X L\ll\sqrt X L^{-2}.
\end{align*}
Let \(P_j\) denote the probability that \(|Z_m(\theta)|^2>m(\log m+20\ell)\) for some representative \(m\) and some selected point \(\theta\) in the block. By \eqref{joint} and the union bound, we have
\[
 P_j
 \ll\sum_X L^8(XL^3)\frac1{XL^{20}}\ll L^{-8}.
\]
Since \(\sum_j P_j<\infty\), the Borel-Cantelli lemma bounds the maximum on the grid for all sufficiently large \(j\), almost surely. Using the estimate within each cell and \eqref{time}, we obtain
\[
 \frac{|F_n(\phi)|^2}{n}
 \le\left(\sqrt{\frac mn(\log m+20\ell)}+O(L^{-2})\right)^2
 \le\log n+20\ell+O(L^{-3/2}).
\]
In particular, for \(X\le n\le2X\),
\begin{equation}\label{minmax}
 \sup_{\theta\in\m_X}|F_n(\theta)|^2/n\le\log n+O(\ell).
\end{equation}

\pagebreak[3]
\subsection{Completion of the proofs of Theorems~\ref{th:main} and~\ref{th:volume}}\label{sec:end}
Fix an interval \(I\) of positive length and put \(t_n:=\log n-900\log\log n\). By \eqref{minvol}, for all sufficiently large \(n\) we have \(e^{t_n}|I\cap\m_X\cap E_n(t_n)|\ge|I|/2>0\). Taking a point in this intersection and using \eqref{minmax} and \eqref{major}, we obtain
\[
 t_n\le\frac1n\sup_{\theta\in I}|F_n(\theta)|^2
 \le\max\left(\frac1n\sup_{\m_X}|F_n|^2,
               \frac1n\sup_{\M_X}|F_n|^2\right)
 \le\max\{\log n+O(\ell),o(\log n)\}.
\]
This proves \eqref{max} as well as the local assertion in the remark following Theorem~\ref{th:volume}. To prove \eqref{volume}, it remains to estimate the contribution from the major arcs. On the same event of probability one, we have
\[
 e^t|I\cap\M_X\cap E_n(t)|
 \le\begin{cases}
 \sqrt n\,|\M_X|\ll X^{-1/2+o(1)},&0\le t\le(\log n)/2,\\
 0,&t>(\log n)/2,
 \end{cases}
\]
for all large \(X\), since \(\sup_{\M_X}|F_n|^2/n=o(\log n)\). Adding \eqref{minvol} proves \eqref{volume} with \(A=900\). For each \(0<c<1\), eventually \(c^2\log n\le t_n\), so
\[
 |I\cap A_n(c)|=n^{-c^2}(|I|+O(1/\log n)).
\]
The same event of probability one works for all \(I\) and \(c\), although the lower bound on \(n\) may depend on them.

It remains to prove the mean square estimate. Fix \(0<c<1\) and put \(p:=n^{-c^2}\). We apply \eqref{reduction:second} to \(F_n\) on the complement of \(\mathcal M'_n\), using the estimates of Section~\ref{sec:full-pair}. The contribution from the omitted arcs is at most \(|\mathcal M'_n|/p\). Thus
\[
 \E\left|p^{-1}|I\cap E_n(c^2\log n)|-|I|\right|^2
 \ll L^{-5/2}+\frac{L^{700}}{Xp}+\left(\frac{|\mathcal M'_n|}p\right)^2
 =o(1).
\]
Since \(p=n^{-c^2}\) and \(0<c<1\), we have \(\frac{L^{700}}{Xp}\ll L^{700}n^{c^2-1}=o(1)\) and \(|\mathcal M'_n|/p\le n^{c^2-1+o(1)}=o(1)\). This proves the remaining assertion of Theorem~\ref{th:volume}.

\begin{proof}[Proof of the almost sure assertions in Corollary~\ref{cor:split}]
Use the blocks of Section~\ref{sec:setup} and put \(P=\exp(\sqrt{\log(2X)}(\log\log(2X))^2)\). For \(X\le n\le 2X\) the major arcs of the corollary lie in the union of the arcs \(q\le P,\ \|\theta-a/q\|\le P/X\). By \eqref{major} it suffices to treat the intersection of this union with \(\m_X\). We use the grid of Section~\ref{sec:interpolate} with mesh at most \(1/(XL^3)\). The number of cells meeting the intersection is at most
\[
 \sum_{q\le P}\varphi(q)(2+2PL^3)\ll P^2+P^3L^3=X^{o(1)}.
\]
In each such cell let \(\theta\) be the selected point of \(\m_X\). For each representative \(m\) of Section~\ref{sec:minor}, it follows from \eqref{joint} with \(d=1\) that \(\PP_f(|Z_m(\theta)|>\varepsilon\sqrt{m\log m})\ll X^{-\varepsilon^2}\) for \(0<\varepsilon<1\). Since there are \(O(L^8)\) choices of \(m\) for each \(X\), we obtain
\[
 \sum_{X\ {\rm dyadic}} L^8(P^2+P^3L^3)X^{-\varepsilon^2}
 \ll_\varepsilon 1
\]
since \(\log P=o(\log X)\). By the Borel-Cantelli lemma, almost surely the bound holds at all the selected points for all sufficiently large \(X\). Partial summation as in Section~\ref{sec:interpolate} extends it to the entire intersection, and \eqref{time} allows us to pass from the representatives to all \(n\) in the block. Letting \(\varepsilon\) tend to zero through a countable sequence, we obtain the first limit in {\rm (i)}. The second follows from Theorem~\ref{th:main} (and, on any interval \(I\subseteq\T\) of positive length, from the remark following Theorem~\ref{th:volume}).
\end{proof}

\subsection{Sums with a large prime factor}\label{sec:hardy}
We now restrict the sum to integers whose largest prime factor exceeds \(y\). Recall that \(T_y=F_N-S_N(y)\). For \(y=\sqrt N\), Hardy~\cite{hardylarge} determined the limiting distribution of \(T_y(0)\) after normalization. Here we ask how the maximum of \(|T_y(\theta)|\) depends on \(y\). We return to the notation \(L=\log N\) and \(\ell=\log L\), and recall that
\[
 v_N(y)=\frac{1}{N}\#\{n\le N:p=P^+(n)>y,\ p^2\nmid n\}.
\]
\begin{theorem}\label{th:rough}
There is an absolute constant \(K_0>0\) such that for every deterministic sequence \(y=y(N)\) satisfying \(e^{K_0\sqrt L\,\ell^{3/2}}\le y\le N\) and every fixed interval \(I\subseteq\T\) of positive length, we have
\[
 \frac{1}{H_N}\sup_{\theta\in I}|T_y(\theta)|
 =\sqrt{v_N(y)}+o_{\mathbb P}(1).
\]
In particular, for \(y=e^{K_0\sqrt L\,\ell^{3/2}}\) the left hand side converges to \(1\) in probability.
\end{theorem}
The formula applies in particular to \(y=N^\alpha\) for every fixed \(0<\alpha<1\). The error term is additive, since \(v_N(y)\) may tend to zero.
\begin{proof}
We need only consider one endpoint at a time. Write \(m=N\) and use the notation of Section~\ref{sec:setup}, with \(L_0=2^j\) in place of \(L\) and \(\ell_0=\log L_0\). Choose \(X\) in this block so that \(X\le m\le2X\). Since \(\log m\asymp L_0\), we may take \(K_0\) sufficiently large that the given cutoff \(y_m\) satisfies \(y_m\ge y_0:=T^{1000}\).

Write \(Z_m,V_m,R_m\) for the sums with cutoff \(y_m\). Thus \(T_{y_m}=Z_m+R_m\). We keep the exact diagonal \(d_{0,m}=mv\), where \(v:=v_m(y_m)\), since the number of terms removed by the cutoff need no longer be \(o(m)\). At each fixed \(\theta\in\m_X\), the proof of Lemma~\ref{rough} gives
\[
 \PP\bigl(|V_m(\theta)-mv|>XL_0^{-85}\bigr)\ll X^{-20}.
\]
Indeed, Lemma~\ref{rough:kernel} applies for every \(y_m\ge y_0\). Also \(R_m\) and each \(A_{p;m}\) with \(p>y_m\) have at most \(O(X/y_0)\) terms. Hence \eqref{rough:thin} and the grid argument in Lemma~\ref{rough} give \(\|R_m\|_\infty=o_{\mathbb P}(\sqrt m)\) and, at each fixed angle,
\[
 \PP\left(\exists\,p\in(y_m,m]\colon |A_{p;m}|>\sqrt m L_0^{-100}\right)\ll X^{-18}.
\]

\smallskip\noindent\emph{The upper bound.} On the major arcs we can use the variance estimate at the original cutoff \(y_0\), since
\[
 V_m(\theta)=\sum_{p>y_m}|A_{p;m}(\theta)|^2
 \le\sum_{p>y_0}|A_{p;m}(\theta)|^2=:V_m^{(0)}(\theta).
\]
To bound \(V_m^{(0)}\) we use the list \(\{m\}\) in place of \(\mathcal R_P\) in Section~\ref{sec:major}. In particular, for \(i=0,1\) and \(p=2,4\), \eqref{rm} becomes
\[
 \|\partial_x^i W_{m,q}(x)\|_p^2
 \ll (1+\ell_0)^2 L_0^{1+c_p} b(q)w(x).
\]
The argument for \eqref{inner} and \eqref{outer}, followed by \eqref{continuous} on the angular grids of Section~\ref{sec:grid}, therefore shows that with probability tending to one,
\[
 V_m^{(0)}(\theta)\ll
 \begin{cases}
 m L_0^{3/4},& P=Q_0,\\
 m(1+\ell_0),& P=T
 \end{cases}
\]
at all the selected points. For fixed \(\varepsilon>0\), the probability that \(|Z_m|>\varepsilon H_m\) at some such point and the corresponding variance bound holds is, by \eqref{exp}, at most
\[
 C_\varepsilon\bigl(Q_0^{24}\exp(-c^\prime_\varepsilon L_0^{1/4})
       +T^{24}\exp(-c^\prime_\varepsilon L_0/(1+\ell_0))\bigr)=o(1),
\]
since there are \(O(P^{24})\) points for a single endpoint. For \(D(z):=Z_m(a/q+z/X)\), orthogonality gives \(\E|D^{(i)}(z)|^2\le(4\pi)^{2i}m\) for \(i=1,2\). As in Section~\ref{sec:grid}, the probability that \(\sup|D'|\) exceeds \(\sqrt X P^{10}\) on any of the \(O(P^{13})\) unit intervals is \(O(P^{-7})\). Outside this event the error within each cell is at most \(\sqrt X/P\). Thus \(\sup_{\theta\in\M_X}|Z_m(\theta)|=o_{\mathbb P}(H_m)\).

On the minor arcs take a fixed finite set of directions such that every argument lies within \(\rho\) of one of them, where
\[
 (\sqrt v+\varepsilon/2)\cos\rho\ge\sqrt v+\varepsilon/4
\]
for all \(0\le v\le1\).
For each fixed \(\theta\in\m_X\), by \eqref{rough:exp} and the variance bound we have
\begin{align*}
 \PP\left(|Z_m(\theta)|>(\sqrt v+\varepsilon/2)H_m\right)
 &\ll_\varepsilon X^{-20}+
 \exp\left(-\frac{(\sqrt v+\varepsilon/4)^2}{v+L_0^{-2}}\log m\right)\\
 &\ll_\varepsilon m^{-1-c_\varepsilon}
\end{align*}
for some \(c_\varepsilon>0\), uniformly in \(v\). We may take \(\cos\rho\ge(1+\varepsilon/4)/(1+\varepsilon/2)\). For sufficiently large \(m\),
\[
 \frac{(\sqrt v+\varepsilon/4)^2}{v+L_0^{-2}}-1
 =\frac{\varepsilon\sqrt v/2+\varepsilon^2/16-L_0^{-2}}{v+L_0^{-2}}
 \ge\varepsilon^2/64 .
\]
Taking \(c_\varepsilon=\min(1,\varepsilon^2/64)\), the union bound on the minor arc points of a regular grid \(\mathcal T\) of \(\lceil m\log m\rceil\) points is \(O_\varepsilon(m^{-c_\varepsilon}\log m)=o(1)\). Together with the major arc bound, Bernstein's inequality gives, with probability tending to one,
\[
 (1-\pi/\log m)\|Z_m\|_\infty
 \le\max_{\theta\in\mathcal T}|Z_m(\theta)|
 \le(\sqrt v+\varepsilon/2)H_m .
\]
Adding \(\|R_m\|_\infty=o_{\mathbb P}(\sqrt m)\) proves the upper bound.

\smallskip\noindent\emph{The lower bound.} Fix \(0<\eta<1\). We first consider those \(m\) for which \(v\ge\eta\) and normalize \(Z_m\) by \(\sqrt{mv}\). The exceptional set of pairs in Lemma~\ref{pair} may depend on \(y_m\), but its measure is still \(O(L_0^{700}/X)\). Indeed, for a reduced ratio \(a/b\) of height \(M\), the polynomial \(D_{a,b}\) of Section~\ref{sec:pair} still has at most \(m/M\) nonzero coefficients, all equal to one. Thus the bounds for its second and fourth moments and the pairwise independence argument are unchanged. For the larger ratios the sum \(K\) of the squared moduli of the coefficients satisfies \(\int K\ll m^2/y_m\le m^2/y_0\).

We can therefore apply the argument of Lemma~\ref{gaussian} with coefficients \(\frac{A_{p;m}(\theta_i)}{\sqrt{mv}}\) for \(p>y_m\). Outside the exceptional events in these estimates, the errors in the diagonal and off-diagonal entries of the normalized covariance matrix are bounded, respectively, by
\[
 XL_0^{-85}/d_{0,m}\le\eta^{-1}L_0^{-85},\qquad
 mL_0^{-80}/d_{0,m}\le\eta^{-1}L_0^{-80}.
\]
The normalized increments have size at most \(2\eta^{-1/2}L_0^{-100}\) in the comparison in two dimensions. For fixed \(\eta\) we may thus take \(\delta=L_0^{-78}\), \(b=2\eta^{-1/2}L_0^{-100}\) and \(r=L_0^{-70}\) in Theorem~\ref{th:coupling}. The coupling error exceeds \(4L_0^{-30}\) with probability \(O_\eta(X^{-15})\). Shifting the radii as in the proof of \eqref{joint}, we obtain the same relative error \(O_\eta(L_0^{-29})\) with \(mt_i\) replaced by \(mv t_i\). For \(t=c^2\log m\), where \(0<c<1\) is fixed, put
\[
 Y=e^t\int_{I\cap\m_X}\one_{\{|Z_m(\theta)|^2>d_{0,m}t\}}\,\dd\theta.
\]
With this normalization we obtain from \eqref{reduction:second}
\[
 \PP(Y=0)\le |I|^{-2}\E|Y-|I||^2
 \ll_{\eta,I} L_0^{-29}+m^{c^2}L_0^{700}/X+|\M_X|^2=o(1).
\]
Thus with probability tending to one,
\[
 H_m^{-1}\sup_I|T_{y_m}|
 \ge c\sqrt v-\|R_m\|_\infty/H_m.
\]
Choose \(c\) and \(\eta\) so that \(1-c<\varepsilon/2\) and \(\sqrt\eta<\varepsilon/2\). If \(v\ge\eta\), then \((1-c)\sqrt v\le1-c\). If \(v<\eta\), then \(\sqrt v-\varepsilon<0\) and the lower bound is automatic. Hence for the given sequence of cutoffs we have
\[
 \PP\left(\sup_{\theta\in I}|T_{y_m}(\theta)|
             <(\sqrt v-\varepsilon)H_m\right)=o(1).
\]
Together with the upper bound this proves the formula. Finally, for \(y_m=\exp(K_0\Lambda_m)\) the smooth number estimate in the proof of Lemma~\ref{rough} gives
\[
 1-v\ll y_m^{-1}+\exp\bigl(-\log m/\log y_m+O(\ell_0)\bigr)=o(1).\qedhere
\]
\end{proof}
For the sum considered by Hardy~\cite{hardy}, take \(y=N^{4/5}\). Each integer with \(P^+(n)>y\) has just one prime factor above \(y\), occurring to the first power. By Mertens' estimate, we have
\[
 \frac1N\sum_{y<p\le N}\lfloor N/p\rfloor
 =\sum_{y<p\le N}p^{-1}+O(\pi(N)/N)
 =\log\log N-\log\log(N^{4/5})+o(1)=\log(5/4)+o(1).
\]
Thus the corresponding constant in Theorem~\ref{th:rough} is \(\sqrt{\log(5/4)}\).

\section{Hausdorff dimension of the sets of high points}\label{sec:geometry}
\subsection{The lower bound}\label{lower:consequences}
For the lower bound it suffices to consider dyadic \(n\). We shall restrict Lebesgue measure to the high points outside \(\mathcal M'_n\) and use Theorem~\ref{th:volume} to prove that the normalized measures converge weakly to Lebesgue measure. To bound their energy, we need to control pairs of nearby high points. For this purpose we use the estimate for pairs of angles in Section~\ref{sec:full-pair}.

Fix \(0<c<c'<1\) and \(0<s<1-(c')^2\). Put \(p=n^{-(c')^2}\) and define the measures by
\[
 \dd\mu_n:=p^{-1}\one_{E_n((c')^2\log n)\setminus\mathcal M'_n}\,\dd\theta .
\]
For \(t=(c')^2\log n\), we have \((1-(c')^2)\log n>A\log\log n\) eventually. Hence by \eqref{volume}, almost surely,
\[
 \sup_I|\mu_n(I)-|I||\ll(\log n)^{-1}+p^{-1}|\mathcal M'_n|
 \ll(\log n)^{-1}+n^{-1+(c')^2+o(1)}=o(1).
\]
In particular \(\mu_n([0,1])\to1\). Approximating a continuous function \(g\) uniformly by a step function \(g_0\) on intervals, we obtain
\[
 \limsup_n\left|\int g\,\dd\mu_n-\int_0^1g(\theta)\,\dd\theta\right|
 \le 2\|g-g_0\|_\infty .
\]
This proves the weak convergence to Lebesgue measure.

For \(I_s(\mu)=\iint|\theta-\phi|^{-s}\,\dd\mu(\theta)\,\dd\mu(\phi)\) put \(D_n=[0,1]\setminus\mathcal M'_n\) and \(B_\theta:=\{|F_n(\theta)|^2>nt\}\). By Section~\ref{sec:full-pair}, we have
\[
 \PP_f(B_\theta\cap B_\phi)\ll
 \begin{cases}p^2,&(\theta,\phi)\in D_n^2\setminus\mathcal B_n,\\
 p,&(\theta,\phi)\in D_n^2\cap\mathcal B_n .
 \end{cases}
\]
Tonelli's theorem therefore gives
\[
 \E I_s(\mu_n)
 =p^{-2}\iint_{D_n^2}
    \frac{\PP_f(B_\theta\cap B_\phi)}{|\theta-\phi|^s}
                         \,\dd\theta\,\dd\phi
 \ll\frac{2}{(1-s)(2-s)}
       +p^{-1}\iint_{\mathcal B_n}|\theta-\phi|^{-s}\,\dd\theta\,\dd\phi .
\]
The exceptional pairs could all lie close to the diagonal. We therefore separate off a strip about the diagonal of measure comparable to that of the exceptional set. If \(b=|\mathcal B_n|>0\), we split the integral at distance \(b\) to obtain
\[
 \iint_{\mathcal B_n}|\theta-\phi|^{-s}\,\dd\theta\,\dd\phi
 \le 2\int_0^b x^{-s}\,\dd x+b^{-s}|\mathcal B_n|
 \ll_s b^{1-s}.
\]
The integral vanishes if \(b=0\). Since \(s<1-(c')^2\), we have
\[
 p^{-1}b^{1-s}
 \ll n^{(c')^2+s-1}(\log n)^{700(1-s)}=o(1).
\]
Consequently
\[
 \E\left(\liminf_{j\to\infty}I_s(\mu_{2^j})\right)
 \le\liminf_{j\to\infty}\E I_s(\mu_{2^j})<\infty.
\]
Almost surely we may choose a subsequence \(n_i\) of the powers of two for which \(\sup_i I_s(\mu_{n_i})<\infty\).

To see the local assertion, fix a closed dyadic interval \(J=[a,a+h]\) of positive length and put \(T_J(x)=(x-a)/h\). Since \(\mu_{n_i}(J)\to h\), after discarding finitely many indices the probability measures
\[
 \nu_i:=(T_J)_*\frac{\mu_{n_i}|_J}{\mu_{n_i}(J)}
\]
are well defined. For any interval \(I\subseteq[0,1]\), we have
\[
 \nu_i(I)=\frac{\mu_{n_i}(a+hI)}{\mu_{n_i}(J)}\to |I|.
\]
By the change of variables in the energy integral, we also have
\[
 I_s(\nu_i)\le\frac{h^s I_s(\mu_{n_i})}{\mu_{n_i}(J)^2}
 \le4h^{s-2}\sup_j I_s(\mu_{n_j}).
\]
By continuity and \(c'>c\), we have
\[
 \operatorname{supp}\nu_i
 \subseteq T_J(J\cap\{|F_{n_i}|\ge c'H_{n_i}\})
 \subseteq T_J(J\cap E_{n_i}(c^2\log n_i))=:O_i.
\]
The sets \(O_i\) are relatively open in \([0,1]\). We apply Persson and Reeve~\cite[Theorem~1.1]{pr} (the correction in~\cite{prcorr} concerns their Theorem~1.2). Since the limiting density is \(1\), the density condition reduces to
\[
 |I|^{1+\eps}\|\one_I\|_2^2=|I|^{2+\eps}\le |I|^2=\|\one_I\|_1^2 .
\]
The criterion for large intersections and invariance of dimension under similarities give
\[
 \dim_{\mathrm H}(J\cap E_{\mathrm d}(c))
 \ge\dim_{\mathrm H}\limsup_i O_i\ge s .
\]
We can take one event of probability one for all rational \(0<c<c'<1\), rational \(0<s<1-(c')^2\) and all dyadic \(J\). For a real \(c\in(0,1)\) take rational \(c<d<d'<1\) and apply the bound with \(d,d'\), using \(E_{\mathrm d}(d)\subseteq E_{\mathrm d}(c)\). Let \(d,d'\downarrow c\) and \(s\uparrow1-c^2\). Every interval of positive length contains one of the intervals \(J\).

\subsection{The upper bound}
For each dyadic interval \([X,2X]\), we seek a cover of the high points for all \(n\) in this interval such that the sum of the \(s\)-th powers of the lengths is summable over dyadic \(X\). We use the grid of Section~\ref{sec:minor} and, for each \(n\), the preceding grid point \(m(n)\) defined in Section~\ref{sec:interpolate}. Thus we need only \(O(L^8)\) sets of high points, where \(L\asymp\log X\) is the common scale of Section~\ref{sec:setup}.

Fix \(0<c\le1\) and \(s>1-c^2\). Choose \(0<c_0<c_1<c\) so that \(1-c_0^2<s\). By \eqref{major}, almost surely for all large \(X\), every \(\theta\in A_n(c)\), \(X\le n\le2X\), belongs to \(\m_X\). For \(m=m(n)\), \eqref{time} and \eqref{errors} imply
\[
 |F_m(\theta)|\ge |F_n(\theta)|-O(\sqrt X L^{-2})>c_1 H_m .
\]
Partition the circle into \(\lceil XL\rceil\) equal intervals. By Bernstein's inequality and Theorem~\ref{th:main}, we have
\[
 \|F_m'\|_\infty\ll m\|F_m\|_\infty\ll X^{3/2}\sqrt L .
\]
If \(J\) is a cell containing such a point \(\theta\), then
\[
 \inf_{\phi\in J}|F_m(\phi)|
 \ge c_1H_m-\frac{\|F_m'\|_\infty}{\lceil XL\rceil}
 \ge c_1H_m-O(\sqrt{X/L})>c_0H_m
\]
for all large \(X\), since \(H_m\asymp\sqrt{XL}\). Let \(\mathcal J_X\) consist of the cells meeting \(\bigcup_{X\le n\le2X}A_n(c)\). By disjointness up to endpoints, we have
\[
 \frac{\#\mathcal J_X}{\lceil XL\rceil}
 =\left|\bigcup_{J\in\mathcal J_X}J\right|
 \le\sum_m|A_m(c_0)|\ll L^8 X^{-c_0^2}.
\]
Since every cell has length \(1/\lceil XL\rceil\), we obtain
\[
 \sum_{J\in\mathcal J_X}|J|^s
 \ll X^{1-s-c_0^2}L^{9-s}.
\]
Here the sum over \(m\) is over the representatives and we used Theorem~\ref{th:volume}. For \(X=2^j\) we have \(L\asymp j\), so
\[
 \mathcal H^s(E_{\mathrm a}(c))
 \le\liminf_{j_0\to\infty}\sum_{j\ge j_0}
          \sum_{J\in\mathcal J_{2^j}}|J|^s
 \ll\lim_{j_0\to\infty}\sum_{j\ge j_0}2^{-j(s+c_0^2-1)}j^{9-s}=0.
\]
Thus \(\dim_{\mathrm H}E_{\mathrm a}(c)\le1-c^2\). Taking rational parameters and using monotonicity makes the bound simultaneous for \(0<c\le1\). For \(c>1\) the assertion follows from Theorem~\ref{th:main}. Since \(E_{\mathrm d}(c)\subseteq E_{\mathrm a}(c)\), the local lower bound completes the proof of Theorem~\ref{th:geometry} and of the remark following it.

\section{High moments and exceptionally large values}\label{sec:saturation}
\subsection{Typical high moments}
We take \(L=\log N\) and \(\ell=\log L\) throughout this section.

We shall use \eqref{volume} to evaluate the main part of the integral in \eqref{moment:int}. By \eqref{max}, the remaining part is supported on an interval of length \(O(\ell)\).

\begin{proof}[Proof of Corollary~\ref{cor:moments}]
Fix \(0<\varepsilon<1\) and take \(1\le k\le(1-\varepsilon)L\). Put \(X(\theta):=\frac{|F_N(\theta)|^2}{N}\). By Tonelli's theorem, we have
\[
 m_N^{(k)}=\int_\T X(\theta)^k\,\dd\theta
 =\int_\T\int_0^{X(\theta)}kt^{k-1}\,\dd t\,\dd\theta
 =k\int_0^\infty t^{k-1}|E_N(t)|\,\dd t .
\]
Put \(T=L-A\ell\), with \(A\) as in \eqref{volume}. Almost surely
\[
 \frac{k}{k!}\int_0^T t^{k-1}|E_N(t)|\,\dd t
 =\big(1+O(L^{-1})\big)\frac{1}{(k-1)!}
       \int_0^T t^{k-1}e^{-t}\,\dd t .
\]
Let \(G_k\) be the sum of \(k\) independent exponential random variables of mean one. The identity
\[
 \int_0^t\frac{x^{k-1}e^{-x}}{(k-1)!}e^{-(t-x)}\,\dd x
 =\frac{t^ke^{-t}}{k!}
\]
shows by induction that \(\PP(G_k\in\dd t)=\frac{t^{k-1}e^{-t}\,\dd t}{(k-1)!}\) for \(t>0\). Hence
\[
 \frac1{(k-1)!}\int_0^T t^{k-1}e^{-t}\,\dd t=\PP(G_k\le T).
\]
For \(1\le k\le(1-\varepsilon)L\) and all sufficiently large \(N\), we have \(T-k\ge\varepsilon L-A\ell\ge\varepsilon L/2\). By Chebyshev's inequality, it follows that
\[
 \PP(G_k>T)\le\frac{\operatorname{Var}G_k}{(T-k)^2}
 \le\frac{4k}{\varepsilon^2 L^2}\ll_\varepsilon L^{-1}.
\]

By \eqref{max} the set \(E_N(t)\) is empty for \(t>L+C\ell\) for some \(C>0\) and all sufficiently large \(N\). Using \eqref{volume} at \(T\) and writing \(\alpha=k/L\), we obtain
\begin{align*}
 \frac{k}{k!}\int_T^\infty t^{k-1}|E_N(t)|\,\dd t
 &\le |E_N(T)|\frac{(L+C\ell)^k}{k!}\\
 &\ll \exp\bigl(-L(1-\alpha+\alpha\log\alpha)+O(\ell)\bigr).
\end{align*}
For the last estimate we use \(k!\ge(k/e)^k\), so that
\begin{align*}
 \log\left(e^{-T}\frac{(L+C\ell)^k}{k!}\right)
 &\le -L+A\ell+k(1-\log\alpha)+k\log(1+C\ell/L)\\
 &=-L(1-\alpha+\alpha\log\alpha)+O(\ell).
\end{align*}
The function \(g(\alpha)=1-\alpha+\alpha\log\alpha\) has \(g'(\alpha)=\log\alpha<0\) for \(0<\alpha<1\). Thus \(g(\alpha)\ge g(1-\varepsilon)>g(1)=0\). Combining the two integrals in \eqref{moment:int}, we obtain
\[
 \max_{1\le k\le(1-\varepsilon)L}
 \left|\frac{m_N^{(k)}}{k!}-1\right|
 \ll_\varepsilon L^{-1}+\exp\bigl(-Lg(1-\varepsilon)+O(\ell)\bigr)=o(1).
\]
It suffices to take a countable sequence of \(\varepsilon\)'s decreasing to zero. For fixed \(\delta,\varepsilon>0\) it follows that for all sufficiently large \(N\),
\[
 \sup_{1\le k\le(1-\varepsilon)L}
 \PP_f\left(\left|m_N^{(k)}/k!-1\right|>\delta\right)<1/2 .
\]
A median below \(1-\delta\) or above \(1+\delta\) would force one of these probabilities to be at least \(1/2\).
\end{proof}

\subsection{The contribution of an arc about zero}
\begin{proof}[Proof of Theorem~\ref{th:joint} and completion of Corollary~\ref{cor:split}]
Put \(Q=Q_*\). The measure of \(\M(Q)\) is at most \((2Q/N)\sum_{q\le Q}\varphi(q)\ll Q^3/N=N^{-1+o(1)}\). By Theorem~\ref{th:tail}, for each fixed \(c>0\),
\[
 \int_{\m(Q)}\PP_f\{|F_N(\theta)|>cH_N\}\,\dd\theta
 =(1+o(1))|\m(Q)|N^{-c^2}=(1+o(1))N^{-c^2}.
\]
This proves \eqref{eq:minor}. The upper bound in \eqref{eq:major} follows from the measure of the major arcs.

For the lower bound in \eqref{eq:major} we restrict \(\theta\) to the arc \(\|\theta\|\le1/(20N)\). At zero, \(F_N(0)\) is the ordinary partial sum of \(f\). To compare its moments with those on the arc, we write for each positive integer \(k\)
\[
 \E_f|F_N(\theta)|^{2k}
 =\sum_{\substack{m_1,\ldots,m_k,n_1,\ldots,n_k\le N\\
             m_1\cdots m_k=n_1\cdots n_k}}
 e\left(\theta\sum_{j=1}^k(m_j-n_j)\right).
\]
For \(\|\theta\|\le1/(20N)\), take the representative nearest zero. When \(k=3\),
\[
 \left|2\pi\theta\sum_{j=1}^3(m_j-n_j)\right|
 \le 2\pi(3N)/(20N)=3\pi/10.
\]
For \(k=3\), taking real parts, we obtain
\[
 \E_f|F_N(\theta)|^6\ge\cos(3\pi/10)\E_f|F_N(0)|^6.
\]
For \(k=6\), taking absolute values, we have
\[
 \E_f|F_N(\theta)|^{12}\le\E_f|F_N(0)|^{12}.
\]
Harper's estimate~\cite[Theorem~1]{harper} at these two fixed integers is \(\E_f|F_N(0)|^{2k}\asymp_k N^kL^{(k-1)^2}\). Thus we have \(\E_f|F_N(\theta)|^6\gg N^3L^4\) and \(\E_f|F_N(\theta)|^{12}\ll N^6L^{25}\). Write \(W:=|F_N(\theta)|^6\), \(D:=\{W>\tfrac12\E_f W\}\). Splitting the expectation on \(D\) and \(D^c\), we have
\[
 \E_f W\le\tfrac12\E_f W+\E_f(W\one_D)
 \le\tfrac12\E_f W+(\E_f W^2)^{1/2}\PP_f(D)^{1/2}.
\]
This is the \mbox{Paley-Zygmund} bound
\[
 \PP_f\{W>\tfrac12\E_f W\}\ge
 \frac{(\E_f W)^2}{4\E_f W^2}\gg L^{8-25}=L^{-17}.
\]
For each fixed \(c\), \((cH_N)^6=c^6N^3L^3<\tfrac12\E_f W\) once \(N\) is sufficiently large. The last probability bound is uniform on the arc. Its length is \(1/(10N)\), and it lies in \(\M(Q)\) by taking \(q=1\). Since \(\sum_{q\le Q}2Q\varphi(q)/N\ll Q^3/N\), we obtain
\[
 \frac{1}{N L^{17}}\ll_c
 \int_{\M(Q)}\PP_f(|F_N(\theta)|>cH_N)\,\dd\theta
 \ll\frac{Q^3}{N}.
\]
Since \(\log Q=\sqrt L\,\ell^2=o(L)\), both bounds have logarithm \(-L+o(L)\). This proves \eqref{eq:major}. Consequently
\[
 \E_f|A_N(c)|=(1+o(1))N^{-c^2}+N^{-1+o(1)}.
\]
For \(0<c<1\) the second term divided by the first is \(N^{c^2-1+o(1)}=o(1)\). For \(c=1\) the sum is \(N^{-1+o(1)}\). For \(c>1\), taking \(\Theta\) uniform and independent of \(f\),
\[
 \PP_{f,\Theta}(\Theta\in\m(Q)\mid |F_N(\Theta)|>cH_N)
 =\frac{\E_f|\m(Q)\cap A_N(c)|}{\E_f|A_N(c)|}
 =\frac{(1+o(1))N^{-c^2}}{N^{-1+o(1)}}=N^{1-c^2+o(1)}.
\]
This proves Theorem~\ref{th:joint} and \eqref{eq:cond}.
\end{proof}

The interval about zero suffices to determine the exponent in \eqref{eq:major}. The bounds above do not determine the proportion of the major arc integral contributed by this interval.

\subsection{The effect on high moments}
Take \(k=\lfloor L/2\rfloor\) and write \(J_N=\{\theta:\|\theta\|\le 1/(20N)\}\). On \(A_N(2)\) we have \(|F_N|^2/N>4L\). By the preceding lower bound on \(J_N\) and Stirling's formula, we obtain
\[
 \frac{\E_f m_N^{(k)}}{k!}
 \ge \frac{(4L)^k}{k!}\,\E_f|J_N\cap A_N(2)|
 \gg \frac{(4L)^k}{k!\,N L^{17}}
 =N^{\frac12\log(8e)-1+o(1)} .
\]
Here we used \(k=L/2+O(1)\) and
\[
 \log\frac{(4L)^k}{k!\,N L^{17}}
 =k\log(4eL/k)-L+O(\ell)
 =\left(\tfrac12\log(8e)-1\right)L+O(\ell).
\]
The coefficient is positive since \(8>e\). By Theorem~\ref{th:main} this part of the integral eventually vanishes almost surely, while \(\frac{m_N^{(k)}}{k!}\to1\) almost surely by Corollary~\ref{cor:moments}.

\subsection{The probability of an exceptionally large maximum}
Theorem~\ref{th:joint} concerns the probability of a large value at a uniformly chosen angle. We now consider the probability that such a value occurs somewhere on the unit circle.

For comparison, let \(U_n\) be independent random variables uniformly distributed on the unit circle and put \(P_N(\theta):=\sum_{n\le N}U_n e(n\theta)\). For each fixed \(\theta\), the variables \(U_n e(n\theta)\) have the same joint law as the \(U_n\). Since the variance of each real coordinate is \(1/2\), it follows from the moderate deviation estimate of Normand and Vir\'ag~\cite[Lemma~4.1]{nv} that for every fixed \(c>0\),
\[
 \PP(|P_N(\theta)|>cH_N)=N^{-c^2+o(1)}.
\]
For \(c>1\) the corresponding probability for \(F_N\), averaged over the angle, is \(N^{-1+o(1)}\).

To compare the maxima, fix \(c>1\) and put \(M_N:=\sup_{\theta\in\T}|F_N(\theta)|\). Taking \(\theta=0\) in the preceding application of the \mbox{Paley-Zygmund} inequality and using Theorem~\ref{th:main}, we obtain
\[
  (\log N)^{-17}\ll_c \PP_f(M_N>cH_N)=o(1).
\]
This lower bound leaves the precise rate of decay open. For the independent polynomial we shall show that
\[
 \PP(\|P_N\|_\infty>cH_N)\le N^{1-c^2+o(1)} .
\]
Take \(M=\lceil N\log N\rceil\) grid points \(j/M\) and \(D=\lceil\log N\rceil\) directions \(z_l=e(l/D)\). By Bernstein's inequality, we have
\[
 \max_{j<M}|P_N(j/M)|
 \ge\|P_N\|_\infty-\frac1{2M}\|P_N'\|_\infty
 \ge(1-\pi N/M)\|P_N\|_\infty.
\]
Choosing the nearest direction at a point where the grid maximum is attained, we obtain
\[
 \max_{j<M,\,l<D}\Re(\overline{z_l}P_N(j/M))
 \ge\cos(\pi/D)(1-\pi N/M)\|P_N\|_\infty .
\]
Put \(u=cH_N\cos(\pi/D)(1-\pi N/M)\). At each grid point and direction, we have by independence, with \(t=2u/N\),
\[
 \PP(\Re(\overline{z_l}P_N(j/M))>u)
 \le e^{-tu} I_0(t)^N\le e^{-tu+Nt^2/4}=e^{-u^2/N}.
\]
Summing over both grids, we obtain
\[
 \PP(\|P_N\|_\infty>cH_N)
 \le MD\exp\bigl(-c^2L(1+O(1/L))\bigr)
 \ll_c N^{1-c^2}L^2=N^{1-c^2+o(1)}.
\]

\section*{Use of AI}
The authors used ChatGPT for exploratory discussions, literature searches, proof checking and language editing. The authors take full responsibility for the content of this paper.

\end{document}